\documentclass[a4paper,11pt,reqno]{amsart}

\usepackage[T1]{fontenc}
\usepackage{lmodern,amsmath,amssymb,mathtools,mathrsfs}
\usepackage[a4paper,left=25mm,right=25mm,top=23mm,bottom=24mm,includeheadfoot]{geometry}
\newtheorem{theorem}{Theorem}[section]
\newtheorem{lemma}[theorem]{Lemma}
\newtheorem{proposition}[theorem]{Proposition}
\newtheorem{corollary}[theorem]{Corollary}
\theoremstyle{definition}
\newtheorem{definition}[theorem]{Definition}
\theoremstyle{plain}
\usepackage{array}
\usepackage{xcolor}
\usepackage{tikz}
\usepackage[hidelinks]{hyperref}
\numberwithin{equation}{section}

\newcommand{\R}{\mathbb R}
\newcommand{\E}{\mathcal E}
\newcommand{\T}{\mathcal T}
\newcommand{\eps}{\varepsilon}
\newcommand{\dd}{\mathrm d}
\DeclareMathOperator{\Sym}{Sym}
\DeclareMathOperator{\Tr}{Tr}
\DeclareMathOperator{\Div}{div}
\DeclareMathOperator{\Curl}{curl}
\DeclareMathOperator{\supp}{supp}

\title[Boundary work and one volume integral]{Recognizing a prescribed constant elasticity tensor from boundary work and one volume integral}
\hypersetup{pdftitle={Recognizing a prescribed constant elasticity tensor from boundary work and one volume integral},
	pdfauthor={Huaian Diao and Umidjon Durdiev}}

\newcommand{\JilinAffiliation}{School of Mathematics, Jilin University, Changchun, P.~R. China}
\newcommand{\BukharaAffiliation}{Bukhara State University, Bukhara, Uzbekistan}
\newcommand{\RomanovskiyAffiliation}{V.~I.~Romanovskiy Institute of Mathematics, Uzbekistan Academy of Sciences, Tashkent, Uzbekistan}
\newcommand{\DiaoEmail}{diao@jlu.edu.cn}
\newcommand{\DurdievEmail}{umidjon@jlu.edu.cn}

\author[Huaian Diao]{Huaian Diao\textsuperscript{1}}
\address{\JilinAffiliation}
\email{\DiaoEmail}

\author[Umidjon Durdiev]{Umidjon Durdiev\textsuperscript{1,2,3}}
\address{\JilinAffiliation; \BukharaAffiliation; and \RomanovskiyAffiliation}
\email{\DurdievEmail}

\makeatletter
\g@addto@macro\@setauthors{%
	\par\nobreak\begingroup
	\centering\footnotesize
	\setlength{\parskip}{2pt}%
	\textsuperscript{1}\,\JilinAffiliation\par
	\textsuperscript{2}\,\BukharaAffiliation\par
	\textsuperscript{3}\,\RomanovskiyAffiliation\par
	\vspace{3pt}%
	Huaian Diao: \href{mailto:\DiaoEmail}{\texttt{\DiaoEmail}}\quad
	Umidjon Durdiev: \href{mailto:\DurdievEmail}{\texttt{\DurdievEmail}}\par
	\endgroup
}
\let\@setaddresses\@empty
\makeatother

\date{}

\begin{document}
	
	\begin{abstract}
		We study whether the elasticity tensor of a three-dimensional body
		coincides with a prescribed positive definite constant tensor.
		The unknown tensor is bounded and uniformly positive definite and
		agrees with the reference near the boundary. All 21 independent
		components may vary measurably in the interior.
		We consider boundary displacements whose reference solutions are
		polynomials of total degree at most two.
		
		Nonzero smooth perturbations of the reference tensor can preserve
		the work for every such displacement. If the volume integral of
		the trace of the stiffness operator on symmetric strains is known,
		the minimum number of work measurements for recognition is nine.
		
		We allow arbitrary mixtures of affine and quadratic terms.
		Recognition with nine measurements forces exactly six of the
		reference solutions to be affine.
		After rescaling, their strains form an orthonormal basis of the
		space of symmetric matrices. The other three reference solutions
		have linearly independent homogeneous quadratic parts.
		A rank condition and an energy condition on these parts complete
		the characterization of all minimal families.
		
		For stability we impose common positive lower and upper bounds on the
		stiffness, both strict at the reference tensor, and confine the
		contrast to a fixed compact subset of the interior containing a ball.
		Under these assumptions we determine the sharp H\"older exponent
		for each minimal family. In $H^{-1}$ the optimal exponent is
		$1/8$ for nine work measurements and $1/4$ for ten or more.
		Every fixed family of ten boundary displacements that improves on
		$1/8$ attains $1/4$. The exponent $1/4$ is also sharp for the full
		polynomial boundary form together with the trace integral.
	\end{abstract}
	\maketitle
	
	\vspace{-1em}
	\begingroup
	\small
	\leftskip=3pc
	\rightskip=3pc
	\noindent\textit{Keywords.} Anisotropic elasticity, boundary work,
	inverse boundary value problems, finite measurements, uniqueness
	at a reference tensor, sharp stability.\par
	\par
	\endgroup
	\vspace{1em}
	
	\section{Introduction}\label{sec:introduction}
	
	The work of the boundary traction against a prescribed displacement
	is a single scalar. We ask how many such measurements, together with
	one volume integral, suffice to decide whether a three-dimensional
	elastic body has a prescribed constant elasticity tensor $C_*$.
	
	All $21$ independent components may vary measurably in the interior.
	We choose displacements whose reference solutions are polynomials of
	degree at most two. We also measure the volume integral of the trace
	of the stiffness operator on symmetric strains.
	
	We determine the minimum number of work measurements, characterize
	all minimal families, and establish how the number and choice of
	displacements affect stability at $C_*$.
	
	\subsection{The direct problem in static elasticity}\label{subsec:measurements}
	
	Let $\Omega\subset\R^3$ be a nonempty bounded open set with Lipschitz
	boundary. On the six-dimensional strain space $V=\Sym(3)$ we use
	the Frobenius inner product
	\[
	E:F=\sum_{i,j=1}^3 E_{ij}F_{ij}.
	\]
	We write $|E|^2=E:E$ and use $G^*$ for the adjoint of a linear
	map $G$ on $V$. Classical elasticity tensors form the
	$21$-dimensional space
	\[
	\E=\{G\in\mathcal L(V):G^*=G\}.
	\]
	In Cartesian components, $(GE)_{ij}=G_{ijk\ell}E_{k\ell}$ with
	\[
	G_{ijk\ell}=G_{jik\ell}=G_{ij\ell k}=G_{k\ell ij}.
	\]\par
	Repeated Cartesian indices are summed from $1$ to $3$ unless fixed
	or included in an explicit sum. Indices labeling boundary displacements or basis
	elements are summed only when indicated. We write $I_V$ for the
	identity on $V$.
	
	Fix a positive definite constant tensor $C_*\in\E$. We consider
	elasticity tensors $C\in L^\infty(\Omega;\E)$ satisfying, for some $c>0$,
	\begin{equation}\label{eq:positivity}
		(C(x)E):E\ge c|E|^2 \qquad
		(E\in V,\ \text{a.e. }x\in\Omega).
	\end{equation}
	We denote the \emph{contrast} by $H=C-C_*$ and extend it by zero
	outside $\Omega$. Its divergence is defined in the sense of
	distributions by $(\Div H)_{ik\ell}=\partial_j H_{ijk\ell}$.
	For exact recognition we take
	\begin{equation}\label{eq:admissible-class}
		\mathfrak C_*=
		\{C\in L^\infty(\Omega;\E):
		\eqref{eq:positivity}\ \text{holds for some }c>0,\
		\supp H\Subset\Omega\}.
	\end{equation}
	The essential support of $H$ and the coercivity constant may depend
	on $C$. In particular, all sufficiently small bounded perturbations
	supported in an interior ball are admissible. The quadratic form
	$E\mapsto (H(x)E):E$ may change sign as the strain $E$ or the
	position $x$ varies.
	
	We use $(\nabla u)_{ij}=\partial_j u_i$,
	$(\nabla^2u)_{ijk}=\partial_j\partial_k u_i$ and
	$(\Div\sigma)_i=\partial_j\sigma_{ij}$, with the same index order
	for higher derivatives. The strain is
	$\eps(u)=(\nabla u+(\nabla u)^{\mathsf T})/2$.
	For any $C\in L^\infty(\Omega;\E)$ satisfying \eqref{eq:positivity}
	and any $f\in H^{1/2}(\partial\Omega;\R^3)$, let
	$u_{C,f}\in H^1(\Omega;\R^3)$ solve
	\begin{equation}\label{eq:dirichlet}
		\begin{cases}
			L_Cu:=\Div(C\eps(u))=0 & \text{in }\Omega,\\
			u=f & \text{on }\partial\Omega.
		\end{cases}
	\end{equation}
	The weak formulation is
	\begin{equation}\label{eq:intro-model}
		\int_\Omega (C\eps(u_{C,f})):\eps(v)\,\dd x=0
		\qquad(v\in H^1_0(\Omega;\R^3)).
	\end{equation}
	The trace theorem, Korn's inequality and coercivity give existence
	and uniqueness.
	
	The Dirichlet-to-Neumann map $\Lambda_C$ sends the prescribed
	boundary displacement $f$ to the corresponding traction $\Lambda_C f$ in $H^{-1/2}(\partial\Omega;\R^3)$. For any
	$g\in H^{1/2}(\partial\Omega;\R^3)$ and any $H^1$ lifting $v_g$
	of $g$, the associated bilinear form is
	\begin{equation}\label{eq:weak-dn}
		\mathcal B_C(f,g):=\langle\Lambda_C f,g\rangle_{\partial\Omega}
		=\int_\Omega(C\eps(u_{C,f})):\eps(v_g)\,\dd x .
	\end{equation}
	By the weak equation, the right-hand side is independent of the lifting.
	Taking $v_g=u_{C,g}$ shows that $\mathcal B_C$ is symmetric.
	Each prescribed displacement gives one work measurement,
	\begin{equation}\label{eq:work}
		W_C(f)=\mathcal B_C(f,f)
		=\int_\Omega (C\eps(u_{C,f})):\eps(u_{C,f})\,\dd x .
	\end{equation}
	
	\subsection{Polynomial boundary displacements and the trace integral}\label{subsec:work-trace}
	
	We choose the boundary displacements in advance using only $\Omega$
	and $C_*$. We write $u_f=u_{C_*,f}$ and $L_*=L_{C_*}$. The prescribed
	displacements are traces of vector polynomials $u$ on $\R^3$ of total
	degree at most two satisfying $L_*u=0$. The degree of $f$ is
	that of its reference solution $u_f$.
	
	For every $C$, adding a rigid motion $x\mapsto Sx+b$ with
	$S^{\mathsf T}=-S$ preserves both the strain and the work.
	Modulo these motions,
	the traces of degree at most two form $\mathscr A\oplus\mathscr Q_*$,
	where
	\begin{equation}\label{eq:polynomial-load-spaces}
		\begin{aligned}
			\mathscr A&=\{(Ex)|_{\partial\Omega}:E\in V\},\\
			\mathscr Q_*&=\{U|_{\partial\Omega}:U\text{ is homogeneous quadratic},
			\ L_*U=0\}.
		\end{aligned}
	\end{equation}
	By uniqueness in \eqref{eq:dirichlet}, two polynomial solutions of the reference system
	with the same boundary trace agree as polynomials. We identify
	each element of $\mathscr Q_*$ with its homogeneous quadratic
	representative $U$.
	
	For $f,g\in\mathscr A\oplus\mathscr Q_*$, polarization gives
	\[
	4\mathcal B_C(f,g)=W_C(f+g)-W_C(f-g).
	\]
	We call the restriction of $\mathcal B_C$ to $\mathscr A\oplus\mathscr
	Q_*$ the \emph{full polynomial boundary form}. Knowing this
	form is equivalent to knowing $W_C(f)$ for every $f$ in the
	space. Measuring the work for each basis element gives the diagonal
	entries of the matrix of $\mathcal B_C$ in that basis.
	
	The volume measurement involves the trace of the stiffness
	operator on $V$. For any Frobenius-orthonormal basis
	$E^1,\ldots,E^6$ of $V$, this trace is
	\begin{equation}\label{eq:trace}
		q(C)(x)=\Tr_V C(x)
		=\sum_{j=1}^6(C(x)E^j):E^j
		=\sum_{i,j=1}^3 C_{ijij}(x).
	\end{equation}
	Indeed, orthonormality gives
	$\sum_{\alpha=1}^6 E^\alpha_{ij}E^\alpha_{k\ell}
	=\frac{1}{2}(\delta_{ik}\delta_{j\ell}+\delta_{i\ell}\delta_{jk})$,
	and the last equality follows by the minor symmetries.
	We record the \emph{trace integral}
	\begin{equation}\label{eq:volume-observations}
		\T(C)=\int_\Omega q(C)\,\dd x .
	\end{equation}
	In the normalization of \eqref{eq:work}, $\T(C)$ is the sum of
	the energies of the six affine trial fields $x\mapsto E^jx$.
	For $f^j=(E^jx)|_{\partial\Omega}$, the equilibrium solution
	minimizes the energy among fields with trace $f^j$. Summing over
	$j$ yields the trace inequality associated with the variational
	bound on the apparent Dirichlet stiffness \cite[Eq.~(8.9)]{Milton},
	\[
	\sum_{j=1}^6 W_C(f^j)\le \T(C).
	\]
	Equality holds at $C_*$. More generally, Lemma~\ref{lem:divergence}
	shows that equality is equivalent to $\Div H=0$ in $\Omega$ and
	gives a quantitative estimate for $\Div H$ in terms of the energy
	difference under the uniform assumptions of
	Section~\ref{subsec:stability-setting}.
	We count the integral separately from the work measurements.
	
	\subsection{The inverse problem}\label{subsec:inverse}
	
	The unknown is $C\in\mathfrak C_*$.
	We fix an ordered family of boundary displacements
	$\boldsymbol f=(f_1,\ldots,f_m)\in(\mathscr A\oplus\mathscr Q_*)^m$,
	allowing repetitions. The data are
	\begin{equation}\label{eq:intro-observations}
		\mathfrak F_{\boldsymbol f}(C)
		=\big(W_C(f_1),\ldots,W_C(f_m),\T(C)\big).
	\end{equation}
	
	\begin{definition}\label{def:recognition}
		We say that $\boldsymbol f$ \emph{recognizes} $C_*$ with $\T$ if
		\begin{equation}\label{eq:inverse-problem}
			\{C\in\mathfrak C_*:
			\mathfrak F_{\boldsymbol f}(C)=
			\mathfrak F_{\boldsymbol f}(C_*)\}=\{C_*\}.
		\end{equation}
		Such a family is \emph{minimal} if it has the smallest cardinality
		among all families of boundary displacements of degree at most two
		that recognize $C_*$ with $\T$.
	\end{definition}
	
	Each $f_j$ may have both an affine and a homogeneous quadratic
	part. Theorem~\ref{thm:minimal} shows that the minimum number of
	work measurements is nine. For $m=9$, the uniqueness condition
	\eqref{eq:inverse-problem} forces exactly six of the prescribed
	displacements to lie in $\mathscr A$. The corresponding constant
	strains form an orthonormal basis of $V$ after rescaling. The other
	three displacements have linearly independent components in
	$\mathscr Q_*$ and arbitrary affine parts. Theorem~\ref{thm:classify}
	characterizes the triples of quadratic parts that yield recognition.
	
	For inexact data, we determine the sharp stability exponent for
	each minimal family and characterize the families of ten displacements
	that improve on the optimal rate for nine.
	
	\subsection{Stability at the reference tensor}\label{subsec:stability-setting}
	
	We compare the $H^{-s}$ norm of the contrast, $s\ge0$, with
	the discrepancy between the data for $C$ and $C_*$. With
	$\Delta W=W_C-W_{C_*}$ and $\Delta\Lambda=\Lambda_C-\Lambda_{C_*}$,
	we define the discrepancy for a fixed family $\boldsymbol f$ by
	\begin{equation}\label{eq:common-errors}
		d_{\boldsymbol f,\T}=|\T(C)-\T(C_*)|
		+\sum_{j=1}^m|\Delta W(f_j)|.
	\end{equation}
	Rescaling the prescribed displacements by fixed nonzero factors
	changes this discrepancy
	by at most constant factors.
	
	Fix $c,M>0$ and assume that
	\begin{equation}\label{eq:uniform-class-bounds}
		c|E|^2\le(C(x)E):E\le M|E|^2
		\qquad(E\in V,\ \text{a.e. }x\in\Omega).
	\end{equation}
	The same bounds apply to $C_*$. For a fixed compact set
	$\Sigma\Subset\Omega$, we assume that
	\begin{equation}\label{eq:fixed-support}
		\supp H\subset\Sigma .
	\end{equation}
	For sharpness we assume in addition that $\Sigma$ contains a ball
	and that $\min\{\lambda_{\min}(C_*)-c,\,M-\lambda_{\max}(C_*)\}>0$.
	Any perturbation supported in that ball whose $L^\infty$ operator
	norm is smaller than this margin preserves \eqref{eq:uniform-class-bounds}.
	
	All Sobolev norms of $H$ are inhomogeneous norms on $\R^3$ of
	its zero extension, with the Hilbert--Schmidt norm on tensor
	values. We specify the Fourier convention in
	Section~\ref{subsec:polynomial-preliminaries}.
	For $r>0$ we impose the additional a priori bound
	\begin{equation}\label{eq:prior}
		\|H\|_{H^r}\le M_r,\qquad M_r>0 .
	\end{equation}
	The case $r=0$ uses only the $L^2$ bound supplied by
	\eqref{eq:uniform-class-bounds}.
	Thus $r$ specifies the a priori regularity of the contrast, while
	$s$ specifies the Sobolev norm in which stability is measured.
	
	We write $A\lesssim B$ if $A\le K B$ for a constant $K$ independent
	of the variables under consideration, and $A\asymp B$ if
	$A\lesssim B$ and $B\lesssim A$. Subscripts indicate the permitted
	dependence of the constants.
	
	\begin{definition}\label{def:stability-exponents}
		Fix a data discrepancy $d$ and indices $r,s\ge0$ with $r+s>0$.
		An exponent $\theta>0$ is \emph{attainable} if
		\begin{equation}\label{eq:stability-at-reference}
			\|H\|_{H^{-s}}\lesssim d^\theta\qquad(0\le d\le1)
		\end{equation}
		uniformly over the prescribed class of tensors. The largest
		attainable exponent for the given discrepancy and indices, if it
		exists, is the \emph{sharp} exponent.
	\end{definition}
	
	The constant in \eqref{eq:stability-at-reference} may depend on
	$\theta,\Omega,C_*,c,M,r,s$, the family of boundary displacements
	or the polynomial basis and, when applicable, $\Sigma,M_r$.
	It is independent of $C$ and $d$. The boundary displacements
	remain fixed as $d\to0$.
	
	To compare these measurements with the full polynomial boundary form, fix
	a basis $(h_i)_{i=1}^{21}$ of $\mathscr A\oplus\mathscr Q_*$.
	The dimension count is given in
	Section~\ref{subsec:polynomial-preliminaries}. Set
	\[
	d_{\mathrm{pol}}(C)=
	\left(\sum_{1\le i\le j\le21}
	\big|\langle\Delta\Lambda h_i,h_j\rangle_{\partial\Omega}\big|^2
	\right)^{1/2}.
	\]
	This norm counts each upper-triangular entry once. A change of basis gives
	an equivalent norm.
	
	\subsection{Relation to previous work}\label{subsec:previous-work}
	
	Identifying a prescribed elasticity tensor and distinguishing
	arbitrary pairs of nearby tensors are different inverse problems. In
	a ball, nine suitably chosen boundary work measurements and the
	volume integral of the stiffness trace identify a prescribed
	constant isotropic tensor. Yet every neighborhood of this tensor in
	the essential supremum norm contains two distinct admissible tensors
	with identical trace integrals and identical polynomial boundary
	forms.
	
	\emph{Recognition and pairwise uniqueness.}
	This distinction also arises in analytic models~\cite{Sontag}. For
	certain finite-dimensional models, the known upper bound on the
	number of random scalar measurements is smaller for the
	identification of a fixed parameter than for pairwise
	uniqueness~\cite{APSS}. In anisotropic elasticity, fixing one tensor
	can determine whether any finite family of measurements suffices.
	
	At a constant isotropic background, the linearized static
	Dirichlet-to-Neumann map determines perturbations of both Lam\'e
	parameters~\cite{Ikehata} and, more generally, transversely
	isotropic perturbations with a known symmetry axis~\cite{YZ}. When
	all 21 stiffness components may vary, every interior ball supports a
	nonzero smooth perturbation in the kernel. For a bounded connected
	domain with smooth boundary, our earlier work~\cite{DDE} gives a
	criterion for an arbitrary positive definite constant background.
	The kernel on compactly supported perturbations is nontrivial
	precisely when the acoustic determinant is the cube of a positive
	definite quadratic form.
	
	Reference~\cite{DDE} also relates this kernel to local pairwise
	uniqueness from finitely many boundary work measurements. The
	perturbations are supported in a fixed compact interior set
	containing a ball, and their normalized differences satisfy a
	uniform H\"older bound. Under these assumptions, a finite family
	providing local uniqueness exists precisely when the linearized
	kernel contains no nonzero admissible difference. The same condition
	characterizes local Lipschitz stability.
	
	For the isotropic background in the opening example, the
	construction in~\cite{DDE} gives two nearby tensors whose polynomial
	boundary forms agree and whose difference belongs to the linearized
	kernel. At the reference tensor, the first variation of the trace
	integral equals the sum of the first variations of the six affine
	work measurements and therefore vanishes on this kernel. By
	linearity, the two trace integrals agree exactly. Both tensors vary
	in this construction.
	
	Along any given nonzero smooth kernel direction, a suitable affine
	boundary displacement detects a departure from the reference tensor
	through a strict decrease in boundary work~\cite{DDE}. The
	displacement may depend on the direction. In the present paper, we
	select nine boundary displacements using only the domain and the
	prescribed positive definite constant tensor. Together with the
	trace integral, the corresponding work measurements identify the
	reference tensor throughout the admissible class without sign,
	smallness, or relative H\"older conditions on the contrast.
	
	\emph{Full and partial boundary data.}
	In time-dependent isotropic elasticity on a smooth strictly convex
	domain, the full boundary response over a sufficiently long
	observation interval identifies a homogeneous medium among smooth
	isotropic media~\cite{ISY}. For two possibly inhomogeneous isotropic
	media, the full response determines both Lam\'e parameters and the
	density when the observation time exceeds twice the larger of the
	two shear-wave filling times~\cite{DDDZ}. The same work proves
	uniqueness at a single positive nonresonant frequency when the
	traction is known for every prescribed boundary displacement.
	
	In static elasticity, polarization recovers the full
	Dirichlet-to-Neumann map from the work for every boundary
	displacement, as in the foundational formulation of the conductivity
	inverse problem~\cite{Calderon}. For three-dimensional isotropic
	elasticity, the full boundary map determines the boundary Taylor
	series of both smooth Lam\'e parameters on a smooth bounded
	domain~\cite{NU95}. The interior uniqueness result in~\cite{NU94},
	as corrected in~\cite{NU03}, requires smallness of the gradient of
	the shear modulus and sufficiently many of its derivatives. A
	related perturbative result is given in~\cite{ER}.
	
	Under uniform strong convexity, the full static boundary map
	determines both smooth Lam\'e parameters without additional
	smallness or symmetry assumptions~\cite{DDU,OpenAI}.
	Reference~\cite{LLLN} gives a constructive procedure for recovering
	both moduli. In~\cite{DDS} we obtained logarithmic stability in the
	supremum norm under uniform strong convexity and a priori regularity
	bounds through order 22, without prescribed boundary values of the
	parameters. In the present setting, the tensors agree near the
	boundary by assumption, and the H\"older estimates compare a medium
	with a prescribed reference tensor in a weaker norm.
	
	Partial Cauchy data determine both Lam\'e parameters when the shear
	moduli are constant and the first Lam\'e parameters agree on the
	inaccessible boundary~\cite{IUY}. They also determine certain
	variable shear moduli, including axisymmetric ones~\cite{CJLT}. In
	these settings, the accessible boundary supports an
	infinite-dimensional family of prescribed boundary displacements.
	
	\emph{Finite measurements.}
	Even with finitely many boundary excitations, each response may
	still be a function on the boundary. For example, finitely many
	Neumann traces determine a Schr\"odinger potential belonging to a
	prescribed finite-dimensional space~\cite{AS19}. A known reference
	potential allows one to choose boundary excitations that yield local
	Lipschitz stability~\cite{AS22}. Sufficient conditions for
	finite-dimensional projections of boundary observations to preserve
	Lipschitz stability are given in~\cite{AS}.
	
	A boundary work measurement records a single scalar. The prescribed
	displacement serves both as the boundary input and as the test
	function against which the resulting traction is paired.
	
	The parameter space is finite-dimensional when the elasticity tensor
	is constant on each cell of a known finite partition. For isotropic
	cells, Lipschitz stability holds under suitable assumptions on flat
	interface patches~\cite{BFV} or on interfaces with H\"older
	continuous normals~\cite{BFMRV}. For ordered pairs in bounded
	finite-dimensional classes, monotonicity arguments yield Lipschitz
	estimates under additional regularity assumptions~\cite{EHMR}.
	
	In piecewise homogeneous anisotropic elasticity, the boundary data
	determine the tensor in cells accessible from a curved measurement
	patch through a chain of curved interface patches~\cite{CHN}. On
	compact parameter sets, finitely many localized boundary pairings
	provide pairwise H\"older stability in such cells~\cite{Carstea}.
	Each mixed pairing can be recovered from two boundary work values by
	polarization. In the present paper, the admissible contrasts form an
	infinite-dimensional class even when supported in a single interior
	ball. Among polynomial boundary displacements of degree at most two,
	we determine the minimum number of work measurements needed for
	recognition with the trace integral and the sharp stability exponent
	for each minimal family.
	
	\emph{The trace integral and the choice of displacements.}
	The trace integral determines the volume of an inclusion of known
	constant stiffness whenever the two phases have different stiffness
	traces. A single boundary work measurement provides two-sided volume
	bounds when the inclusion is uniformly stiffer or softer than the
	surrounding material~\cite{AMR}. For two homogeneous isotropic
	phases, separate measurements yield upper and lower volume
	bounds~\cite{CW}. When stiff and soft inclusions coexist,
	monotonicity tests can determine whether a trial set contains all
	inclusions, provided that the background satisfies unique
	continuation~\cite{EGH}.
	
	Here a nonzero contrast may have zero trace everywhere. The volume
	integral enters the identification argument through a variational
	bound~\cite{Milton}. It is the sum of the energies of six affine
	trial fields whose strains form an orthonormal basis. The six work
	values are the corresponding minimum energies. Agreement with the
	reference data forces all six trial fields to minimize the energy.
	Consequently, the contrast is divergence free.
	
	Perturbations that preserve boundary measurements illustrate the
	additional information supplied by the trace integral. A coated
	sphere can be neutral under arbitrary combinations of uniform
	hydrostatic and shear loading~\cite{CP}. In planar conductivity,
	selected point-electrode measurements can be preserved by adjusting
	a small perturbation~\cite{CHS}. In
	Appendix~\ref{sec:volume-appendix}, we construct perturbations
	acting only on volumetric strain that preserve the entire polynomial
	boundary form while increasing the trace integral to second order.
	
	Affine and quadratic fields have also been used to reconstruct
	anisotropic elasticity tensors from internal displacement
	measurements~\cite{BMU}. In that setting, the measured displacement
	fields and their derivatives provide a pointwise rank condition.
	Here we first establish from the boundary work measurements and the
	trace integral that the reference displacement fields remain in
	equilibrium.
	
	The choice of individual boundary displacements matters because
	their work values alone do not, in general, determine the mixed
	pairings needed to evaluate the work of linear combinations. In one
	example, an arbitrarily small change in the tenth displacement can
	halve the sharp stability exponent in a negative Sobolev norm while
	leaving the first nine displacements and the span of the family
	unchanged.

	\section{Main theorems}\label{sec:main-results}
	
	In this section and the next, the boundary displacements have
	degree at most two and the data include the trace integral unless
	otherwise stated.
	
	By Proposition~\ref{prop:volume-necessity}, every ball
	$B\Subset\Omega$ supports arbitrarily small smooth perturbations
	of $C_*$ that preserve the full polynomial boundary form and
	strictly increase the trace integral.
	
	\begin{theorem}\label{thm:minimal}
		For every positive definite constant elasticity tensor $C_*$,
		there exist nine boundary displacements $f_1,\ldots,f_9$ of degree
		at most two with the following property. If $C\in\mathfrak C_*$ satisfies
		\begin{equation}\label{eq:main-recognition}
			\begin{aligned}
				W_C(f_j)&=W_{C_*}(f_j) &&(1\le j\le9),\\
				\T(C)&=\T(C_*),
			\end{aligned}
		\end{equation}
		then $C=C_*$ almost everywhere in $\Omega$.
		Every family of boundary displacements of degree at most two
		that recognizes $C_*$ with $\T$ has at least nine members. In
		the case of equality, six reference solutions are affine and
		their strains form an orthonormal basis of $V$ after rescaling.
		The remaining three reference solutions have linearly independent
		quadratic parts.
	\end{theorem}
	
	The lower bound of nine holds for arbitrary mixtures of affine
	and quadratic displacements. For inexact data, we ask how the
	optimal stability exponent depends on the number of work measurements.
	
	\begin{theorem}\label{thm:stability}
		Fix $r,s\ge0$ with $r+s>0$. Assume \eqref{eq:uniform-class-bounds}
		and \eqref{eq:fixed-support}, and impose \eqref{eq:prior} for $r>0$.
		For every integer $m\ge9$ there exists a family of at most $m$ boundary displacements of degree at
		most two for which the work measurements,
		together with $\T$, attain the exponent
		\begin{equation}\label{eq:optimal-count}
			\Theta_m(r,s)=
			\begin{cases}
				\displaystyle\frac14\min\left\{1,\frac{r+s}{r+2}\right\}
				& m=9,\\[6pt]
				\displaystyle\frac14\min\left\{1,\frac{r+s}{r+1}\right\}
				& m\ge10 .
			\end{cases}
		\end{equation}
		A single ordered family of ten boundary displacements suffices
		for every admissible pair $(r,s)$. With $\T$ included in the
		data, the first nine work measurements attain $\Theta_9(r,s)$
		and all ten attain $\Theta_{10}(r,s)$.
		
		If the bounds are strict at $C_*$ and $\Sigma$ contains a ball,
		$\Theta_m(r,s)$ is the largest exponent attainable with at most
		$m$ such boundary displacements and the trace integral. The exponent
		$\Theta_{10}(r,s)$ is also sharp for the full polynomial boundary form
		with discrepancy $d_{\mathrm{pol}}+|\T(C)-\T(C_*)|$. It remains sharp
		for $d_{\mathrm{pol}}$ alone on the subclass $q(C)=q(C_*)$ a.e.
	\end{theorem}
	
	Under the sharpness assumptions, the following table compares
	the optimal exponents for $H^{-s}$ stability with $r=0$ and
	for $L^2$ stability under \eqref{eq:prior}.
	\[
	\begin{array}{c@{\qquad}c@{\qquad}c}
		(r,s) & \Theta_9(r,s) & \Theta_{10}(r,s)\\[2pt]\hline
		\rule{0pt}{2.7ex} (0,s),\quad 0<s\le1 & s/8 & s/4\\[4pt]
		(r,0),\quad r>0 & \displaystyle\frac{r}{4(r+2)} & \displaystyle\frac{r}{4(r+1)}
	\end{array}
	\]
	
	By \eqref{eq:optimal-count}, the tenth measurement improves the
	optimal exponent precisely when $s<2$. For $s\ge2$, both exponents
	equal $1/4$.
	
	Families with the same span can have different sharp exponents,
	since the work of a linear combination generally involves unmeasured
	mixed pairings. Section~\ref{sec:families} classifies minimal families,
	determines their sharp exponents and gives a criterion for improvement
	with a tenth measurement.

	\section{Classification of measurement families}\label{sec:families}
	
	\subsection{Recognition from nine work measurements}\label{subsec:choice-loads}
	
	\begin{samepage}
		In view of Theorem~\ref{thm:minimal}, we consider reference
		displacements of the form
		\begin{equation}\label{eq:minimal-family}
			E^1x,\ldots,E^6x,\qquad A_1x+U_1,\ A_2x+U_2,\ A_3x+U_3 ,
		\end{equation}
		where $(E^j)_{j=1}^6$ is a Frobenius-orthonormal basis of $V$,
		$A_a\in V$ and $U_a\in\mathscr Q_*$. Recognition is characterized
		by a rank condition and an energy condition on the triple
		$(U_1,U_2,U_3)$.\par
	\end{samepage}
	
	We write $T=\nabla^2U$ for the constant Hessian of a quadratic
	field $U$. For any array $T$ symmetric in its last two indices,
	we define the contraction $F_GT$ by
	\begin{equation}\label{eq:quadratic-equilibrium}
		(F_GT)_i=G_{ijk\ell}T_{kj\ell}\qquad(G\in\E).
	\end{equation}
	For a tensor field $D$, the contraction acts pointwise, so that
	$(F_DT)(x)=F_{D(x)}T$.
	The equilibrium condition for $U$ is $F_{C_*}T=0$.
	
	For each $\xi\in\R^3\setminus\{0\}$, the transverse space is
	\begin{equation}\label{eq:transverse-definition}
		\E_\xi=\{G\in\E:\xi_jG_{ijk\ell}=0\text{ for all }i,k,\ell\}.
	\end{equation}
	By the symmetries of $G$, $F_GT\in\xi^\perp$ for $G\in\E_\xi$.
	We equip $\E$ with the Hilbert--Schmidt norm $|G|$. For a family
	$\boldsymbol T=(T^1,\ldots,T^m)$ of Hessians $T^a=\nabla^2U_a$, define
	\[
	\mathcal A_{\boldsymbol T}(\xi)\colon\E_\xi\longrightarrow(\xi^\perp)^m,
	\qquad G\longmapsto(F_GT^a)_{a=1}^m .
	\]
	Its least singular value, with zero included if the kernel is
	nontrivial, is
	\[
	\sigma_{\boldsymbol T}(\xi)=
	\min_{\substack{G\in\E_\xi\\ |G|=1}}
	\left(\sum_{a=1}^m|F_GT^a|^2\right)^{1/2}.
	\]
	In local orthonormal frames, the entries of
	$\mathcal A_{\boldsymbol T}(\omega)$ depend continuously on $\omega$.
	Hence $\sigma_{\boldsymbol T}$ is continuous on $S^2$ and attains
	its maximum and minimum there.
	For the triple in \eqref{eq:minimal-family}, the rank condition
	requires $\mathcal A_{\boldsymbol T}(\omega)$ to be injective
	in at least one direction. Equivalently,
	\begin{equation}\label{eq:joint-rank}
		\max_{\omega\in S^2}\sigma_{\boldsymbol T}(\omega)>0 .
	\end{equation}
	
	For a polynomial displacement $u$ of degree at most two, the matrix
	$J_u=\nabla\Curl u$ is constant and depends only on the homogeneous
	quadratic part of $u$. For two such displacements define
	\[
	Q(u,v)=-\Tr(J_uJ_v),\qquad Q(u)=Q(u,u).
	\]
	For the triple in \eqref{eq:minimal-family}, write $J_a=J_{U_a}$ and
	$Q_a=Q(U_a)$. As shown in Section~\ref{subsec:moment-inertia},
	$Q_1,Q_2,Q_3$ are the coefficients of a common scalar moment in
	the three work identities.
	
	\begin{samepage}
		The triple $(U_1,U_2,U_3)$ satisfies the \emph{energy condition}
		if at least one of the following holds.\par
		\noindent There exist positive weights $p_1,p_2,p_3$ such that
		\begin{equation}\label{eq:positive-cancellation}
			p_1Q_1+p_2Q_2+p_3Q_3=0.
		\end{equation}
		Alternatively, for some $j\in\{1,2,3\}$,
		\begin{equation}\label{eq:zero-moment-coefficient}
			Q_j=0\qquad\text{and}\qquad J_j\ne0.
		\end{equation}
		\par
	\end{samepage}
	
	\begin{theorem}\label{thm:classify}
		Let $\boldsymbol f$ be a family of nine boundary displacements
		of degree at most two. We allow permutations, nonzero rescalings
		and the addition of rigid motions. The family recognizes $C_*$
		with $\T$ if and only if the reference displacements can be brought
		by these operations to the form \eqref{eq:minimal-family} with a
		quadratic triple satisfying the rank condition \eqref{eq:joint-rank}
		and at least one of the alternatives \eqref{eq:positive-cancellation}
		and \eqref{eq:zero-moment-coefficient}.
		The affine parts $A_ax$ of the last three displacements are
		arbitrary.
		One may take $A_a=0$ and choose the $U_a$ with coefficients rational
		in the entries of $C_*$ so that $Q$ vanishes on their entire span.
	\end{theorem}
	
	\subsection{Sharp stability for minimal families}\label{subsec:minimal-stability}
	
	For a minimal family, two quantities associated with each quadratic
	field in \eqref{eq:minimal-family} determine the sharp stability
	exponent. The first is the exponent $\gamma_a$ in the estimate for
	$\|F_HT^a\|_{H^{-1}(\R^3)}$ proved in
	Corollary~\ref{cor:three-sources}. It is given by
	\begin{equation}\label{eq:energy-exponents}
		\gamma_a=
		\begin{cases}
			1/4 & \text{if \eqref{eq:positive-cancellation} holds or } Q_a=0,\\
			1/8 & \text{otherwise}.
		\end{cases}
	\end{equation}
	
	The second quantity, $k_a$, determines which Sobolev norm of a
	divergence-free contrast $D$ is controlled by $F_DT^a$ when the
	other two contractions vanish.
	Let $B_1$ be the open unit ball in $\R^3$.
	In the following estimate both Sobolev norms are taken on
	$\R^3$ after extension by zero.
	We define $k_a$ as the infimum of all $\kappa\ge0$ for which
	there exists a constant $C_\kappa$ such that
	\begin{equation}\label{eq:single-output-index}
		\|D\|_{H^{-\kappa}}\le C_\kappa\|F_DT^a\|_{H^{-1}}
	\end{equation}
	for every $D\in C_c^\infty(B_1;\E)$ with $\Div D=0$ and
	$F_DT^b=0$ for $b\ne a$. The constant may depend on $\kappa$, the
	triple and $a$, and is uniform over the test fields. We set
	$\inf\varnothing=+\infty$.
	For a triple satisfying the rank and energy conditions of
	Section~\ref{subsec:choice-loads},
	Proposition~\ref{prop:column-indices} shows that the infimum
	is attained and has the same value on every open ball of finite
	radius. In particular, $1\le k_a\le10$. Relative to the $H^{-1}$
	norm of $F_DT^a$ in \eqref{eq:single-output-index}, the loss is
	$k_a-1$ derivatives.
	
	\begin{theorem}
		\label{thm:fixed-family}
		Let $r,s\ge0$ with $r+s>0$.
		Assume \eqref{eq:uniform-class-bounds} and \eqref{eq:fixed-support},
		with \eqref{eq:prior} when $r>0$.
		Fix a minimal family $\boldsymbol f$ of nine boundary displacements
		as in
		Theorem~\ref{thm:classify}.
		For $d=d_{\boldsymbol f,\T}$, the exponents \eqref{eq:energy-exponents}
		and the indices \eqref{eq:single-output-index} give
		\eqref{eq:stability-at-reference} with
		\begin{equation}\label{eq:all-triple-power}
			\theta=\min_{1\le a\le3}
			\left[\gamma_a\min\left\{1,\frac{r+s}{r+k_a}\right\}\right].
		\end{equation}
		This formula allows arbitrary affine parts $A_a x$ in
		\eqref{eq:minimal-family}. If the bounds are strict at $C_*$
		and $\Sigma$ contains a ball, the exponent is sharp even on the
		subclass $\T(C)=\T(C_*)$.
	\end{theorem}
	
	Each exponent $\gamma_a$ is paired with the index $k_a$ of
	the same field. Under the sharpness assumptions, the family
	attains $\Theta_9(r,s)$ for every admissible pair $(r,s)$ precisely
	when all three $\gamma_a$ equal $1/4$ and $\max_a k_a=2$,
	as shown in \eqref{eq:optimal-design} below.
	
	\subsection{Optimal families of ten boundary displacements}\label{subsec:tenth-result}
	
	Under the sharpness assumptions of Theorem~\ref{thm:stability},
	fix $r,s\ge0$ with $r+s>0$. To determine which families improve
	on the optimal rate for nine measurements, we compare their
	\emph{stability moduli} at $C_*$. For a fixed family $\boldsymbol f$ and
	$\delta\ge0$, we define
	\[
	\mathcal W_{\boldsymbol f}(\delta)=
	\sup\bigl\{\|C-C_*\|_{H^{-s}}:d_{\boldsymbol f,\T}(C)\le\delta\bigr\},
	\]
	where $C$ ranges over the tensors satisfying
	\eqref{eq:uniform-class-bounds} and \eqref{eq:fixed-support},
	with \eqref{eq:prior} imposed when $r>0$.
	In $\mathcal W_{\boldsymbol f}^0$ we also require $\T(C)=\T(C_*)$.
	If a nonzero contrast in the prescribed class gives the reference
	data, both moduli stay bounded away from zero as $\delta\downarrow0$.
	All comparisons below are for a fixed family in this limit.
	
	The transformations in Theorem~\ref{thm:classify} preserve the
	data discrepancy up to fixed factors. We require that, after such
	transformations, the family can be written as
	$f^1,\ldots,f^6,g_1,\ldots,g_4$ with reference fields
	$u_{f^j}$ and $u_i=u_{g_i}$ of the form
	\begin{equation}\label{eq:ten-affine}
		\begin{aligned}
			u_{f^j}(x)&=E^jx &&(1\le j\le6),\\
			u_i(x)&=A_ix+U_i(x) &&(1\le i\le4),
		\end{aligned}
	\end{equation}
	where $(E^j)_{j=1}^6$ is a Frobenius-orthonormal basis of $V$.
	The matrices $A_i\in V$ are arbitrary and the $U_i$ are
	homogeneous quadratic reference solutions, possibly zero.
	
	\begin{samepage}
		Write $T^i=\nabla^2 U_i$, $Q_i=Q(U_i)$ and
		$\boldsymbol T=(T^1,T^2,T^3,T^4)$.
		The rank condition for the four quadratic parts requires
		$\mathcal A_{\boldsymbol T}(\omega)$ to be injective in every
		direction. Equivalently,
		\begin{equation}\label{eq:four-rank-test}
			\min_{\omega\in S^2}\sigma_{\boldsymbol T}(\omega)>0 .
		\end{equation}
		The energy condition requires the existence of positive weights
		$p_1,\ldots,p_4$ satisfying
		\begin{equation}\label{eq:four-energy-test}
			\sum_{i=1}^4 p_i Q_i=0 .
		\end{equation}
		Such weights exist precisely when the coefficients $Q_1,\ldots,Q_4$
		take both positive and negative values or all vanish.\par
	\end{samepage}
	
	\begin{theorem}\label{thm:tenth-test}
		Under the sharpness assumptions of Theorem~\ref{thm:stability},
		let $r,s\ge0$ with $r+s>0$, and let $\boldsymbol f$ be any fixed
		family of ten boundary displacements of degree at most two. If the family admits a
		representation \eqref{eq:ten-affine} satisfying the rank and
		energy conditions \eqref{eq:four-rank-test} and
		\eqref{eq:four-energy-test}, then
		\[
		\mathcal W_{\boldsymbol f}^0(\delta)\asymp
		\mathcal W_{\boldsymbol f}(\delta)\asymp\delta^{\Theta_{10}(r,s)} .
		\]
		For every other family,
		\[
		\mathcal W_{\boldsymbol f}(\delta)\ge
		\mathcal W_{\boldsymbol f}^0(\delta)\gtrsim\delta^{\Theta_9(r,s)} .
		\]
		In particular, for $s<2$, the improved estimate
		\[
		\mathcal W_{\boldsymbol f}(\delta)=o(\delta^{\Theta_9(r,s)})
		\qquad(\delta\downarrow0)
		\]
		holds if and only if $\boldsymbol f$ admits a representation
		\eqref{eq:ten-affine} satisfying \eqref{eq:four-rank-test} and
		\eqref{eq:four-energy-test}.
		Every family satisfying this criterion attains $\Theta_{10}(r,s)$.
	\end{theorem}
	
	If the criterion fails, a nonzero contrast may yield the reference
	data. Corollary~\ref{cor:tenth-extension} shows that the lower bound
	with exponent $\Theta_9(r,s)$ is sharp whenever the first nine
	displacements form a minimal family satisfying \eqref{eq:optimal-design}.
	
	The \hyperref[ex:fixed-span]{example} in
	Section~\ref{subsec:extension} shows that an arbitrarily small
	change in the tenth displacement can alter the sharp exponent
	while preserving the span of the family. Corollary~\ref{cor:stable-ten}
	determines when the optimal exponent persists under all sufficiently
	small perturbations of the four quadratic fields.
	
	\subsection{Structure of the proofs}\label{subsec:proof-ideas}
	
	Section~\ref{sec:energy} converts the data into equations for $H$.
	If the trace integral and the six affine work measurements in
	\eqref{eq:minimal-family} agree with their reference values, then
	$\Div H=0$. The three remaining work identities involve a common
	scalar moment. If \eqref{eq:positive-cancellation} or
	\eqref{eq:zero-moment-coefficient} holds, Corollary~\ref{cor:three-sources}
	shows that agreement of these three measurements with their
	reference values implies $F_HT^a=0$ for $1\le a\le3$.
	
	Section~\ref{sec:recognition} proves Theorems~\ref{thm:minimal}
	and~\ref{thm:classify}. At each nonzero frequency the divergence
	constraint leaves six unknowns, and each quadratic field supplies
	at most two independent equations. By Proposition~\ref{prop:rank-recognition},
	recognition therefore requires at least three linearly independent
	quadratic parts.
	
	In Proposition~\ref{prop:two-point} we use the second variation of
	the work to derive a two-point identity for the reference strains
	of any family of at most ten displacements that recognizes $C_*$
	with $\T$. Its matrix form \eqref{eq:affine-range} shows that the
	span of these strains contains every constant strain. The dimension
	count \eqref{eq:work-count} then gives $m\ge9$. For $m=9$, the
	reference strains are linearly independent, and the same identity
	forces exactly six of them to be constant, as shown in
	Section~\ref{subsec:classification}.
	
	Section~\ref{sec:polynomial-stability} constructs the ordered family
	in Theorem~\ref{thm:stability} and proves the upper estimates.
	The transverse map for three quadratic fields must lose rank in
	some directions. A suitable fourth field restores injectivity in
	every direction and gains one derivative in the stability estimate.
	
	Section~\ref{sec:fixed} proves Theorem~\ref{thm:fixed-family}
	by isolating each contraction in turn.
	Section~\ref{sec:full-form} combines the resulting bounds for nine
	measurements with a sharpness result for the full polynomial
	boundary form to complete the proof of Theorem~\ref{thm:stability}.
	It then proves Theorem~\ref{thm:tenth-test}.
	Appendix~\ref{sec:volume-appendix} constructs perturbations that
	preserve the full polynomial boundary form and increase the trace
	integral.
	
	\section{Analytical preliminaries}\label{sec:energy}
	
	We first identify the space of polynomial boundary displacements. We then express
	the change in work as a linear functional of the contrast minus
	a nonnegative correction energy. For affine and quadratic fields
	this identity yields the divergence and contraction estimates
	used in both the uniqueness and the stability proofs.
	
	\subsection{Polynomial boundary displacements and the acoustic matrix}\label{subsec:polynomial-preliminaries}
	
	For $E,F,X\in V$ let $(E\otimes F)X=(F:X)E$.
	We write $\|f\|_\partial=\|f\|_{H^{1/2}(\partial\Omega;\R^3)}$.
	For a normed space $X$, a remainder $R=O_X(b)$ satisfies
	$\|R\|_X\lesssim b$. Let $e_1,e_2,e_3$ be the Cartesian unit
	vectors and $I_3$ the identity on $\R^3$. For $E,F\in V$ put
	$E\odot_V F=(E\otimes F+F\otimes E)/2$.
	We work over the reals. In Fourier calculations we extend the
	contractions by complex bilinearity and use Hermitian norms.
	For $G$ in the complexification of
	$\E$, the minor symmetries allow us to extend $G$ by zero on
	skew matrices. Thus
	\[
	\begin{aligned}
		|G|^2:=\|G\|_{\mathrm{HS}}^2
		&=\sum_{i,j,k,\ell=1}^3|G_{ijk\ell}|^2,\\
		\|G\|_{\mathcal L(V)}&\le |G|\le\sqrt{6}\,\|G\|_{\mathcal L(V)} .
	\end{aligned}
	\]
	
	For a stiffness or perturbation field $D$ we write
	\[
	\|D\|_\infty=\|D\|_{L^\infty}
	=\operatorname*{ess\,sup}_x\|D(x)\|_{\mathcal L(V)} .
	\]
	For vectors and arrays we use the Euclidean norm, counting all ordered
	components of each derivative. The $C^k$ norm of a smooth,
	compactly supported perturbation is that of its zero extension,
	$\|D\|_{C^k}=\max_{|\alpha|\le k}\sup_x|\partial^\alpha D(x)|$.
	
	We use the Fourier transform and Sobolev norms
	\begin{equation}\label{eq:fourier-sobolev}
		\begin{aligned}
			\widehat H(\xi)&=\int_{\R^3}e^{-\mathrm i x\cdot\xi}H(x)\,\dd x,\\
			\|H\|_{H^t}^2&=(2\pi)^{-3}\int_{\R^3}
			(1+|\xi|^2)^t\|\widehat H(\xi)\|_{\mathrm{HS}}^2\,\dd\xi .
		\end{aligned}
	\end{equation}
	
	For a positive definite $A\in\E$ define the acoustic matrix by
	$\Gamma_A(\xi)_{ik}=A_{ijk\ell}\xi_j\xi_\ell$. If $A\ge cI_V$,
	then for $S=b\odot\xi=(b\otimes\xi+\xi\otimes b)/2$ we have
	\[
	b\cdot\Gamma_A(\xi)b=(AS):S
	\ge\frac{c}{2}\bigl(|b|^2|\xi|^2+(b\cdot\xi)^2\bigr).
	\]
	Thus $\Gamma_A(\xi)$ is invertible for $\xi\ne0$. We abbreviate
	$\Gamma=\Gamma_{C_*}$ and $p_*(\xi)=\det\Gamma(\xi)$, so that
	$L_*=\Gamma(\partial)$.
	
	For any unit $n$ and $y\in\R^3$,
	\[
	L_*\left(\frac{1}{2}(x\cdot n)^2\Gamma(n)^{-1}y\right)=y .
	\]
	Hence $L_*$ has rank three on the $18$-dimensional space of
	homogeneous quadratic vector fields. Thus $\dim\mathscr Q_*=15$
	and $\dim(\mathscr A\oplus\mathscr Q_*)=21$. The symmetric matrix
	of the full boundary form on this space has $21\cdot22/2=231$
	upper-triangular entries, the \emph{polynomial pairings}.
	
	If $P$ is homogeneous of degree $d$ and $v$ is a test field,
	\eqref{eq:fourier-sobolev} gives
	$\widehat{P(\partial)v}(\xi)=\mathrm i^d P(\xi)\widehat v(\xi)$.
	In particular, $\widehat{-L_*v}(\xi)=\Gamma(\xi)\widehat v(\xi)$.
	
	For a fixed family $\boldsymbol f$ of boundary displacements
	of degree at most two, the discrepancy $d_{\mathrm{pol}}$ in
	the full polynomial boundary form controls the individual work
	differences. More precisely,
	\begin{equation}\label{eq:quadratic-obstruction}
		d_{\boldsymbol f,\T}(C)
		\le |\T(C)-\T(C_*)|+K_{\boldsymbol f}\,d_{\mathrm{pol}}(C),
	\end{equation}
	where $K_{\boldsymbol f}$ depends only on the family and the chosen
	basis. Indeed, write a boundary displacement as $f=\sum_i b_i h_i$ modulo rigid
	motions. Symmetry and the Cauchy--Schwarz inequality give
	\[
	\begin{aligned}
		\Delta W(f)&=\sum_{i,j=1}^{21}b_i b_j
		\langle\Delta\Lambda h_i,h_j\rangle_{\partial\Omega},\\
		|\Delta W(f)|&\le\sqrt2\,|b|^2 d_{\mathrm{pol}}(C).
	\end{aligned}
	\]
	Summing over the family proves \eqref{eq:quadratic-obstruction}.
	On the subclass $q(C)=q(C_*)$, the trace integral equals its
	reference value. Thus any exponent attainable with a fixed family
	and $\T$ on this subclass is also attainable for $d_{\mathrm{pol}}$.
	
	\subsection{Boundary work and correction energy}\label{subsec:energy-defect}
	
	Throughout this subsection $C$ and $C_*$ satisfy
	\eqref{eq:uniform-class-bounds}. We allow the support of $H$ to meet
	the boundary and state the support condition \eqref{eq:fixed-support}
	wherever it is used. For exact recognition, the bounds $c,M$ may
	depend on the individual tensor $C$.
	
	For displacements $u,v\in H^1(\Omega;\R^3)$ define the symmetric
	forms
	\begin{equation}\label{eq:energy-forms}
		\begin{aligned}
			a_C(u,v)&=\int_\Omega (C\eps(u)):\eps(v)\,\dd x,\\
			b_H(u,v)&=a_C(u,v)-a_{C_*}(u,v)
			=\int_\Omega (H\eps(u)):\eps(v)\,\dd x .
		\end{aligned}
	\end{equation}
	For $D\in L^\infty(\Omega;\E)$, $b_D$ denotes the same integral
	with $D$ in place of $H$. For boundary displacements
	$f,g\in H^{1/2}(\partial\Omega;\R^3)$, we define the displacement
	correction and its energy pairing by
	\[
	\begin{aligned}
		w_f(H)&=u_{C_*+H,f}-u_f\in H^1_0(\Omega;\R^3),\\
		\mathfrak e_{fg}(H)&=a_{C_*+H}(w_f(H),w_g(H)).
	\end{aligned}
	\]
	We write $w_f$ for $w_f(H)$ when the contrast is fixed.
	The quantity $\mathfrak e_{ff}(H)$ is the \emph{correction energy}
	associated with $f$.
	
	On $H^{-1}(\Omega;\R^3)$ we use the dual norm induced by
	$v\mapsto\|\nabla v\|_{L^2(\Omega)}$ on $H^1_0(\Omega;\R^3)$.
	The $H^1$ and $H^1_0$ norms of displacement corrections are taken
	on $\Omega$, whereas the $H^t$ norms of the extended contrast,
	its divergence and its contractions are taken on $\R^3$ as in
	\eqref{eq:fourier-sobolev}.
	For functions of $x$ on $\Omega$ we write $\|\cdot\|_p$ for
	the $L^p(\Omega)$ norm, $1\le p<\infty$. For functions of
	frequency the corresponding norm is taken over $\R^3$.
	
	The energy controls the full gradient of every displacement with
	zero trace. Indeed, integration by parts and density give, for
	$v\in H^1_0(\Omega;\R^3)$,
	\[
	\begin{aligned}
		2\|\eps(v)\|_2^2
		&=\|\nabla v\|_2^2+\int_\Omega\partial_jv_i\,\partial_i v_j\,\dd x\\
		&=\|\nabla v\|_2^2+\|\Div v\|_2^2 .
	\end{aligned}
	\]
	Since $|\eps(v)|\le|\nabla v|$, the bounds on $C$ give
	\begin{equation}\label{eq:coercive}
		\frac c2\|\nabla v\|_2^2\le a_C(v,v)\le M\|\nabla v\|_2^2
		\qquad(v\in H^1_0(\Omega;\R^3)).
	\end{equation}
	The upper bound holds on all of $H^1$. For any lifting $v_f$ of
	$f$, the difference $v_f-u_{C,f}$ has zero trace and is therefore
	$a_C$-orthogonal to $u_{C,f}$. Expanding the energy gives the
	Dirichlet principle
	\begin{equation}\label{eq:dirichlet-principle}
		a_C(v_f,v_f)=W_C(f)+a_C(v_f-u_{C,f},v_f-u_{C,f}).
	\end{equation}
	Choose a lifting with
	$\|v_f\|_{H^1(\Omega)}\lesssim_\Omega\|f\|_\partial$. Then
	\[
	\frac c2\|\nabla(v_f-u_{C,f})\|_2^2
	\le a_C(v_f,v_f)-W_C(f)\le M\|\nabla v_f\|_2^2 .
	\]
	Poincar\'e's inequality applied to the difference gives
	\begin{equation}\label{eq:solution-estimate}
		\|u_{C,f}\|_{H^1(\Omega)}\lesssim_{\Omega,c,M}\|f\|_\partial .
	\end{equation}
	
	\begin{lemma}\label{lem:energy}
		For $f,g\in H^{1/2}(\partial\Omega;\R^3)$ one has
		\begin{equation}\label{eq:polarized-defect}
			\langle\Delta\Lambda f,g\rangle_{\partial\Omega}
			= b_H(u_f,u_g)-a_C(w_f,w_g).
		\end{equation}
		In particular,
		\begin{equation}\label{eq:defect}
			W_C(f)-W_{C_*}(f)=b_H(u_f,u_f)-a_C(w_f,w_f).
		\end{equation}
		The correction solves
		\begin{equation}\label{eq:correction-weak}
			a_C(w_f,v)=-b_H(u_f,v)
			\qquad(v\in H^1_0(\Omega;\R^3)).
		\end{equation}
		The correction energy has the representation
		\begin{equation}\label{eq:energy-dual}
			a_C(w_f,w_f)=
			\sup_{0\ne v\in H^1_0(\Omega;\R^3)}
			\frac{|b_H(u_f,v)|^2}{a_C(v,v)} .
		\end{equation}
	\end{lemma}
	
	\begin{proof}
		Applying \eqref{eq:intro-model} to $u_{C,f}$ and $u_f$ and using
		\eqref{eq:energy-forms}, we obtain, for every $v\in H^1_0(\Omega;\R^3)$,
		\[
		a_C(w_f,v)=a_C(u_{C,f},v)-a_C(u_f,v)=-b_H(u_f,v).
		\]
		Taking the reference solution $u_f$ as the lifting in
		\eqref{eq:dirichlet-principle}, we obtain
		\[
		\begin{aligned}
			W_C(f)+a_C(w_f,w_f)
			&=a_C(u_f,u_f)\\
			&=W_{C_*}(f)+b_H(u_f,u_f).
		\end{aligned}
		\]
		This proves \eqref{eq:defect}. Since $f\mapsto w_f$ is linear,
		polarization gives \eqref{eq:polarized-defect}. Finally,
		\eqref{eq:correction-weak} and Cauchy--Schwarz imply
		\[
		|b_H(u_f,v)|^2=|a_C(w_f,v)|^2\le a_C(w_f,w_f)a_C(v,v).
		\]
		Equality holds for $v=w_f$ if $w_f\ne0$. If $w_f=0$, both
		sides of \eqref{eq:energy-dual} vanish.
	\end{proof}
	
	If a work measurement agrees with its reference value, then
	$b_H(u_f,u_f)=a_C(w_f,w_f)\ge0$. Thus the linear term vanishes
	exactly when the reference displacement satisfies the equilibrium equation for $C$.
	
	We compare the correction energy with the energy of the
	linearized displacement throughout the uniformly positive class.
	For the construction of perturbations that preserve the data we
	also need an expansion at $H=0$.
	
	Equip $H^1_0(\Omega;\R^3)$ with the inner product $a_{C_*}$ and
	write $\|v\|_*^2=a_{C_*}(v,v)$. For $D\in L^\infty(\Omega;\E)$
	and a reference solution $u$, define the operator $\mathcal K_D$
	on this space and the element $z_u(D)$ in it by
	\begin{equation}\label{eq:work-resolvent}
		\begin{aligned}
			a_{C_*}(\mathcal K_D w,v)&=b_D(w,v),\\
			a_{C_*}(z_u(D),v)&=-b_D(u,v).
		\end{aligned}
	\end{equation}
	Here $w,v\in H^1_0(\Omega;\R^3)$. The Riesz representation theorem
	and \eqref{eq:coercive} give linear dependence on $D$ and the bounds
	\begin{equation}\label{eq:operator-estimates}
		\|\mathcal K_D\|\lesssim_{C_*}\|D\|_\infty,\qquad
		\|z_u(D)\|_*\lesssim_{C_*}\|D\|_\infty\|u\|_{H^1(\Omega)}.
	\end{equation}
	We use the operator norm induced by $\|\cdot\|_*$ and write
	$\operatorname{Id}$ for the identity. Equations
	\eqref{eq:correction-weak} and \eqref{eq:work-resolvent} give
	\begin{equation}\label{eq:displacement-resolvent}
		\begin{aligned}
			(\operatorname{Id}+\mathcal K_H)w_f(H)&=z_{u_f}(H),\\
			\mathfrak e_{fg}(H)&=a_{C_*}(z_{u_f}(H),w_g(H)).
		\end{aligned}
	\end{equation}
	For the second identity take $v=w_g(H)$ in both variational
	equations for the same Dirichlet datum $f$.
	
	By the uniform bounds, the two energy forms satisfy
	\[
	\frac{c}{M}a_{C_*}(v,v)\le a_C(v,v)\le\frac{M}{c}a_{C_*}(v,v).
	\]
	Replacing $a_C$ in the denominator of \eqref{eq:energy-dual} by
	$a_{C_*}$ gives
	\[
	\sup_{0\ne v\in H^1_0(\Omega;\R^3)}
	\frac{|b_H(u_f,v)|^2}{a_{C_*}(v,v)}
	=\|z_{u_f}(H)\|_*^2 .
	\]
	Comparing the two suprema gives the uniform estimate
	\begin{equation}\label{eq:energy-comparison}
		\frac{c}{M}\|z_{u_f}(H)\|_*^2
		\le \mathfrak e_{ff}(H)
		\le \frac{M}{c}\|z_{u_f}(H)\|_*^2 .
	\end{equation}
	
	For $\|\mathcal K_H\|<1$, the first identity in
	\eqref{eq:displacement-resolvent} gives the convergent Neumann series
	\begin{equation}\label{eq:neumann-correction}
		w_f(H)=\sum_{k=0}^\infty(-\mathcal K_H)^kz_{u_f}(H).
	\end{equation}
	The term of degree one is $z_{u_f}(H)$. In particular,
	\[
	\left.\frac{\dd}{\dd t}w_f(tD)\right|_{t=0}=z_{u_f}(D).
	\]
	The map $H\mapsto w_f(H)$ from $L^\infty(\Omega;\E)$ to $H^1_0$
	is therefore real analytic near the origin. The same holds for the energy pairing
	and for $\langle\Delta\Lambda f,g\rangle_{\partial\Omega}$ by
	\eqref{eq:displacement-resolvent} and \eqref{eq:polarized-defect}.
	
	For $\|\mathcal K_H\|\le1/2$, summation of the terms with $k\ge1$
	and \eqref{eq:solution-estimate} at $C_*$ give
	\[
	\begin{aligned}
		\|w_f(H)-z_{u_f}(H)\|_*
		&\le 2\|\mathcal K_H\|\,\|z_{u_f}(H)\|_*\\
		&\lesssim_{\Omega,C_*}\|H\|_\infty^2\|f\|_\partial .
	\end{aligned}
	\]
	The same bound holds in $H^1(\Omega)$ by coercivity. Subtracting
	the quadratic term in the second identity of
	\eqref{eq:displacement-resolvent} gives the remainder explicitly,
	\begin{equation}\label{eq:energy-expansion}
		\begin{aligned}
			&\big|\mathfrak e_{fg}(H)-a_{C_*}(z_{u_f}(H),z_{u_g}(H))\big|\\
			&\qquad=\big|a_{C_*}(z_{u_f}(H),w_g(H)-z_{u_g}(H))\big|\\
			&\qquad\lesssim_{\Omega,C_*}\|H\|_\infty^3\|f\|_\partial\|g\|_\partial .
		\end{aligned}
	\end{equation}
	
	To relate the correction energy to the contrast, we estimate
	the source in the equation for $w_f$. Extending the stress
	$H\eps(u_f)$ by zero before taking its divergence, we set
	\begin{equation}\label{eq:extended-source}
		R_f=\Div\bigl(H\eps(u_f)\bigr)\quad\text{in }\mathcal D'(\R^3).
	\end{equation}
	The extended stress is square integrable, so
	$R_f\in H^{-1}(\R^3;\R^3)$. Test functions with zero trace
	determine the restriction $R_f|_\Omega$. For general test functions,
	the identity also contains the change in traction.
	
	\begin{lemma}\label{lem:source}
		For every $f\in H^{1/2}(\partial\Omega;\R^3)$,
		\begin{equation}\label{eq:local-source}
			\frac c2 a_C(w_f,w_f)
			\le \|R_f|_\Omega\|_{H^{-1}(\Omega)}^2
			\le M a_C(w_f,w_f).
		\end{equation}
		On the whole space one has
		\begin{equation}\label{eq:global-source}
			\|R_f\|_{H^{-1}(\R^3)}^2
			\asymp a_C(w_f,w_f)
			+\|\Delta\Lambda f\|_{H^{-1/2}(\partial\Omega)}^2
		\end{equation}
		with constants depending only on $\Omega,c,M$. Under
		\eqref{eq:fixed-support} one also has
		\begin{equation}\label{eq:common-traction}
			\|\Delta\Lambda f\|_{H^{-1/2}(\partial\Omega)}
			\lesssim_{\Omega,\Sigma,C_*} a_C(w_f,w_f)^{1/2}.
		\end{equation}
	\end{lemma}
	
	\begin{proof}
		For $v\in H^1_0(\Omega;\R^3)$, \eqref{eq:extended-source} gives
		$\langle R_f|_\Omega,v\rangle=-b_H(u_f,v)$. Hence
		\[
		\|R_f|_\Omega\|_{H^{-1}(\Omega)}^2
		=\sup_{0\ne v\in H^1_0(\Omega;\R^3)}
		\left(\frac{|b_H(u_f,v)|^2}{a_C(v,v)}
		\frac{a_C(v,v)}{\|\nabla v\|_2^2}\right).
		\]
		Bounding the second factor by \eqref{eq:coercive} and applying
		\eqref{eq:energy-dual} gives \eqref{eq:local-source}.
		
		For $v\in H^1(\R^3;\R^3)$ set $g=v|_{\partial\Omega}$. Using
		$v|_\Omega$ as the same lifting in the two boundary forms gives
		\[
		\langle\Delta\Lambda f,g\rangle_{\partial\Omega}
		=a_C(w_f,v|_\Omega)+b_H(u_f,v|_\Omega).
		\]
		Since $b_H(u_f,v|_\Omega)=-\langle R_f,v\rangle$, this is
		\begin{equation}\label{eq:whole-space-identity}
			\langle R_f,v\rangle
			=a_C(w_f,v|_\Omega)
			-\langle\Delta\Lambda f,v|_{\partial\Omega}\rangle_{\partial\Omega}.
		\end{equation}
		Cauchy--Schwarz and the trace bound give
		\[
		\|R_f\|_{H^{-1}(\R^3)}
		\lesssim_{\Omega,M}a_C(w_f,w_f)^{1/2}
		+\|\Delta\Lambda f\|_{H^{-1/2}(\partial\Omega)} .
		\]
		
		For the converse, extend $v\in H^1_0(\Omega;\R^3)$ by zero to
		$v^0$ on $\R^3$. Poincar\'e's inequality gives
		\[
		|\langle R_f|_\Omega,v\rangle|
		\le\|R_f\|_{H^{-1}(\R^3)}\|v^0\|_{H^1(\R^3)}
		\lesssim_\Omega\|R_f\|_{H^{-1}(\R^3)}\|\nabla v\|_2 .
		\]
		Taking the supremum and applying \eqref{eq:local-source} controls
		$a_C(w_f,w_f)^{1/2}$ by the whole-space norm of $R_f$.
		To isolate the boundary term, extend the solution $u_{C,g}$ to
		$v\in H^1(\R^3;\R^3)$ by a bounded extension operator. The weak
		equation gives $a_C(w_f,u_{C,g})=0$. Hence
		\eqref{eq:whole-space-identity} and \eqref{eq:solution-estimate}
		yield
		\[
		|\langle\Delta\Lambda f,g\rangle_{\partial\Omega}|
		\le \|R_f\|_{H^{-1}(\R^3)}\|v\|_{H^1(\R^3)}
		\lesssim_{\Omega,c,M}\|R_f\|_{H^{-1}(\R^3)}\|g\|_\partial .
		\]
		
		Under \eqref{eq:fixed-support} choose a fixed cutoff
		$\chi\in C_c^\infty(\Omega)$ equal to one near $\Sigma$.
		For a lifting with $\|v_g\|_{H^1(\Omega)}\lesssim_\Omega\|g\|_\partial$,
		the field $z=(1-\chi)v_g$ has trace $g$ and vanishes near $\supp H$.
		Consequently $b_H(u_f,z)=0$ and $a_C(z,z)=a_{C_*}(z,z)$.
		The correction energy alone then controls the change in traction
		by \eqref{eq:weak-dn},
		\[
		\begin{aligned}
			|\langle\Delta\Lambda f,g\rangle_{\partial\Omega}|
			&=|a_C(w_f,z)|\\
			&\le a_C(w_f,w_f)^{1/2}a_{C_*}(z,z)^{1/2}
			\lesssim_{\Omega,\Sigma,C_*} a_C(w_f,w_f)^{1/2}\|g\|_\partial .
		\end{aligned}
		\]
		This proves \eqref{eq:common-traction}.
	\end{proof}
	
	The mixed pairings in Proposition~\ref{prop:power-obstructions}
	require the following interior estimate. If $L_*v=0$ weakly
	in $U$ and $O\Subset U\Subset\Omega$, then
	\begin{equation}\label{eq:interior-reference}
		\|\nabla^2 v\|_{W^{1,\infty}(O)}
		\le C(C_*,O,U)\|v\|_{L^2(U)} .
	\end{equation}
	The acoustic matrix is invertible at every nonzero real frequency.
	The interior estimate in \cite[Theorem~A.5, (A.49)]{MMMM} therefore
	applies with $p=2$ and derivative orders two and three. A finite
	cover of $\overline O$ by balls whose doubles lie in $U$ gives
	the stated bound. Interior mollification extends it to weak solutions.
	
	\subsection{Affine boundary displacements and the divergence constraint}\label{subsec:affine-divergence}
	
	Let $E^1,\ldots,E^6$ be a Frobenius-orthonormal basis of $V$ and
	$f^j=(E^jx)|_{\partial\Omega}$. Since the reference stresses are
	constant, $u_{f^j}(x)=E^jx$. Define the affine energy defect by
	\begin{equation}\label{eq:affine-defect}
		\mathcal G(C)=\T(C)-\sum_{j=1}^6 W_C(f^j).
	\end{equation}
	The sum of the six measurements is the trace on $V$ of the
	quadratic form $E\mapsto W_C((Ex)|_{\partial\Omega})$. Hence
	$\mathcal G(C)$ is independent of the orthonormal basis.
	
	When the support of $H$ meets $\partial\Omega$, extension by zero
	may introduce a boundary term in $\Div H$.
	
	\begin{lemma}\label{lem:divergence}
		For any $C$ satisfying \eqref{eq:uniform-class-bounds},
		\begin{equation}\label{eq:affine-work-sum}
			\mathcal G(C)=\sum_{j=1}^6a_C(w_{f^j},w_{f^j})\ge0 .
		\end{equation}
		Moreover, $\mathcal G(C)=0$ if and only if $\Div H=0$ in
		$\mathcal D'(\Omega)$.
		For the zero extension one has
		\begin{equation}\label{eq:affine-global}
			\|\Div H\|_{H^{-1}(\R^3)}^2
			\asymp \mathcal G(C)+
			\sum_{j=1}^6\|\Delta\Lambda f^j\|_{H^{-1/2}(\partial\Omega)}^2 .
		\end{equation}
		The constants depend only on $\Omega,c,M$. If
		$\supp H\subset\Sigma\Subset\Omega$, then
		\begin{equation}\label{eq:quant-div}
			\|\Div H\|_{H^{-1}(\R^3)}^2\asymp\mathcal G(C)
		\end{equation}
		with constants that may also depend on $\Sigma$.
	\end{lemma}
	
	\begin{proof}
		For $u_{f^j}(x)=E^jx$, \eqref{eq:trace} and
		\eqref{eq:volume-observations} give
		\[
		\begin{aligned}
			\sum_{j=1}^6 b_H(u_{f^j},u_{f^j})
			&=\int_\Omega\sum_{j=1}^6(HE^j):E^j\,\dd x\\
			&=\T(C)-\T(C_*).
		\end{aligned}
		\]
		Since $\mathcal G(C_*)=0$, summing \eqref{eq:defect} proves
		\eqref{eq:affine-work-sum}.
		
		For each fixed $i$, the last two indices of $(\Div H)_{ik\ell}$
		form a symmetric matrix of distributions. Its coordinates in
		the basis $(E^j)_{j=1}^6$ are precisely the $i$th components of
		the six sources. Indeed, by \eqref{eq:extended-source},
		\[
		(R_{f^j})_i=\sum_{k,\ell=1}^3(\Div H)_{ik\ell}E^j_{k\ell}.
		\]
		Expanding in this basis gives, in $\mathcal D'(\R^3)$,
		\begin{equation}\label{eq:divergence}
			\begin{aligned}
				R_{f^j}&=\Div(HE^j),\\
				(\Div H)_{ik\ell}&=\sum_{j=1}^6 (R_{f^j})_i E^j_{k\ell}.
			\end{aligned}
		\end{equation}
		
		By \eqref{eq:divergence} and the orthonormality of $(E^j)_{j=1}^6$,
		we have
		\[
		\begin{aligned}
			\|\Div H\|_{H^{-1}(\Omega)}^2
			&=\sum_{j=1}^6\bigl\|R_{f^j}|_\Omega\bigr\|_{H^{-1}(\Omega)}^2,\\[4pt]
			\|\Div H\|_{H^{-1}(\R^3)}^2
			&=\sum_{j=1}^6\|R_{f^j}\|_{H^{-1}(\R^3)}^2 .
		\end{aligned}
		\]
		Here the norms of tensor-valued distributions are taken componentwise.
		Summing \eqref{eq:local-source} over $j$ and using
		\eqref{eq:affine-work-sum} in the first identity yields
		\[
		\frac{c}{2}\mathcal G(C)
		\le \|\Div H\|_{H^{-1}(\Omega)}^2
		\le M\mathcal G(C).
		\]
		Consequently, $\mathcal G(C)=0$ if and only if $\Div H=0$ in
		$\mathcal D'(\Omega)$. Applying \eqref{eq:global-source} to the
		second identity and using \eqref{eq:affine-work-sum} gives
		\eqref{eq:affine-global}. Under
		\eqref{eq:fixed-support}, the traction bound
		\eqref{eq:common-traction} absorbs the boundary term into
		$\mathcal G(C)$. The upper bound $C_*\le MI_V$ controls the
		reference energy of the cutoff lifting in that estimate.
		This gives \eqref{eq:quant-div} with the stated dependence.
	\end{proof}
	
	Subtracting the identity $\mathcal G(C_*)=0$ from
	\eqref{eq:affine-defect} gives
	\begin{equation}\label{eq:affine-error}
		0\le\mathcal G(C)\le
		|\T(C)-\T(C_*)|+\sum_{j=1}^6|W_C(f^j)-W_{C_*}(f^j)|.
	\end{equation}
	If the six work measurements agree with their reference values,
	then $\mathcal G(C)=\T(C)-\T(C_*)$.
	
	For $C\in\mathfrak C_*$, \eqref{eq:admissible-class} gives $\supp H\Subset\Omega$.
	Lemma~\ref{lem:divergence} therefore gives $\mathcal G(C)=0$ if and
	only if $\Div H=0$ in $\mathcal D'(\R^3)$. In this case the six
	nonnegative terms in \eqref{eq:affine-work-sum} vanish separately.
	Applying coercivity and \eqref{eq:common-traction} to the basis
	$(f^j)_{j=1}^6$ of $\mathscr A$ and using linearity, we obtain
	\begin{equation}\label{eq:affine-rigidity}
		w_f=0,\qquad\Delta\Lambda f=0\qquad(f\in\mathscr A).
	\end{equation}
	Adding a rigid motion preserves these identities.
	
	For a uniform estimate we keep $\Sigma,c,M$ fixed.
	If $\boldsymbol f$ contains the six affine boundary displacements, combining
	\eqref{eq:quant-div} and \eqref{eq:affine-error} gives
	\begin{equation}\label{eq:affine-data-bounds}
		\|\Div H\|_{H^{-1}(\R^3)}
		\lesssim d_{\boldsymbol f,\T}^{1/2}
		\qquad(\supp H\subset\Sigma\Subset\Omega).
	\end{equation}
	
	For a reference solution $u$ of degree at most two, write $g$
	for its trace and $T=\nabla^2u$ for its Hessian. Since the strain
	is affine, the distributional product rule gives
	\begin{equation}\label{eq:two-equilibrium}
		(R_g)_i=(\Div H)_{ik\ell}\eps_{k\ell}(u)+(F_HT)_i
		\qquad\text{in }\mathcal D'(\R^3).
	\end{equation}
	Indeed, the minor symmetry in $k,\ell$ gives
	\[
	\begin{aligned}
		H_{ijk\ell}\partial_j\eps_{k\ell}(u)
		&=\frac12 H_{ijk\ell}
		(\partial_{j\ell}u_k+\partial_{jk}u_\ell)\\
		&=H_{ijk\ell}T_{kj\ell}=(F_HT)_i .
	\end{aligned}
	\]
	For $\Div H=0$ the source is exactly $F_HT$. For a general
	contrast satisfying \eqref{eq:fixed-support}, choose
	$\chi\in C_c^\infty(\Omega)$ equal to one near $\Sigma$.
	In \eqref{eq:two-equilibrium} we may replace $\eps(u)$ by
	$\chi\eps(u)$ because $\supp\Div H\subset\Sigma$. This smooth
	compactly supported multiplier acts boundedly on $H^{-1}(\R^3)$
	by duality. Moreover, \eqref{eq:coercive},
	\eqref{eq:global-source} and \eqref{eq:common-traction} imply
	\[
	\|w_g\|_{H^1(\Omega)}+\|R_g\|_{H^{-1}(\R^3)}
	\lesssim a_C(w_g,w_g)^{1/2}.
	\]
	It follows that
	\begin{equation}\label{eq:single-load-source}
		\|w_g\|_{H^1(\Omega)}+\|F_HT\|_{H^{-1}(\R^3)}
		\lesssim a_C(w_g,w_g)^{1/2}+\|\Div H\|_{H^{-1}(\R^3)} .
	\end{equation}
	Estimate \eqref{eq:single-load-source} applies to each reference
	field $u$ separately, with a constant depending only on
	$\Omega,\Sigma,c,M,C_*$ and $u$.
	
	It remains to bound the correction energy on the right by the
	data. By \eqref{eq:defect} this requires control of $b_H(u,u)$.
	Since $\eps(u)$ is affine, only the moments of $H$ through order
	two enter this linear term.
	
	\subsection{Reduction to a single scalar moment}\label{subsec:scalar-moment}
	
	We first determine which moments of a divergence-free contrast
	can contribute to the work. We then express the error for general
	contrasts as a pairing with $\Div H$. All divergences in this
	subsection are taken on $\R^3$.
	
	For $\xi\ne0$ the Fourier transform of a divergence-free contrast
	belongs to the complexification of $\E_\xi$ in
	\eqref{eq:transverse-definition}.
	Write $\omega=\xi/|\xi|$ and let $\Pi_\omega=I_3-\omega\otimes\omega$
	be the orthogonal projection onto $\xi^\perp$. The tensor power
	$\Pi_\omega^{\otimes4}$ acts on all four slots of $G$. By the
	minor and major symmetries, a tensor $G\in\E$ belongs to $\E_\xi$
	if and only if $G=\Pi_\omega^{\otimes4}G$.
	Thus $\E_\xi$ consists of self-adjoint maps on the three-dimensional
	space of symmetric strains in the plane $\xi^\perp$, extended by
	zero on its orthogonal complement in $V$. In particular,
	$\dim\E_\xi=3\cdot4/2=6$ and $F_GT\in\xi^\perp$ for $G\in\E_\xi$.
	
	For a compactly supported $H\in L^\infty(\R^3;\E)$, collect the
	moments of each order $d=0,1,2$ in the homogeneous polynomial
	\begin{equation}\label{eq:moment-polynomials}
		P_d(\xi)=\frac{1}{d!}\int_{\R^3}(x\cdot\xi)^d H(x)\,\dd x .
	\end{equation}
	The restriction on $\widehat H$ also holds for each $P_d$ when
	$\Div H=0$. Although $\E_\xi$ has dimension six at each frequency,
	there is only one independent transverse polynomial of degree at
	most two. To describe it, let $e_{ijk}$ denote the alternating
	symbol with $e_{123}=1$ and set
	\begin{equation}\label{eq:alternating-symbol}
		\begin{aligned}
			A_{ijk\ell mn}&=e_{ikm}e_{j\ell n}+e_{i\ell m}e_{jkn},\\
			\mathsf K_{ijk\ell}(\xi)&=A_{ijk\ell mn}\xi_m\xi_n .
		\end{aligned}
	\end{equation}
	
	Only the part of $A$ symmetric in $m,n$ enters this contraction.
	For a fourth-order tensor $G$, we write $G[v_1,v_2,v_3,v_4]$ for its
	evaluation on four vectors.
	In particular,
	\begin{equation}\label{eq:cross-representation}
		\begin{aligned}
			\mathsf K(\xi)[u,v,w,z]
			&=\bigl(\xi\cdot(u\times w)\bigr)\bigl(\xi\cdot(v\times z)\bigr)\\
			&\quad+\bigl(\xi\cdot(u\times z)\bigr)\bigl(\xi\cdot(v\times w)\bigr).
		\end{aligned}
	\end{equation}
	This formula exhibits the elastic symmetries and shows that
	$\mathsf K(\xi)\in\E_\xi$ for $\xi\ne0$.
	
	\begin{lemma}\label{lem:moment}
		Let $H\in L^\infty(\R^3;\E)$ have compact support and satisfy
		$\Div H=0$. Then for a unique $\mathfrak m\in\R$,
		\begin{equation}\label{eq:low-moments}
			P_0=P_1=0,\qquad
			P_2(\xi)=\mathfrak m\,\mathsf K(\xi).
		\end{equation}
		
		For every $y\in\R^3$ the same scalar is given by
		\begin{equation}\label{eq:eta-transverse}
			\mathfrak m=\frac14\int_{\R^3}x_3^2 H_{1122}\,\dd x
			=-\frac1{12}\int_{\R^3}|x-y|^2q(H)\,\dd x .
		\end{equation}
	\end{lemma}
	
	\begin{proof}
		For fixed $i,k,\ell$, test $\partial_j H_{ijk\ell}=0$ against
		$\chi(x)(x\cdot\xi)^{d+1}/(d+1)!$, where $\chi$ is a smooth
		compactly supported cutoff equal to one near $\supp H$. The terms
		involving $\nabla\chi$ vanish. Hence
		\[
		0=\frac1{d!}\int_{\R^3}(x\cdot\xi)^d\xi_j H_{ijk\ell}\,\dd x
		=\xi_j(P_d)_{ijk\ell}(\xi),\qquad d=0,1,2 .
		\]
		
		We classify the transverse polynomials of degree at most two,
		since the same argument will apply to the tests in
		Lemma~\ref{lem:moment-remainder}. Let $P$ be any
		homogeneous $\E$-valued polynomial of degree $d\le2$ satisfying
		$P(\zeta)\in\E_\zeta$ for every $\zeta\ne0$. By the elastic
		symmetries, $P(\zeta)$ vanishes whenever one of its four arguments
		is $\zeta$. For $\zeta=\xi+tv$, expanding each argument
		$\xi=\zeta-tv$ leaves only the term with four copies of $-tv$. Thus
		\begin{equation}\label{eq:moment-four-slots}
			P(\xi+tv)[\xi,\xi,\xi,\xi]=t^4 P(\xi+tv)[v,v,v,v].
		\end{equation}
		The left-hand side has degree at most two in $t$, whereas
		the right-hand side is divisible by $t^4$. Both vanish identically.
		Dividing by $t^4$ for $t\ne0$ and passing to the limit gives
		$P(\xi)[v,v,v,v]=0$.
		
		Fix $\xi\ne0$. The assignment
		\[
		G\longmapsto\bigl(v\mapsto G[v,v,v,v]\bigr)
		\]
		defines a linear surjection from $\E_\xi$ onto the space of
		homogeneous quartic polynomials on $\xi^\perp$.
		Indeed, polarization represents every such quartic by
		a fully symmetric four-linear form on the plane, which we extend
		by projection onto $\xi^\perp$ in each argument. A homogeneous
		quartic in two variables has five coefficients. The kernel
		therefore has dimension $6-5=1$. It contains $\mathsf K(\xi)$
		by \eqref{eq:cross-representation}, and for any orthonormal
		$v,w\in\xi^\perp$,
		\[
		\mathsf K(\xi)[v,v,w,w]=2\bigl(\xi\cdot(v\times w)\bigr)^2
		=2|\xi|^2.
		\]
		Thus $P(\xi)$ is a multiple of $\mathsf K(\xi)$ at each $\xi\ne0$.
		
		To see that the multiplier is constant, observe that the components
		$\mathsf K_{1122}(\xi)=2\xi_3^2$ and
		$\mathsf K_{1133}(\xi)=2\xi_2^2$ give the polynomial identity
		\[
		\xi_2^2 P_{1122}(\xi)=\xi_3^2 P_{1133}(\xi).
		\]
		Since $\xi_2^2$ and $\xi_3^2$ are relatively prime,
		$\xi_3^2$ divides $P_{1122}$. The degree bound implies that
		$P_{1122}=2\mathfrak m\,\xi_3^2$ for a constant $\mathfrak m$,
		with $\mathfrak m=0$ if $d<2$. Hence
		$P=\mathfrak m\,\mathsf K$ on $\{\xi_3\ne0\}$ and, by continuity,
		on all of $\R^3$. Applying this conclusion to each $P_d$ proves
		\eqref{eq:low-moments}.
		
		It remains to determine the normalization. Differentiating $P_2$
		with respect to $\xi_m$ and $\xi_n$ removes the factor $1/2$ in
		\eqref{eq:moment-polynomials}. For fixed indices this gives
		\begin{equation}\label{eq:second-moment-coefficients}
			\int_{\R^3}x_mx_n H_{ijk\ell}(x)\,\dd x
			=\mathfrak m\bigl(A_{ijk\ell mn}+A_{ijk\ell nm}\bigr).
		\end{equation}
		In particular, $\int_{\R^3}x_3^2 H_{1122}\,\dd x=4\mathfrak m$.
		For the two traces, the definition of $A$ and
		$\sum_{i,j}e_{ijm}e_{ijn}=2\delta_{mn}$ give
		\begin{equation}\label{eq:moment-contractions}
			\begin{aligned}
				\sum_{i,j} A_{iijjmn}
				&=2\sum_{i,j}e_{ijm}e_{ijn}=4\delta_{mn},\\
				\sum_{i,j} A_{ijijmn}
				&=\sum_{i,j}e_{ijm}e_{jin}=-2\delta_{mn}.
			\end{aligned}
		\end{equation}
		Both orders of $m,n$ occur in \eqref{eq:second-moment-coefficients}.
		Setting $n=m$ and summing over $m$ thus gives the factors
		$2\cdot3\cdot4=24$ and $2\cdot3\cdot(-2)=-12$, respectively.
		Since $P_0=P_1=0$, replacing $|x|^2$ by
		$|x-y|^2=|x|^2-2x\cdot y+|y|^2$ leaves both integrals unchanged.
		We obtain
		\[
		\int_{\R^3}|x-y|^2 H_{iijj}\,\dd x=24\mathfrak m,\qquad
		\int_{\R^3}|x-y|^2 q(H)\,\dd x=-12\mathfrak m.
		\]
		
		This proves \eqref{eq:eta-transverse} and uniqueness.
	\end{proof}
	
	To realize a prescribed moment in a ball, take
	$\psi\in C_c^\infty(\R^3)$ supported in that ball and set
	\begin{equation}\label{eq:moment-potential-definition}
		D_{ijk\ell}=(\mathsf K(\partial)\psi)_{ijk\ell}
		=A_{ijk\ell mn}\partial_m\partial_n\psi .
	\end{equation}
	
	The identity $\xi_j\mathsf K_{ijk\ell}(\xi)=0$ gives
	$\Div D=0$ because partial derivatives commute. The same substitution
	preserves the elastic symmetries. By \eqref{eq:moment-contractions} and
	two integrations by parts,
	\begin{equation}\label{eq:potential-moments}
		\begin{aligned}
			q(D)&=-2\Delta\psi,\\
			\frac12\int_{\R^3}(x\cdot\xi)^2D(x)\,\dd x
			&=\mathsf K(\xi)\int_{\R^3}\psi\,\dd x .
		\end{aligned}
	\end{equation}
	
	The scalar in Lemma~\ref{lem:moment} for this $D$ is
	$\mathfrak m=\int\psi\,\dd x$. Scaling a test function $\psi$ with
	nonzero integral realizes every real value of $\mathfrak m$.
	Admissibility of $C_*+D$ further requires the positivity bound
	\eqref{eq:positivity}.
	A nonzero $\psi$ of zero integral gives a field $D$ whose moments
	through order two vanish. This field is nonzero, since $q(D)=0$
	would imply that $\psi$ is harmonic and compactly supported.
	
	For inexact data, we extend the scalar moment to arbitrary compactly
	supported $H\in L^\infty(\R^3;\E)$. With the origin fixed, we define
	\begin{equation}\label{eq:eta-general}
		\mathfrak m(H)=\frac1{36}\int_{\R^3}|x|^2
		\bigl(H_{iijj}(x)-q(H)(x)\bigr)\,\dd x .
	\end{equation}
	For $\Div H=0$, the two integrals in the numerator are
	$24\mathfrak m$ and $-12\mathfrak m$. Their difference is
	$36\mathfrak m$, so \eqref{eq:eta-general} agrees with
	\eqref{eq:eta-transverse}.
	
	For a polynomial $\Phi$ with values in $\R^3\otimes V$, the
	distribution $\Div H$ acts by
	\begin{equation}\label{eq:polynomial-div-pairing}
		\langle\Div H,\Phi\rangle
		:=\langle\Div H,\chi\Phi\rangle
		=-\int_{\R^3}H_{ijk\ell}\partial_j\Phi_{ik\ell}\,\dd x ,
	\end{equation}
	where $\chi\in C_c^\infty(\R^3)$ equals one near $\supp H$.
	The value is independent of the choice of cutoff. The next lemma
	shows that every polynomial test of degree at most two splits
	into a multiple of \eqref{eq:eta-general} and a term of this form.
	
	\begin{lemma}\label{lem:moment-remainder}
		Let $\Pi$ be an $\E$-valued polynomial of degree at most two and put
		\begin{equation}\label{eq:quotient-functional}
			\mathfrak l(\Pi)=A_{ijk\ell mn}\partial_m\partial_n\Pi_{ijk\ell}.
		\end{equation}
		There is a polynomial $\Phi_\Pi$ of degree at most three with values
		in $\R^3\otimes V$, chosen linearly in $\Pi$, such that
		\begin{equation}\label{eq:moment-remainder}
			\int_{\R^3}\langle H,\Pi\rangle_{\mathrm{HS}}\,\dd x
			=\mathfrak m(H)\mathfrak l(\Pi)-\langle\Div H,\Phi_\Pi\rangle
		\end{equation}
		for every $H$ as in \eqref{eq:eta-general}. For a homogeneous
		$\Pi$ of degree $d$ one may choose $\Phi_\Pi$ homogeneous of degree
		$d+1$. If $\supp H$ lies in a fixed compact set $S\subset\R^3$, then
		\begin{equation}\label{eq:moment-remainder-bound}
			|\langle\Div H,\Phi_\Pi\rangle|
			\lesssim_S \|\Pi\|_{\mathrm{coef}}\,\|\Div H\|_{H^{-1}(\R^3)},
		\end{equation}
		where $\|\Pi\|_{\mathrm{coef}}$ is the Euclidean norm of the array
		of monomial coefficients.
	\end{lemma}
	
	\begin{proof}
		For a polynomial $\Phi$ of degree at most three with values in
		$\R^3\otimes V$, define
		\[
		\mathcal D\Phi=P_{\E}\nabla\Phi,\qquad
		(\nabla\Phi)_{ijk\ell}=\partial_j\Phi_{ik\ell},
		\]
		where $P_{\E}$ is the orthogonal projection onto $\E$ in the
		tensor inner product. Since $P_{\E}H=H$, we have
		\[
		\int_{\R^3}\langle H,\mathcal D\Phi\rangle_{\mathrm{HS}}\,\dd x
		=-\langle\Div H,\Phi\rangle .
		\]
		We determine which $\E$-valued polynomials of degree at most two
		belong to the range of $\mathcal D$.
		
		Equip both polynomial spaces with the Fischer inner product
		$[R,S]=\sum_I(R_I(\partial)S_I)(0)$, where $I$ runs over
		the components of the arrays. The monomials are orthogonal and
		$[x^\alpha,x^\alpha]=\alpha!$. Thus differentiation in $x_j$
		is adjoint to multiplication by $x_j$. For an $\E$-valued
		polynomial $G$ of degree at most two, $P_{\E}G=G$ gives
		\[
		\begin{aligned}
			[\mathcal D\Phi,G]
			&=\sum_{i,j,k,\ell}[\partial_j\Phi_{ik\ell},G_{ijk\ell}]\\
			&=\sum_{i,k,\ell}\left[\Phi_{ik\ell},\sum_j x_jG_{ijk\ell}\right].
		\end{aligned}
		\]
		Consequently $(\mathcal D^*G)_{ik\ell}=\sum_j x_jG_{ijk\ell}$.
		The homogeneous parts of $G$ of degrees $0,1,2$ contribute terms
		of distinct degrees $1,2,3$. Hence $\mathcal D^*G=0$ precisely
		when each homogeneous part is transverse. The polynomial
		argument in the proof of Lemma~\ref{lem:moment}, starting with
		\eqref{eq:moment-four-slots}, shows that the parts of degrees
		zero and one vanish and the quadratic part is a multiple of
		$\mathsf K$. Thus $\ker\mathcal D^*=\R\mathsf K$.
		Since $[\mathsf K,\Pi]=\mathfrak l(\Pi)$ by
		\eqref{eq:alternating-symbol}, finite-dimensional orthogonality
		gives
		\begin{equation}\label{eq:moment-test-spaces}
			\operatorname{ran}\mathcal D=(\ker\mathcal D^*)^\perp=\ker\mathfrak l .
		\end{equation}
		
		To represent the remaining one-dimensional component, choose
		a quadratic test on which $\mathfrak l$ equals one. Set
		\[
		\Pi_0(x)=\frac{|x|^2}{36}(I_3\otimes I_3-I_V),
		\qquad (I_3\otimes I_3)E=(\Tr E)I_3 .
		\]
		For fixed $m$, the array with entries $A_{ijk\ell mm}$ is
		$\mathsf K(e_m)$, so contraction with $I_V$ takes its trace on
		$V$. Substituting $\partial_m\partial_n|x|^2=2\delta_{mn}$ into
		\eqref{eq:quotient-functional} and using \eqref{eq:moment-contractions},
		we obtain
		\[
		\begin{aligned}
			\mathfrak l(\Pi_0)
			&=\frac{2}{36}\sum_{m=1}^3
			\sum_{i,j=1}^3\bigl(A_{iijjmm}-A_{ijijmm}\bigr)\\
			&=\frac{2}{36}\sum_{m=1}^3\bigl(4-(-2)\bigr)=1 .
		\end{aligned}
		\]
		Moreover, $\langle H,I_3\otimes I_3\rangle_{\mathrm{HS}}=H_{iijj}$
		and $\langle H,I_V\rangle_{\mathrm{HS}}=q(H)$. Thus
		\[
		\int_{\R^3}\langle H,\Pi_0\rangle_{\mathrm{HS}}\,\dd x
		=\mathfrak m(H).
		\]
		It follows from \eqref{eq:moment-test-spaces} that
		$\Pi-\mathfrak l(\Pi)\Pi_0$ lies in the range of $\mathcal D$.
		Choosing a linear right inverse on each homogeneous range gives
		\begin{equation}\label{eq:moment-gradient-decomposition}
			\Pi-\mathfrak l(\Pi)\Pi_0=\mathcal D\Phi_\Pi .
		\end{equation}
		For $\Pi$ homogeneous of degree $d$ the left side is homogeneous
		of the same degree, since $\mathfrak l$ vanishes in degrees zero
		and one. Thus $\Phi_\Pi$ may be taken homogeneous of degree $d+1$.
		Pairing \eqref{eq:moment-gradient-decomposition} with $H$ and
		using \eqref{eq:polynomial-div-pairing} yields \eqref{eq:moment-remainder}.
		
		Finally, fix a cutoff $\chi\in C_c^\infty(\R^3)$ equal to one
		near $S$. The map $\Pi\mapsto\chi\Phi_\Pi$ is linear on a
		finite-dimensional space. Hence
		\[
		\begin{aligned}
			|\langle\Div H,\Phi_\Pi\rangle|
			&\le\|\Div H\|_{H^{-1}(\R^3)}\|\chi\Phi_\Pi\|_{H^1(\R^3)}\\
			&\lesssim_S\|\Div H\|_{H^{-1}(\R^3)}\|\Pi\|_{\mathrm{coef}},
		\end{aligned}
		\]
		which proves \eqref{eq:moment-remainder-bound}.
	\end{proof}
	
	\begin{samepage}
		The constructions in Propositions~\ref{prop:two-point}
		and~\ref{prop:power-obstructions} require a transverse quartic
		with a prescribed value in one direction. Given
		$n\in S^2$ and $G\in\E_n$, let $X_\xi v=\xi\times v$ and set
		\begin{equation}\label{eq:quartic}
			\begin{aligned}
				L_{\xi,n}&=-X_\xi X_n=(\xi\cdot n)I_3-n\otimes\xi,\\
				S_{G,n}(\xi)&=L_{\xi,n}^{\otimes4}G .
			\end{aligned}
		\end{equation}
		Since $\xi^{\mathsf T}L_{\xi,n}=0$ and $L_{n,n}=\Pi_n$, this
		homogeneous quartic takes values in $\E_\xi$ for $\xi\ne0$ and
		satisfies $S_{G,n}(n)=G$.\par
	\end{samepage}
	
	\subsection{The moment form on quadratic solutions}
	\label{subsec:moment-inertia}
	
	We now derive the identity that explains the role of $Q$ in
	the energy condition for triples, given by \eqref{eq:positive-cancellation}
	or \eqref{eq:zero-moment-coefficient}, and in its counterpart
	\eqref{eq:four-energy-test} for quadruples.
	In components, the curl gradient $J_u$ defined in
	Section~\ref{subsec:choice-loads} is given by
	$(J_u)_{ij}=e_{ik\ell}\partial_{jk}u_\ell$.
	
	We first compute the linear term for arbitrary vector polynomials
	$u,v\colon\R^3\to\R^3$ of total degree at most two.
	Their strains are affine, so the tensor field
	$\Pi_{u,v}=\eps(u)\odot_V\eps(v)$ has degree at most two.
	There is a polynomial field $\Phi_{u,v}$ of degree at most three,
	symmetric and bilinear in $u,v$, such that
	\begin{equation}\label{eq:quadratic-moment}
		b_H(u,v)=\mathfrak m(H)Q(u,v)-\langle\Div H,\Phi_{u,v}\rangle .
	\end{equation}
	Here $H=C-C_*$ is extended by zero. In particular,
	\begin{equation}\label{eq:mixed-moment-bound}
		\begin{aligned}
			|b_H(u,v)-\mathfrak m(H)Q(u,v)|
			&\lesssim_\Omega
			\bigl(|\eps(u)(0)|+|\nabla^2u|\bigr)\\
			&\qquad{}\times\bigl(|\eps(v)(0)|+|\nabla^2v|\bigr)
			\|\Div H\|_{H^{-1}(\R^3)} .
		\end{aligned}
	\end{equation}
	If $u,v$ are homogeneous quadratics, we can choose $\Phi_{u,v}$
	homogeneous of degree three.
	
	\begin{proof}[Derivation of \eqref{eq:quadratic-moment} and \eqref{eq:mixed-moment-bound}]
		By the definition of the symmetric product on $V$,
		\[
		\langle H,\Pi_{u,v}\rangle_{\mathrm{HS}}
		=(H\eps(u)):\eps(v).
		\]
		By Lemma~\ref{lem:moment-remainder} it suffices to verify
		\begin{equation}\label{eq:quadratic-form}
			\mathfrak l(\Pi_{u,v})=Q(u,v).
		\end{equation}
		Both sides are symmetric and bilinear, so we first take $v=u$.
		Write $\beta_{ijm}=\partial_m\eps_{ij}(u)$ and $J=J_u$.
		Since the strain is affine, differentiating its product gives
		\[
		\partial_m\partial_n(\Pi_{u,u})_{ijk\ell}
		=\beta_{ijm}\beta_{k\ell n}+\beta_{ijn}\beta_{k\ell m}.
		\]
		In \eqref{eq:quotient-functional}, the two terms in the expression
		\eqref{eq:alternating-symbol} for $A$ contribute equally by symmetry
		in $k,\ell$. Hence
		\[
		\mathfrak l(\Pi_{u,u})=
		2e_{ikm}e_{j\ell n}
		\bigl(\beta_{ijm}\beta_{k\ell n}
		+\beta_{ijn}\beta_{k\ell m}\bigr).
		\]
		To determine the signs, expand the first contraction. Antisymmetry
		in $i,m$ eliminates the term containing $\partial_m\partial_i u_j$,
		and the cyclic permutation $(i,k,m)\mapsto(k,m,i)$ preserves
		the sign of the alternating symbol. Thus
		\[
		\begin{aligned}
			e_{ikm}\beta_{ijm}
			&=\frac12 e_{ikm}
			(\partial_m\partial_j u_i+\partial_m\partial_i u_j)\\
			&=\frac12 e_{kmi}\partial_j\partial_m u_i
			=\frac12 J_{kj}.
		\end{aligned}
		\]
		Relabeling indices and using $\beta_{ijm}=\beta_{jim}$ gives
		\[
		\begin{aligned}
			e_{j\ell n}\beta_{k\ell n}&=-\frac{1}{2} J_{jk},\\
			e_{j\ell n}\beta_{ijn}&=\frac{1}{2} J_{\ell i},\\
			e_{ikm}\beta_{k\ell m}&=-\frac{1}{2} J_{i\ell}.
		\end{aligned}
		\]
		Substituting the four contractions in pairs gives
		\begin{equation}\label{eq:curl-sign}
			\begin{aligned}
				\mathfrak l(\Pi_{u,u})
				&=2\left[
				\left(\frac{J_{kj}}2\right)\left(-\frac{J_{jk}}2\right)
				+\left(\frac{J_{\ell i}}2\right)\left(-\frac{J_{i\ell}}2\right)
				\right]\\
				&=-\frac12 J_{kj}J_{jk}-\frac12 J_{\ell i}J_{i\ell}\\
				&=-\Tr(J^2).
			\end{aligned}
		\end{equation}
		Polarization proves \eqref{eq:quadratic-form}. With
		$\Phi_{u,v}=\Phi_{\Pi_{u,v}}$, the identity
		\eqref{eq:moment-remainder} becomes \eqref{eq:quadratic-moment}.
		Linearity of the choice in Lemma~\ref{lem:moment-remainder}
		preserves symmetry and bilinearity in $u,v$, and for homogeneous
		quadratics the test field is homogeneous of degree three.
		Since $\eps(u)(x)=\eps(u)(0)+\sum_m x_m\partial_m\eps(u)$ and
		$|\nabla\eps(u)|\le|\nabla^2u|$,
		\[
		\|\Pi_{u,v}\|_{\mathrm{coef}}\lesssim
		(|\eps(u)(0)|+|\nabla^2u|)(|\eps(v)(0)|+|\nabla^2v|).
		\]
		Applying \eqref{eq:moment-remainder-bound} with $S=\overline\Omega$
		gives \eqref{eq:mixed-moment-bound}.
	\end{proof}
	
	For reference solutions $u,v$ of degree at most two with traces $f,g$,
	substitution into \eqref{eq:polarized-defect} yields
	\begin{equation}\label{eq:polynomial-work-identity}
		\langle\Delta\Lambda f,g\rangle_{\partial\Omega}
		=\mathfrak m(H)Q(u,v)-\langle\Div H,\Phi_{u,v}\rangle-a_C(w_f,w_g).
	\end{equation}
	Suppose that $C\in\mathfrak C_*$ and that the six work measurements for affine displacements and $\T$ agree with their reference values.
	By \eqref{eq:quant-div} with $\Sigma=\supp H$, we have
	$\Div H=0$ on $\R^3$. If $\Delta W(f)=0$ as well, then
	\eqref{eq:polynomial-work-identity} with $g=f$ reduces to
	\begin{equation}\label{eq:moment-energy-balance}
		a_C(w_f,w_f)=\mathfrak m(H)Q(u).
	\end{equation}
	For each prescribed displacement $f$ with $\Delta W(f)=0$, the
	left-hand side is nonnegative and the same scalar $\mathfrak m(H)$
	occurs on the right.
	If the values of $Q$ have opposite signs, that scalar must vanish.
	A field $U$ with $Q(U)=0$ already has zero correction energy when
	its work agrees with the reference. To use such a field to control
	the moment, we must know whether $Q(U,W)$ can be nonzero for some
	other field $W$. This is the distinction between the zero set and
	the radical of $Q$.
	
	\begin{lemma}\label{lem:signs}
		For every positive definite constant $C_*$, the map $U\mapsto J_U$
		from homogeneous quadratic reference solutions to the trace-free
		$3\times3$ matrices is surjective.
		On $\mathscr Q_*$, let $n_+$ and $n_-$ denote the positive and
		negative indices of inertia of $Q$. The radical
		$\operatorname{rad}Q$ consists of the fields $U\in\mathscr Q_*$
		for which $Q(U,W)=0$ for every $W\in\mathscr Q_*$. Set
		$n_0=\dim\operatorname{rad}Q$. Then
		\begin{equation}\label{eq:moment-inertia}
			\begin{gathered}
				(n_+,n_-,n_0)=(3,5,7),\\
				\operatorname{rad}Q
				=\{\nabla p:p\text{ homogeneous cubic},\ L_*\nabla p=0\}.
			\end{gathered}
		\end{equation}
	\end{lemma}
	
	\begin{proof}
		We first prescribe $J_U$ and then enforce equilibrium while
		preserving $J_U$. Since $\Div\Curl U=0$,
		every $J_U$ is trace-free. Conversely, for a trace-free matrix
		$B$ put $v_B(x)=(Bx)\times x/3$. The vector product rule gives
		\[
		\begin{aligned}
			\Curl((Bx)\times x)
			&=3Bx-(\Tr B)x+(x\cdot\nabla)(Bx)-(Bx\cdot\nabla)x\\
			&=3Bx-(\Tr B)x .
		\end{aligned}
		\]
		Thus $\Curl v_B=Bx$ and $J_{v_B}=B$.
		
		Adding the gradient of a homogeneous cubic leaves the curl
		unchanged. To see that such a gradient can correct any constant
		residual $L_*v_B$, suppose $z\in\R^3$ is orthogonal to the range
		of $p\mapsto L_*\nabla p$ on homogeneous cubics. For
		$p_z(x)=(z\cdot x)^3/6$ one has
		\[
		\eps(\nabla p_z)=(z\cdot x)\,z\otimes z,\qquad
		L_*\nabla p_z=\Gamma(z)z .
		\]
		Consequently
		\[
		0=z\cdot L_*\nabla p_z
		=\bigl(C_*(z\otimes z)\bigr):(z\otimes z)
		\ge c|z|^4 .
		\]
		Hence $z=0$. Since $L_*v_B$ is constant, choose a homogeneous
		cubic $p$ with $L_*\nabla p=-L_*v_B$. Then $U=v_B+\nabla p$
		is a reference solution with $J_U=B$.
		
		It remains to identify the kernel. By homogeneity, $J_U=0$
		is equivalent to $\Curl U=0$. In this case $\nabla U$ is
		symmetric and Euler's identity gives
		\[
		\nabla(x\cdot U)=U+(\nabla U)^{\mathsf T}x
		=U+(x\cdot\nabla)U=3U .
		\]
		Thus $U=\nabla(x\cdot U/3)$, and the kernel has dimension $15-8=7$.
		
		Write $J_U=J_{\mathrm{s}}+J_{\mathrm{sk}}$, where
		$J_{\mathrm{s}}$ is symmetric and $J_{\mathrm{sk}}$ is
		skew-symmetric. Since
		$\Tr(J_{\mathrm{s}}J_{\mathrm{sk}})=0$ and
		$\Tr(J_{\mathrm{sk}}^2)=-|J_{\mathrm{sk}}|^2$, we have
		\begin{equation}\label{eq:curl-split}
			Q(U)=|J_{\mathrm{sk}}|^2-|J_{\mathrm{s}}|^2.
		\end{equation}
		By \eqref{eq:curl-split}, the skew-symmetric and symmetric
		trace-free subspaces are orthogonal for the induced form.
		It is positive definite on the former and negative definite on
		the latter. Surjectivity gives $\operatorname{rad}Q=\ker(U\mapsto
		J_U)$ and $(n_+,n_-,n_0)=(3,6-1,15-8)=(3,5,7)$.
	\end{proof}
	
	Under \eqref{eq:positive-cancellation}, summing the three identities
	in \eqref{eq:moment-energy-balance} with weights $p_1,p_2,p_3$
	eliminates the common moment. Under \eqref{eq:zero-moment-coefficient},
	pairing $U_j$ with an auxiliary field determines the moment.
	
	For this purpose Lemma~\ref{lem:signs} gives, for each $U$ with
	$Q(U)=0$ and $J_U\ne0$, a homogeneous quadratic
	reference solution $\widetilde U$ satisfying
	\begin{equation}\label{eq:null-partner}
		\begin{gathered}
			J_{\widetilde U}=-\frac{J_U^{\mathsf T}}{|J_U|^2},\\
			Q(\widetilde U)=0,\qquad Q(U,\widetilde U)=1.
		\end{gathered}
	\end{equation}
	
	Indeed, $\Tr((J_U^{\mathsf T})^2)=\Tr(J_U^2)=0$ and
	$\Tr(J_UJ_U^{\mathsf T})=|J_U|^2$.
	
	The energy condition reduces equality of the data to a linear
	system for $H$. The rank test in Section~\ref{subsec:transverse-test}
	determines when this system has only the zero solution.
	
	\begin{corollary}
		\label{cor:three-sources}
		Let $\boldsymbol f=(f^1,\ldots,f^6,g_1,g_2,g_3)$ consist of the
		boundary traces of the nine fields in \eqref{eq:minimal-family}.
		Write $T^a=\nabla^2 U_a$ for $1\le a\le3$ and suppose that
		$(U_1,U_2,U_3)$ satisfies \eqref{eq:positive-cancellation} or
		\eqref{eq:zero-moment-coefficient}.
		
		For $C\in\mathfrak C_*$, set $d=d_{\boldsymbol f,\T}$.
		Then $d=0$ if and only if $H$ satisfies
		\begin{equation}\label{eq:exact-source-reduction}
			\begin{aligned}
				\Div H&=0 &&\text{in }\mathcal D'(\R^3),\\
				F_HT^a&=0 &&\text{a.e. in }\R^3,\quad 1\le a\le3 .
			\end{aligned}
		\end{equation}
		
		If \eqref{eq:uniform-class-bounds} and \eqref{eq:fixed-support}
		hold and $d\le1$, then
		\begin{equation}\label{eq:three-source-bounds}
			\begin{aligned}
				\|\Div H\|_{H^{-1}(\R^3)}&\lesssim d^{1/2},\\
				\|w_{g_a}\|_{H^1(\Omega)}+\|F_HT^a\|_{H^{-1}(\R^3)}
				&\lesssim d^{\gamma_a}\qquad(1\le a\le3),
			\end{aligned}
		\end{equation}
		where $\gamma_a$ is given by \eqref{eq:energy-exponents}.
		The constants may depend on $\Omega,\Sigma,c,M,C_*$ and the fixed
		family.
	\end{corollary}
	
	\begin{proof}
		Assume \eqref{eq:uniform-class-bounds} and \eqref{eq:fixed-support}.
		We first estimate the correction energies for any fixed number
		$\ell\ge1$ of additional displacements, since we also need the case
		$\ell=4$ in the proof of Theorem~\ref{thm:tenth-test}. For
		$1\le a\le\ell$, let $g_a$ be the trace of $u_a(x)=A_ax+U_a(x)$
		with $A_a\in V$ and $U_a\in\mathscr Q_*$. Write $Q_a=Q(U_a)$ and
		$\mathfrak e_a=\mathfrak e_{g_a g_a}(H)$. Let $d$ denote the
		discrepancy \eqref{eq:common-errors} for the six affine traces
		and $g_1,\ldots,g_\ell$, and suppose that $d\le1$.
		By \eqref{eq:affine-data-bounds},
		$\|\Div H\|_{H^{-1}}\lesssim d^{1/2}$. For each $a$,
		\eqref{eq:polynomial-work-identity} gives
		\[
		\mathfrak e_a-\mathfrak m(H)Q_a
		=-\Delta W(g_a)-\langle\Div H,\Phi_{u_a,u_a}\rangle .
		\]
		Since $|\Delta W(g_a)|\le d$, it follows from
		\eqref{eq:mixed-moment-bound} that
		\begin{equation}\label{eq:energy-moment-error}
			|\mathfrak e_a-\mathfrak m(H)Q_a|
			\lesssim d+\|\Div H\|_{H^{-1}}\lesssim d^{1/2}
			\qquad(1\le a\le\ell).
		\end{equation}
		
		If $p_1,\ldots,p_\ell>0$ satisfy $\sum_{b=1}^{\ell}p_bQ_b=0$,
		nonnegativity of the energies gives
		\[
		0\le p_a\mathfrak e_a
		\le\sum_{b=1}^{\ell}p_b\mathfrak e_b
		=\sum_{b=1}^{\ell}p_b\bigl(\mathfrak e_b-\mathfrak m(H)Q_b\bigr)
		\lesssim d^{1/2}.
		\]
		Thus $\mathfrak e_a^{1/2}\lesssim d^{1/4}$ for every $a$.
		For an individual index with $Q_a=0$ the same estimate follows
		directly from \eqref{eq:energy-moment-error}, regardless of the
		other coefficients. The constants are uniform in $C$ for the
		fixed displacements and weights.
		
		Now let $\ell=3$ and suppose that \eqref{eq:positive-cancellation}
		fails. The energy condition then gives an index $j$ with $Q_j=0$
		and $J_j\ne0$ by \eqref{eq:zero-moment-coefficient}. For this index
		$\mathfrak e_j^{1/2}\lesssim d^{1/4}$.
		Choose $\widetilde U$ from \eqref{eq:null-partner} for $U=U_j$.
		Since $Q$ depends only on the quadratic parts,
		$Q(u_j,\widetilde U)=Q(U_j,\widetilde U)=1$. Consequently
		\eqref{eq:quadratic-moment} gives
		\[
		\mathfrak m(H)=b_H(u_j,\widetilde U)
		+\langle\Div H,\Phi_{u_j,\widetilde U}\rangle .
		\]
		Take $\chi\in C_c^\infty(\Omega)$ equal to one near $\Sigma$.
		The field $\chi\widetilde U$ is an admissible test in
		\eqref{eq:correction-weak}, and the cutoff leaves the integral
		against $H$ unchanged. We obtain
		\[
		b_H(u_j,\widetilde U)=b_H(u_j,\chi\widetilde U)
		=-a_C(w_{g_j},\chi\widetilde U).
		\]
		Thus \eqref{eq:mixed-moment-bound} and Cauchy--Schwarz give
		\[
		\begin{aligned}
			|\mathfrak m(H)|
			&\lesssim |a_C(w_{g_j},\chi\widetilde U)|+d^{1/2}\\
			&\lesssim \mathfrak e_j^{1/2}+d^{1/2}\lesssim d^{1/4}.
		\end{aligned}
		\]
		For each $a$ with $Q_a\ne0$, \eqref{eq:energy-moment-error} now gives
		\[
		0\le \mathfrak e_a
		\le |\mathfrak m(H)|\,|Q_a|+
		|\mathfrak e_a-\mathfrak m(H)Q_a|
		\lesssim d^{1/4}.
		\]
		Taking the square root gives the exponent $1/8$ for these indices.
		
		In both cases $\mathfrak e_a^{1/2}\lesssim d^{\gamma_a}$.
		Applying \eqref{eq:single-load-source} to $u_a$ gives
		\[
		\begin{aligned}
			\|w_{g_a}\|_{H^1(\Omega)}+\|F_HT^a\|_{H^{-1}(\R^3)}
			&\lesssim\mathfrak e_a^{1/2}+\|\Div H\|_{H^{-1}(\R^3)}\\
			&\lesssim d^{\gamma_a}+d^{1/2}\lesssim d^{\gamma_a}.
		\end{aligned}
		\]
		This proves \eqref{eq:three-source-bounds}.
		
		For a single $C\in\mathfrak C_*$, choose $\Sigma=\supp H$ and
		bounds $c,M$ valid for $C$ and $C_*$. If $d=0$, the estimates
		\eqref{eq:three-source-bounds} give \eqref{eq:exact-source-reduction}.
		Conversely, if $\Div H=0$, Lemma~\ref{lem:moment} gives
		$\int_{\R^3}H\,\dd x=0$. Taking the trace yields $\T(C)=\T(C_*)$.
		If also $F_HT^a=0$ for all three indices, then
		\eqref{eq:divergence} and \eqref{eq:two-equilibrium} give
		$R_f=0$ for each of the nine prescribed displacements $f$. By
		\eqref{eq:global-source}, $\Delta\Lambda f=0$ for each such
		$f$, so $d=0$.
	\end{proof}
	
	\subsection{The transverse rank test}\label{subsec:transverse-test}
	
	We consider the system in \eqref{eq:exact-source-reduction} for
	an arbitrary family of $m$ Hessians. When $m=3$, the domain and
	codomain of $\mathcal A_{\boldsymbol T}(\omega)$ both have
	dimension six.
	
	Retaining the divergence equations allows us to test injectivity
	on the fixed tensor space $\E$ for every $\xi\ne0$. Set
	\begin{equation}\label{eq:combined-rank}
		\mathcal M_\xi G
		=\bigl((\xi_jG_{ijk\ell})_{i,k,\ell},\,F_GT^1,\ldots,F_GT^m\bigr),
		\qquad G\in\E .
	\end{equation}
	To construct perturbations that preserve the trace pointwise,
	we also consider $\mathcal M_\xi^qG=(\mathcal M_\xi G,q(G))$.
	The first block of $\mathcal M_\xi$ has kernel $\E_\xi$ of
	dimension six. Restriction of the other blocks to this kernel
	gives, for $\xi\ne0$,
	\[
	\operatorname{rank}\mathcal M_\xi
	=15+\operatorname{rank}\mathcal A_{\boldsymbol T}(\xi).
	\]
	In particular, the rank condition \eqref{eq:joint-rank} is equivalent to
	$\operatorname{rank}\mathcal M_\omega=21$ for some $\omega$.
	The advantage of the larger matrix is that its entries are
	polynomials in $\xi$.
	
	\begin{lemma}\label{lem:rank-test}
		Consider the system on $\R^3$
		\begin{equation}\label{eq:rank-system}
			\Div H=0,\qquad
			F_HT^a=0\quad(1\le a\le m),
		\end{equation}
		either alone or with the additional equation $q(H)=0$.
		
		The corresponding map is $\mathcal M_\xi$ in the first case
		and $\mathcal M_\xi^q$ in the second. In either case, the only
		solution in $L^2(\R^3;\E)$ is zero if and only if this map has
		rank $21$ at some $\omega\in S^2$.
		If the rank is smaller in every direction, each ball $B\subset\R^3$ supports
		an infinite-dimensional subspace of smooth compactly supported
		solutions with all moments of orders less than fifteen equal to zero.
	\end{lemma}
	
	\begin{proof}
		Let $M(\xi)$ be the matrix of this map in fixed real bases.
		After taking the Fourier transform and dividing the divergence
		equations by $\mathrm i$, we obtain $M(\xi)\widehat H(\xi)=0$ in
		$L^2_{\mathrm{loc}}$. If the rank is $21$ at $\omega$, some minor
		of order $21$ is a polynomial nonzero at $\omega$.
		Its zero set has measure zero, by induction on the dimension
		and Fubini's theorem. Outside that set the complex kernel is
		trivial. Hence $\widehat H=0$ almost everywhere.
		
		Suppose next that the rank is deficient on $S^2$. Rescaling
		a nonzero frequency only rescales the divergence rows, so
		\[
		15\le r:=\max_{\xi\ne0}\operatorname{rank}M(\xi)\le20 .
		\]
		At a maximizing frequency, we select fifteen independent rows
		from the divergence block and complete them to $r$ independent
		rows by adding constant rows. These rows contain a nonzero minor
		of order $r$. Its columns and one additional column determine
		an $r\times(r+1)$ submatrix $N(\xi)$ with fixed row and column
		indices.
		
		Let $c_1,\ldots,c_{r+1}$ be the selected column indices and
		let $N_{\widehat j}$ denote $N$ with its $j$th column deleted.
		Define the coordinates of $\mathsf S(\xi)\in\E$ by
		\[
		\begin{aligned}
			\mathsf S_{c_j}(\xi)&=(-1)^{j+1}\det N_{\widehat j}(\xi)
			&&(1\le j\le r+1),\\
			\mathsf S_{c}(\xi)&=0           &&(c\notin\{c_1,\ldots,c_{r+1}\}).
		\end{aligned}
		\]
		The minor chosen above shows that $\mathsf S$ is nonzero.
		Each component is homogeneous of degree fifteen because exactly
		fifteen rows are linear in $\xi$. For the restriction $r_i(\xi)$
		of row $i$ of $M(\xi)$ to the selected columns, expansion along
		the first row gives
		\[
		(M(\xi)\mathsf S(\xi))_i
		=\det\begin{pmatrix}r_i(\xi)\\ N(\xi)\end{pmatrix}=0,
		\]
		since the matrix has $r+1$ rows and rank at most $r$.
		
		This polynomial identity holds also at $\xi=0$. Substituting
		the commuting derivatives for $\xi$ gives solutions supported
		in any prescribed ball $B$,
		\[
		D=\mathsf S(\partial)\psi,\qquad \psi\in C_c^\infty(B;\R).
		\]
		For $|\alpha|<15$, integration by parts gives
		\[
		\int_B x^\alpha D(x)\,\dd x
		=(-1)^{15}\int_B\psi(x)\mathsf S(\partial)x^\alpha\,\dd x=0 .
		\]
		Finally, $\widehat D(\xi)=\mathrm i^{15}\mathsf S(\xi)\widehat\psi(\xi)$.
		At least one component of $\mathsf S$ is a nonzero polynomial,
		so $\psi\mapsto D$ is injective. Its range is infinite-dimensional.
	\end{proof}
	
	\subsection{Products of linear strains}\label{subsec:linear-strains}
	
	A single independence property of linear strains underlies both
	the lower bound on the number of work measurements and the construction of
	exact corrections in Lemma~\ref{lem:quadratic-inverse}.
	Let $\mathscr S_1=\{\eps(U):U\in\mathscr Q_*\}$ be the space of
	linear strains of homogeneous quadratic reference solutions.
	The map $U\mapsto\eps(U)$ is injective on $\mathscr Q_*$ since a
	homogeneous quadratic rigid motion is zero. Thus
	$\dim\mathscr S_1=15$. For $L\in\mathscr S_1$, we denote the corresponding
	quadratic field by $U_L$ and its Hessian by $T_L$.
	
	In the symmetric tensor square $\Sym^2\mathscr S_1$, evaluation
	at $x$ in the first factor and $y$ in the second sends
	$L_j\otimes L_j$ to $L_j(x)\otimes L_j(y)$.
	
	\begin{lemma}\label{lem:linear-products}
		For any finite family $L_j\in\mathscr S_1$ and real $d_j$, if
		$\sum_j d_j L_j(x)\otimes L_j(x)=0$ for every $x$, then
		\[
		\sum_j d_j L_j\otimes L_j=0\quad\text{in }\Sym^2\mathscr S_1 .
		\]
	\end{lemma}
	\begin{proof}
		The stresses $\sigma^a=C_*L_a$ are symmetric and divergence-free.
		Write $\sigma^a_{ij}(x)=Z^a_{ijm}x_m$, so $Z^a_{ijm}=Z^a_{jim}$
		and $\sum_j Z^a_{ijj}=0$. Applying $C_*$ to both factors of the
		given identity yields
		\[
		Y_{ijm,k\ell n}x_mx_n=0,\qquad
		Y_{ijm,k\ell n}:=\sum_a d_a Z^a_{ijm}Z^a_{k\ell n}.
		\]
		The tensor $Y$ is symmetric under interchange of the two triples
		of indices. Comparing coefficients of $x_mx_n$ also gives
		$Y_{ijm,k\ell n}=-Y_{ijn,k\ell m}$. We represent this
		antisymmetry using the alternating symbol,
		\[
		Y_{ijm,k\ell n}=e_{mnp}D_{ijk\ell p},\qquad
		D_{ijk\ell p}=\frac{1}{2} e_{mnp}Y_{ijm,k\ell n}.
		\]
		
		Contracting the derivative index with a stress index in each
		factor separately gives
		\[
		\begin{aligned}
			0&=\sum_jY_{ijj,k\ell n}=\sum_{j,p}e_{jnp}D_{ijk\ell p},\\
			0&=\sum_\ell Y_{ijm,k\ell\ell}=\sum_{\ell,p}e_{m\ell p}D_{ijk\ell p}.
		\end{aligned}
		\]
		The first identity says that the antisymmetric part in $j,p$
		vanishes, and the second gives the same conclusion for $\ell,p$.
		Together with the symmetries in $i,j$ and $k,\ell$, these are
		the four adjacent transpositions in the order $(i,j,p,\ell,k)$.
		Thus $D$ is fully symmetric. On the other hand, interchanging
		the two triples in $Y$ and relabeling $m,n$ gives
		\[
		D_{ijk\ell p}
		=\frac{1}{2} e_{mnp}Y_{k\ell n,ijm}
		=-D_{k\ell ijp}=-D_{ijk\ell p}.
		\]
		Hence $D=0$ and $Y=0$. Since $C_*$ is invertible, the coefficient
		map $L\mapsto Z$ is injective. Its tensor square is therefore
		injective as well, which proves the assertion.
	\end{proof}
	
	\section{Exact recognition and minimality}\label{sec:recognition}
	
	We prove Theorems~\ref{thm:minimal} and~\ref{thm:classify}.
	For families of the form \eqref{eq:minimal-family}, the two issues are
	whether the transverse equations determine $H$ and whether the
	work data force those equations. We then prove the lower bound of
	nine work measurements for families with arbitrary mixtures of
	affine and quadratic parts.
	
	\subsection{The minimum number of independent quadratic parts}\label{subsec:quadratic-count}
	
	The transverse rank test gives a necessary condition for recognition
	by an arbitrary family of polynomial boundary displacements.
	
	\begin{proposition}\label{prop:rank-recognition}
		If a family of boundary displacements of degree at most two
		recognizes $C_*$ with $\T$, then the quadratic parts of the
		reference solutions span a space of dimension at least three. For a family of the form
		\eqref{eq:minimal-family}, condition \eqref{eq:joint-rank} is
		necessary. It is also sufficient if \eqref{eq:positive-cancellation}
		or \eqref{eq:zero-moment-coefficient} holds.
	\end{proposition}
	
	\begin{proof}
		For a family of the form \eqref{eq:minimal-family} satisfying
		the energy condition, Corollary~\ref{cor:three-sources}
		shows that equality of the data implies \eqref{eq:rank-system}
		with $m=3$. Since the zero extension of $H$ belongs to
		$L^2(\R^3;\E)$, Lemma~\ref{lem:rank-test} and \eqref{eq:joint-rank}
		give $H=0$.
		
		For necessity, let $B\Subset\Omega$ be any ball. If the triple
		fails \eqref{eq:joint-rank}, Lemma~\ref{lem:rank-test} gives a
		nonzero $D\in C_c^\infty(B;\E)$ satisfying \eqref{eq:rank-system}
		with zero mean. For a family with at most two independent quadratic
		parts we can impose the additional equation $q(D)=0$. Indeed,
		choose two homogeneous quadratic reference solutions spanning
		all the quadratic parts, adjoining zero fields if necessary.
		For $\xi\ne0$, the divergence block in \eqref{eq:combined-rank}
		has rank $15$. On its kernel $\E_\xi$, each of the two contractions
		takes values in $\xi^\perp$, and the trace contributes at most one
		further independent equation. Hence
		\begin{equation}\label{eq:two-field-rank}
			\operatorname{rank}\mathcal M_\xi^q
			\le 15+2+2+1=20 \qquad(\xi\ne0).
		\end{equation}
		The augmented version of the lemma now gives such a $D$.
		
		In either case set $C=C_*+tD$. For small $|t|$ this is admissible
		and $\T(C)-\T(C_*)=t\,q(\int_B D\,\dd x)=0$. For each prescribed trace $f$, write
		$u_f(x)=Ax+U(x)+r(x)$, where $A\in V$, $U$ is homogeneous
		quadratic and $r$ is a rigid motion. Since $\eps(r)=0$ and
		$\nabla^2r=0$, the field $u(x)=Ax+U(x)$ gives the same source
		as $u_f$. Thus \eqref{eq:two-equilibrium} yields
		\[
		(R_f)_i=t\bigl((\Div D)_{ik\ell}\eps_{k\ell}(u)
		+(F_D\nabla^2U)_i\bigr)=0 .
		\]
		Here the last contraction vanishes by linearity in the Hessian.
		Equation~\eqref{eq:global-source} gives $\Delta\Lambda f=0$,
		so every work measurement is unchanged for all sufficiently small
		$t$, although $C\ne C_*$ when $t\ne0$.
	\end{proof}
	
	To attain this lower bound, we prescribe the planar second
	derivatives of three quadratic fields. These derivatives determine
	the transverse map at $e_3$. We can therefore use terms involving
	$x_3$ to enforce equilibrium and to cancel $Q$ on the entire span.
	Let $\pi_{12}$ denote projection onto the first two coordinates.
	
	\begin{proposition}\label{prop:joint-triple}
		For each positive definite $C_*\in\E$ there are homogeneous
		quadratic reference solutions $U_1,U_2,U_3$, with coefficients
		rational in the entries of $C_*$, such that
		\begin{equation}\label{eq:span-zero}
			Q\Bigl(\sum_{j=1}^3 z_jU_j\Bigr)=0\qquad(z\in\R^3).
		\end{equation}
		The matrix of
		\begin{equation}\label{eq:transverse-rank-matrix}
			\E_{e_3}\longrightarrow(\R^2)^3,\qquad
			G\longmapsto\bigl(\pi_{12}F_G\nabla^2 U_j\bigr)_{j=1}^3
		\end{equation}
		is independent of $C_*$ and has determinant one in the coordinates
		of \eqref{eq:planar-rank}. Hence the work measurements for
		\eqref{eq:minimal-family} together with $\T$ recognize $C_*$
		for arbitrary affine parts $A_jx$.
	\end{proposition}
	
	\begin{proof}
		We begin with the planar trial fields
		\[
		v_1=\frac{1}{2} x_1^2e_1,\qquad
		v_2=\frac{1}{2} x_2^2e_2,\qquad
		v_3=\left(x_1x_2+\frac{1}{2}x_2^2\right)e_1.
		\]
		
		The field $v_3$ has two equal mixed derivatives and one nonzero
		pure second derivative. Thus \eqref{eq:quadratic-equilibrium}
		gives, for $i=1,2$,
		\[
		\bigl((F_G\nabla^2v_j)_i\bigr)_{j=1}^3
		=\bigl(G_{i111},G_{i222},G_{i112}+G_{i211}+G_{i212}\bigr).
		\]
		For $G\in\E_{e_3}$, every component with an index equal to three
		vanishes. In the six remaining independent coordinates the
		minor and major symmetries give
		\begin{equation}\label{eq:planar-rank}
			\begin{pmatrix}
				\pi_{12}F_G\nabla^2v_1\\
				\pi_{12}F_G\nabla^2v_2\\
				\pi_{12}F_G\nabla^2v_3
			\end{pmatrix}
			=
			\begin{pmatrix}
				1&0&0&0&0&0\\
				0&1&0&0&0&0\\
				0&0&1&0&0&0\\
				0&0&0&1&0&0\\
				0&2&0&0&1&0\\
				0&0&1&0&1&1
			\end{pmatrix}
			\begin{pmatrix}
				G_{1111}\\G_{1112}\\G_{1222}\\G_{2222}\\G_{1212}\\G_{1122}
			\end{pmatrix}.
		\end{equation}
		This unit lower triangular matrix has determinant one.
		
		For $z\in\R^3$ we use $a,b\in\R$ to adjust the curl and a vector
		$h$ to cancel the constant residual in the equilibrium equation.
		Define
		\begin{equation}\label{eq:corrected-trials}
			\begin{aligned}
				v(z,a,b)&=\sum_{j=1}^3 z_jv_j+x_3(a x_1e_1+b x_2e_2),\\
				h(z,a,b)&=-\Gamma(e_3)^{-1}L_*v(z,a,b),\\
				U(z,a,b)&=v(z,a,b)+\frac{1}{2} x_3^2h(z,a,b).
			\end{aligned}
		\end{equation}
		Since $v$ is homogeneous quadratic, $L_*v$ is a constant vector
		depending linearly on $(z,a,b)$. The acoustic matrix $\Gamma(e_3)$
		is positive definite. Thus $h$ is well defined, depends linearly
		on the same parameters and satisfies
		\[
		L_*U(z,a,b)=L_*v(z,a,b)+\Gamma(e_3)h(z,a,b)=0 .
		\]
		Every added term has zero purely planar second derivatives, so
		\begin{equation}\label{eq:planar-preservation}
			F_G\nabla^2 U(z,a,b)=\sum_{j=1}^3 z_jF_G\nabla^2 v_j
			\qquad(G\in\E_{e_3}).
		\end{equation}
		
		To make $Q$ vanish on the entire span, we choose $a,b$ as linear
		functions of $z$.
		Differentiating \eqref{eq:corrected-trials} gives
		\[
		\begin{aligned}
			\Curl U&=(-b x_2-h_2x_3,\,a x_1+h_1x_3,\,-z_3(x_1+x_2)),\\
			J_U&=\begin{pmatrix}
				0&-b&-h_2\\ a&0&h_1\\ -z_3&-z_3&0
			\end{pmatrix}.
		\end{aligned}
		\]
		The diagonal of $J_U$ is zero, so the trace of $J_U^2$ is
		twice the sum of the three products of opposite off-diagonal
		entries. Hence
		\[
		\Tr(J_U^2)=2(-ab+z_3h_2-z_3h_1).
		\]
		Write $h_1-h_2=\ell(z)+\alpha a+\beta b$, where $\ell$ is linear
		and $\alpha,\beta$ are scalars. By \eqref{eq:curl-sign},
		\[
		\frac{1}{2} Q(U) = ab+z_3(h_1-h_2)
		=a(b+\alpha z_3)+z_3\bigl(\ell(z)+\beta b\bigr).
		\]
		We first make the coefficient of $a$ equal to $z_3$ and then
		cancel the second term. This gives
		\begin{equation}\label{eq:null-triple}
			\begin{gathered}
				b(z)=(1-\alpha)z_3,\qquad a(z)=-\ell(z)-\beta b(z),\\
				U_j=U(e_j,a(e_j),b(e_j))\qquad(1\le j\le3).
			\end{gathered}
		\end{equation}
		The formulas in \eqref{eq:null-triple} remain valid when $z_3=0$
		or $\alpha=1$. For every $z$,
		\[
		\frac{1}{2} Q(U)=a(z)z_3+z_3\bigl(\ell(z)+\beta b(z)\bigr)=0 .
		\]
		The field $U(z,a(z),b(z))$ depends linearly on $z$ and therefore
		equals $\sum_jz_jU_j$. This proves \eqref{eq:span-zero}.
		All coefficients are rational in the entries of $C_*$, since
		the only inversion is that of $\Gamma(e_3)$. By
		\eqref{eq:planar-preservation}, the matrix of the map in
		\eqref{eq:transverse-rank-matrix} is precisely the matrix in
		\eqref{eq:planar-rank}. For
		$\boldsymbol T=(\nabla^2 U_1,\nabla^2 U_2,\nabla^2 U_3)$ we therefore
		have $\sigma_{\boldsymbol T}(e_3)>0$, which proves \eqref{eq:joint-rank}.
		Since all three $Q(U_j)$ vanish,
		\eqref{eq:positive-cancellation} holds with
		$p_1=p_2=p_3=1$.
		Proposition~\ref{prop:rank-recognition} proves recognition.
	\end{proof}
	
	This construction proves the existence assertion of
	Theorem~\ref{thm:minimal}. The choice of a triple for optimal
	stability in Proposition~\ref{prop:regular-choice} will also
	take account of the directions in which the rank drops.
	
	\subsection{Necessity of the energy condition}
	\label{subsec:energy-necessity}
	
	The six work measurements for affine displacements and the trace integral, when
	equal to their reference values, imply $\Div H=0$. Let $g_a$ be the trace
	of $u_a(x)=A_ax+U_a(x)$ in \eqref{eq:minimal-family}. Then
	\eqref{eq:polynomial-work-identity} gives
	\[
	\Delta W(g_a)=\mathfrak m(H)Q_a-\mathfrak e_{g_a g_a}(H)
	\qquad(1\le a\le3).
	\]
	Thus $\Delta W(g_a)=0$ is equivalent to \eqref{eq:moment-energy-balance}
	for $u=u_a$ and $f=g_a$.
	If the energy condition fails, we can vary the correction energies
	independently to leading order and match them to a common nonzero
	moment.
	
	\begin{proposition}
		\label{prop:energy-necessity}
		If the work measurements for \eqref{eq:minimal-family} together
		with $\T$ recognize $C_*$, then at least one of
		\eqref{eq:positive-cancellation} and \eqref{eq:zero-moment-coefficient}
		holds.
	\end{proposition}
	
	\begin{proof}
		By Proposition~\ref{prop:rank-recognition} we have \eqref{eq:joint-rank}.
		Suppose that both alternatives in the energy condition fail.
		Fix a ball $B\Subset\Omega$. We construct a real analytic curve of smooth
		contrasts $H(t)$ supported in a fixed compact subset of $B$,
		with $H(0)=0$, $H'(0)\ne0$ and
		\begin{equation}\label{eq:energy-failure-data}
			\begin{aligned}
				\T(C_*+H(t))&=\T(C_*),\\
				\Lambda_{C_*+H(t)}f&=\Lambda_{C_*}f &&(f\in\mathscr A),\\
				W_{C_*+H(t)}(g_a)&=W_{C_*}(g_a) &&(1\le a\le3).
			\end{aligned}
		\end{equation}
		
		We first determine the possible signs of the coefficients.
		Put $I=\{i:Q_i\ne0\}$. If $I$ were empty, equal positive weights
		would cancel the three coefficients. Let $N_+$ and $N_-$ count the
		positive and negative coefficients, respectively. If both signs
		occurred, the weights $p_i=1/(N_\pm |Q_i|)$ on the respective
		sign classes would give contributions $1$ and $-1$, with arbitrary
		positive weights on the zeros. Thus the failure of
		\eqref{eq:positive-cancellation} implies that $I\ne\varnothing$
		and all $Q_i$ with $i\in I$ have the same sign. Denote their common sign by $\sigma\in\{-1,1\}$. Then
		\[
		\sigma Q_i=|Q_i|>0\qquad(i\in I).
		\]
		For $j\notin I$ we have $Q_j=0$, so the failure of
		\eqref{eq:zero-moment-coefficient} implies $J_j=0$.
		Thus $Q(U_j,W)=-\Tr(J_jJ_W)=0$ for every $W\in\mathscr Q_*$.
		By \eqref{eq:moment-inertia}, $U_j$ is the gradient of a homogeneous
		cubic. In particular, $T^j$ is symmetric in all three indices.
		
		We next vary the sources independently of the scalar moment.
		For each $i\in I$, apply Lemma~\ref{lem:rank-test} to the two
		remaining Hessians with the additional trace equation. By
		\eqref{eq:two-field-rank} the augmented matrix is deficient in
		every direction. This gives a nonzero $D_i\in C_c^\infty(B;\E)$
		with
		\begin{equation}\label{eq:individual-sources}
			\begin{aligned}
				\Div D_i&=0, & q(D_i)&=0,\\
				F_{D_i}T^a&=0\quad(a\ne i), & F_{D_i}T^i&\not\equiv0.
			\end{aligned}
		\end{equation}
		
		The last inequality follows from \eqref{eq:joint-rank} and
		Lemma~\ref{lem:rank-test}. The fields are independent. Indeed,
		applying the contraction with $T^j$ to $\sum_{i\in I}b_iD_i=0$
		gives $b_jF_{D_j}T^j=0$, hence $b_j=0$ for each $j\in I$.
		Also, $q(D_i)=0$ gives $\mathfrak m(D_i)=0$ by \eqref{eq:eta-transverse}.
		
		To vary the moment, choose $\psi\in C_c^\infty(B;\R)$ with
		integral one and set $Z=\mathsf K(\partial)\psi$.
		By \eqref{eq:moment-potential-definition} and
		\eqref{eq:potential-moments},
		\[
		\Div Z=0,\qquad \mathfrak m(Z)=1 .
		\]
		This variation must leave the sources with $Q_a=0$ unchanged.
		For $a\notin I$ the full symmetry of $T^a$ gives
		\begin{equation}\label{eq:potential-gradient}
			(F_ZT^a)_i
			=\bigl(e_{ikm}e_{j\ell n}+e_{i\ell m}e_{jkn}\bigr)
			T^a_{kj\ell}\,\partial_m\partial_n\psi=0 .
		\end{equation}
		The first contraction vanishes by antisymmetry in $j,\ell$,
		the second by antisymmetry in $j,k$.
		
		The correction energies are quadratic to leading order,
		whereas the moment is linear in the contrast. We therefore
		give the two variations different orders in $t$. For
		$s=(s_i)_{i\in I}\in\R^I$ set
		\begin{equation}\label{eq:energy-failure-curve}
			H(t,s)=t\sum_{i\in I}s_iD_i+\sigma t^2 Z .
		\end{equation}
		Then $\Div H(t,s)=0$ and $\mathfrak m(H(t,s))=\sigma t^2$.
		For bounded $s$, the stiffness $C(t,s)=C_*+H(t,s)$ remains
		positive definite for small $|t|$.
		
		The mean of $H(t,s)$ vanishes by Lemma~\ref{lem:moment}, so the
		trace integral is unchanged. For $j\notin I$,
		\eqref{eq:individual-sources} and \eqref{eq:potential-gradient}
		give $F_{H(t,s)}T^j=0$. By \eqref{eq:two-equilibrium}, the source vanishes for each
		such $g_j$ and for every affine boundary displacement. The corresponding
		tractions are unchanged by \eqref{eq:global-source}.
		
		For $i\in I$ write $z_i=z_{u_i}$. By \eqref{eq:work-resolvent},
		\eqref{eq:two-equilibrium} and \eqref{eq:individual-sources},
		for $k\in I$ and $v\in H^1_0(\Omega;\R^3)$ we have
		\[
		a_{C_*}(z_i(D_k),v)=\delta_{ik}\int_\Omega(F_{D_i}T^i)\cdot v\,\dd x .
		\]
		It follows that $z_i(D_k)=0$ when $k\ne i$. For $k=i$, taking
		$v=F_{D_i}T^i$ gives the positive quantity
		$\|F_{D_i}T^i\|_2^2$ on the right. Thus $c_i:=\|z_i(D_i)\|_*^2>0$.
		
		To divide the work equations by $t^2$ at the origin, factor
		$t$ out of the displacement correction. By
		\eqref{eq:displacement-resolvent},
		\[
		\begin{aligned}
			w_{g_i}(H(t,s))&=t\,v_i(t,s),\\
			v_i(t,s)&=(\operatorname{Id}+\mathcal K_{H(t,s)})^{-1}
			\bigl(s_i z_i(D_i)+\sigma t z_i(Z)\bigr).
		\end{aligned}
		\]
		The Neumann series \eqref{eq:neumann-correction} makes $v_i$
		analytic near $(0,s)$ for every fixed $s$, with
		$v_i(0,s)=s_i z_i(D_i)$. Since $\Div H(t,s)=0$, the linear term
		in the work is $\mathfrak m(H(t,s))Q_i=t^2|Q_i|$ by
		\eqref{eq:quadratic-moment}. Thus \eqref{eq:defect} gives the
		exact identity
		\begin{equation}\label{eq:unbalanced-works}
			\begin{aligned}
				W_{C(t,s)}(g_i)-W_{C_*}(g_i)&=t^2\Psi_i(t,s),\\
				\Psi_i(t,s)&=|Q_i|-a_{C(t,s)}(v_i(t,s),v_i(t,s)).
			\end{aligned}
		\end{equation}
		In particular $\Psi_i(0,s)=|Q_i|-c_i s_i^2$. At the positive
		root $s_i^0=\sqrt{|Q_i|/c_i}$ the Jacobian is
		\[
		\partial_{s_k}\Psi_i(0,s^0)=-2c_i s_i^0\delta_{ik}
		\qquad(i,k\in I).
		\]
		It is invertible, so the analytic implicit function theorem gives
		$s(t)$ with $s(0)=s^0$ and $\Psi_i(t,s(t))=0$ for all $i\in I$.
		Substituting $s=s(t)$ into \eqref{eq:energy-failure-curve} and
		using \eqref{eq:unbalanced-works}, we obtain a curve $H(t)=H(t,s(t))$
		satisfying \eqref{eq:energy-failure-data}. It tends to zero in every
		$C^k$ norm and
		\[
		H'(0)=\sum_{i\in I}s_i^0D_i\ne0
		\]
		by independence of the $D_i$. Thus $C_*+H(t)$ is admissible and
		distinct from $C_*$ for all sufficiently small $t\ne0$,
		contradicting recognition.
	\end{proof}
	
	\subsection{Minimality for displacements with affine and quadratic parts}
	\label{subsec:minimality}
	
	Proposition~\ref{prop:rank-recognition} requires three independent
	quadratic parts. To obtain a lower bound of nine, we must also
	account for the affine fields. The trace of $Ex+U$ yields one
	scalar work measurement combining the affine, quadratic and mixed
	terms.
	
	Each of the $m$ reference solutions may have both an affine
	and a quadratic part. We reserve the superscripts in $E^j$ and
	$f^j$ for the fixed orthonormal basis of constant strains and the
	corresponding boundary displacements. Subscripts in $E_j$ and $f_j$
	refer to the arbitrary family. Modulo rigid motions, the reference
	displacement for $f_j$ and its strain $S_j=\eps(u_j)$ are
	\begin{equation}\label{eq:mixed-strains}
		u_j(x)=E_jx+U_j(x),\qquad
		S_j(x)=E_j+L_j(x).
	\end{equation}
	Here $E_j\in V$, $U_j$ is a homogeneous quadratic reference solution, possibly zero, and $L_j=\eps(U_j)\in\mathscr S_1$.
	
	To identify all linear relations among the first variations, fix
	a ball $B\Subset\Omega$. For $b=(b_0,\ldots,b_m)\in\R^{m+1}$ and
	small $H\in C_c^\infty(B;\E)$ put
	\begin{equation}\label{eq:mixed-data}
		\Phi_b(H)=\sum_{j=1}^m b_j\bigl(W_{C_*+H}(f_j)-W_{C_*}(f_j)\bigr)
		-b_0\bigl(\T(C_*+H)-\T(C_*)\bigr).
	\end{equation}
	By \eqref{eq:defect} and the expansion \eqref{eq:energy-expansion},
	the first variation in the direction $X\in C_c^\infty(B;\E)$ is
	\[
	\Phi'_b(0)[X]=
	\int_B\left\langle X,\sum_{j=1}^m b_j S_j(x)\otimes S_j(x)
	-b_0I_V\right\rangle_{\mathrm{HS}}\,\dd x .
	\]
	Let $\mathcal R$ be the space of vectors $d\in\R^{m+1}$ for
	which $\Phi'_d(0)=0$ on $C_c^\infty(B;\E)$. Since the density
	is polynomial, it vanishes everywhere if it vanishes on $B$.
	Thus $d\in\mathcal R$ if and only if
	\begin{equation}\label{eq:diagonal-relation}
		\sum_{j=1}^m d_j S_j(x)\otimes S_j(x)=d_0 I_V
		\qquad(x\in\R^3).
	\end{equation}
	Let $\mathcal R_0\subset\mathcal R$ consist of the relations satisfying
	\begin{equation}\label{eq:two-point-relation}
		\sum_{j=1}^m d_j S_j(x)\otimes S_j(y)=d_0 I_V
		\qquad(x,y\in\R^3).
	\end{equation}
	The distinction is that in \eqref{eq:two-point-relation} the
	two strains are evaluated at independently chosen points. If
	$d_0=1$, fixing $y$ gives, for every $E\in V$,
	\[
	E=\sum_{j=1}^m d_j(S_j(y):E)S_j(x)\qquad(x\in\R^3).
	\]
	Thus every constant strain belongs to the span of the reference strains
	$S_1,\ldots,S_m$. Proposition~\ref{prop:two-point} below proves that
	recognition forces such a relation when $m\le10$.
	
	To pass from the diagonal identity to the two-point identity,
	we separate the terms of degrees two, one and zero in $x$.
	Lemma~\ref{lem:linear-products} shows that the diagonal values
	determine the quadratic terms. The terms of degree one couple
	the constant and linear parts of the strains.
	
	Choose orthonormal coordinates on $V$ and a basis of $\mathscr S_1$.
	Let $\mathbf E\in\R^{6\times m}$ and $\mathbf L\in\R^{15\times m}$
	have columns given by the coordinates of $E_j$ and $L_j$.
	For $b=(b_0,\ldots,b_m)$ set
	\begin{equation}\label{eq:strain-matrix}
		\mathsf{P}=\begin{pmatrix}\mathbf E\\ \mathbf L\end{pmatrix},
		\qquad D_b=\operatorname{diag}(b_1,\ldots,b_m).
	\end{equation}
	For $d\in\mathcal R$, expand \eqref{eq:diagonal-relation} at $tx$
	in powers of $t$. The coefficients of $1,t,t^2$ give, respectively,
	\[
	\begin{aligned}
		\mathbf E D_d\mathbf E^{\mathsf T}&=d_0I_6,\\
		\sum_j d_j\bigl(E_j\otimes L_j(x)+L_j(x)\otimes E_j\bigr)&=0,\\
		\sum_j d_j L_j(x)\otimes L_j(x)&=0 .
	\end{aligned}
	\]
	Lemma~\ref{lem:linear-products} gives
	$\mathbf L D_d\mathbf L^{\mathsf T}=0$ from the last line.
	Define $\mathcal L_d\colon V\to\mathscr S_1$ by
	\[
	\mathcal L_d(E)=\mathbf L D_d\mathbf E^{\mathsf T}E
	=\sum_j d_j(E_j:E)L_j.
	\]
	The identities for the constant and quadratic terms give the block representation
	\begin{equation}\label{eq:relation-matrix}
		\mathsf{P} D_d\mathsf{P}^{\mathsf T}
		=\begin{pmatrix}
			d_0 I_6 & \mathcal L_d^{\mathsf T}\\
			\mathcal L_d & 0
		\end{pmatrix}.
	\end{equation}
	Pairing the identity for the linear term with $E\otimes E$ gives
	\[
	\mathcal L_d(E)(x):E=0\qquad(E\in V,\ x\in\R^3).
	\]
	The two-point identity \eqref{eq:two-point-relation} for
	$d\in\mathcal R$ is equivalent to $\mathcal L_d=0$. Indeed,
	setting $y=0$ and applying both sides to $E$ gives
	\[
	d_0 E=\sum_jd_j(E_j:E)(E_j+L_j(x))
	=d_0 E+\mathcal L_d(E)(x).
	\]
	Conversely, if $\mathcal L_d=0$, evaluating the two strain
	arguments in \eqref{eq:relation-matrix} at $x$ and $y$ gives
	\eqref{eq:two-point-relation}. For $d\in\mathcal R_0$ with $d_0=0$,
	all four blocks vanish. Such a relation persists for the exact
	data. Indeed, let $\mathsf B$ represent the difference of the
	boundary forms in the chosen coordinates on $V\oplus\mathscr S_1$,
	via the trace of $Ex+U_L$. Evaluating this form on the columns
	of $\mathsf{P}$ gives
	\[
	\Phi_d(H)=\sum_j d_j\Delta W(f_j)
	=\Tr\bigl(\mathsf B \mathsf{P} D_d\mathsf{P}^{\mathsf T}\bigr)=0 .
	\]
	
	The remaining task is to detect a nonzero mixed block by the
	second variation of the work. The following lemma gives the
	algebraic test we need. The bound on the rank of $\mathcal L$
	will follow from the restriction $m\le10$ in
	Proposition~\ref{prop:two-point}.
	
	\begin{lemma}\label{lem:mixed-test}
		Let $\mathcal L\colon V\to\mathscr S_1$ be a nonzero linear map
		of rank at most four. There exist
		$n\in S^2$ and $A,E\in V$ with $An=0$ such that
		\begin{equation}\label{eq:mixed-test}
			(En)\cdot\Gamma(n)^{-1}A\nabla\bigl(A:\mathcal L(E)\bigr)\ne0 .
		\end{equation}
	\end{lemma}
	
	\begin{proof}
		Suppose that every test in \eqref{eq:mixed-test} vanishes.
		For any $L\in\mathscr S_1$, the contraction in
		\eqref{eq:quadratic-equilibrium} satisfies
		\[
		(F_{A\otimes A}T_L)_i
		=A_{ij}A_{k\ell}\partial_j\partial_\ell(U_L)_k
		=A_{ij}\partial_j(A:L).
		\]
		For fixed $n$, the matrices $A\in V$ with $An=0$ are the
		symmetric strains on $n^\perp$. Their tensor squares span
		$\E_n$ by polarization. Since $F_GT_L$ is linear in $G$,
		the vanishing tests give
		\begin{equation}\label{eq:skew-test}
			(En)\cdot B_{n,G}E=0,\qquad
			B_{n,G}E=\Gamma(n)^{-1}F_GT_{\mathcal L(E)}
			\quad(G\in\E_n).
		\end{equation}
		Polarization of \eqref{eq:skew-test} gives
		\[
		(En)\cdot B_{n,G}F+(Fn)\cdot B_{n,G}E=0
		\qquad(E,F\in V).
		\]
		The map $E\mapsto En$ is onto $\R^3$. Indeed, for any $v\in\R^3$
		the symmetric matrix $E=v\otimes n+n\otimes v-(v\cdot n)n\otimes n$
		satisfies $En=v$. If $Fn=0$, the polarized identity therefore gives
		$B_{n,G}F=0$. Hence $B_{n,G}E$ depends only on $En$, and the
		polarized identity makes the induced map skew-symmetric,
		\begin{equation}\label{eq:skew-factor}
			B_{n,G}E=K_{n,G}En,\qquad K_{n,G}^{\mathsf T}=-K_{n,G}.
		\end{equation}
		
		Since $\dim V=6$ and $\operatorname{rank}\mathcal L\le4$,
		we can choose two linearly independent elements
		$F_1,F_2\in\ker\mathcal L$.
		The vectors $F_1n,F_2n$
		are independent on a dense open subset of $S^2$. Otherwise the
		two-by-two minors of the matrix with these columns would vanish
		on an open patch and hence, by homogeneity, identically. Wherever
		$x\cdot F_2x\ne0$, this would give
		\[
		\nabla\frac{x\cdot F_1x}{x\cdot F_2x}
		=2\frac{(x\cdot F_2x)F_1x-(x\cdot F_1x)F_2x}{(x\cdot F_2x)^2}
		=0 .
		\]
		Constancy on a ball would make the two quadratic forms
		proportional everywhere, contrary to the independence of
		$F_1,F_2$. Thus for a dense open set of directions $n$, the
		kernel of $K_{n,G}$ contains the independent vectors $F_1n,F_2n$.
		A real skew-symmetric $3\times3$ matrix has rank zero or two,
		so $K_{n,G}=0$ for every $G\in\E_n$ in these directions.
		For any remaining $n$ and $G\in\E_n$, choose $n_j\to n$ in
		the dense set and put $G_j=\Pi_{n_j}^{\otimes4}G$. Then
		$G_j\to G$ and $B_{n,G}=\lim_j B_{n_j,G_j}=0$.
		
		We recover the strain from these vanishing contractions. Fix
		$E\in V$ and put $L=\mathcal L(E)$. For independent $v,w\in\R^3$
		choose $n$ normal to their span and take
		$G=(v\otimes v)\odot_V(w\otimes w)\in\E_n$. Since $L$ is linear,
		$(v\cdot\nabla)L=L(v)$. Thus
		\[
		\begin{aligned}
			0=2F_GT_L
			&=v\,(v\cdot\nabla)(w\cdot Lw)
			+w\,(w\cdot\nabla)(v\cdot Lv)\\
			&=v\bigl(w\cdot L(v)w\bigr)+w\bigl(v\cdot L(w)v\bigr).
		\end{aligned}
		\]
		Independence gives $w\cdot L(v)w=0$, and continuity extends
		this to all $v,w$. By symmetry $L(v)=0$ for every $v$. Since
		$E$ was arbitrary, $\mathcal L=0$, a contradiction.
	\end{proof}
	
	\begin{proposition}\label{prop:two-point}
		If a family of $m\le10$ boundary displacements of degree at
		most two recognizes $C_*$ with $\T$, then
		\eqref{eq:two-point-relation} holds for some $d$ with $d_0=1$.
	\end{proposition}
	
	\begin{proof}
		We argue by contraposition. By homogeneity of
		\eqref{eq:two-point-relation}, it suffices to consider the case
		$d_0=0$ for every $d\in\mathcal R_0$. As shown above,
		$\Phi_d(H)=0$ identically for these $d$. We construct a curve
		through the origin on which all the remaining measurements agree with their reference values.
		The construction applies in any prescribed ball
		$B\Subset\Omega$.
		
		We may assume that for some $\nu\in S^2$ the map
		\begin{equation}\label{eq:list-injectivity}
			\E_\nu\longrightarrow(\nu^\perp)^m,\qquad
			G\longmapsto(F_GT_{L_j})_{j=1}^m
		\end{equation}
		is injective. Otherwise Lemma~\ref{lem:rank-test} gives a nonzero
		divergence-free $D\in C_c^\infty(B;\E)$ of zero mean with
		$F_DT_{L_j}=0$ for every $j$. The line $tD$ preserves all the
		data by \eqref{eq:two-equilibrium} and \eqref{eq:global-source}.
		
		Choose representatives of bases of $\R^{m+1}/\mathcal R$ and
		$\mathcal R/\mathcal R_0$. The leading terms are the independent
		first variations for the first group and the quadratic terms
		for the second. We seek a common zero $D$ of these leading terms
		at which their derivatives are linearly independent.
		
		\smallskip
		\noindent\emph{Step~1.}
		We compute the quadratic term and its derivative. For
		$Y\in C_c^\infty(B;\E)$ define
		\[
		Z_Y\colon V\oplus\mathscr S_1\longrightarrow H^1_0(\Omega;\R^3),
		\qquad Z_Y(E,L)=z_{Ex+U_L}(Y).
		\]
		We take the adjoint in the chosen Euclidean coordinates on the
		domain and the energy inner product $a_{C_*}$ on the target.
		The $j$th column of $Z_Y \mathsf{P}$ is $z_{u_j}(Y)$. By
		\eqref{eq:displacement-resolvent}, the correction energy at
		contrast $tY$ is
		\[
		a_{C_*+tY}(w_{f_j},w_{f_j})
		=t^2 a_{C_*}\bigl(z_{u_j}(Y),
		(\operatorname{Id}+t\mathcal K_Y)^{-1}z_{u_j}(Y)\bigr).
		\]
		Substituting this identity into \eqref{eq:defect}, summing as in
		\eqref{eq:mixed-data} and using cyclicity of the trace in the
		finite-dimensional product, we obtain
		\begin{equation}\label{eq:weighted-work-resolvent}
			\begin{aligned}
				\Phi_b(tY)
				&=t\Phi'_b(0)[Y]\\
				&\quad-t^2\Tr\!\left(\mathsf{P}D_b\mathsf{P}^{\mathsf T}
				Z_Y^*(\operatorname{Id}+t\mathcal K_Y)^{-1}Z_Y\right).
			\end{aligned}
		\end{equation}
		Denote the coefficient of $t^2$ by
		\[
		B_b(Y)=-\Tr\!\left(\mathsf{P}D_b\mathsf{P}^{\mathsf T}Z_Y^*Z_Y\right)
		=-\sum_{j=1}^m b_j\|z_{u_j}(Y)\|_*^2 .
		\]
		
		Take $d\in\mathcal R$ and a divergence-free
		$D\in C_c^\infty(B;\E)$. Then $z_{Ex}(D)=0$ for all $E\in V$,
		so only the lower right block of $Z_D^*Z_D$ can be nonzero.
		The corresponding block of \eqref{eq:relation-matrix} is zero.
		In particular $B_d(D)=0$. For arbitrary $X\in C_c^\infty(B;\E)$,
		linearity of $Y\mapsto Z_Y$ gives
		\[
		B'_d(D)[X]=-2\sum_{j=1}^m d_j
		a_{C_*}\bigl(z_{u_j}(X),z_{U_j}(D)\bigr).
		\]
		To isolate the affine part of $u_j$, apply the bilinear form
		\[
		(L,L')\longmapsto a_{C_*}(z_{U_L}(X),z_{U_{L'}}(D))
		\]
		to the tensor identity $\sum_jd_j L_j\otimes L_j=0$ from
		\eqref{eq:relation-matrix}. This gives
		\[
		\sum_{j=1}^m d_j a_{C_*}(z_{U_j}(X),z_{U_j}(D))=0 .
		\]
		Thus by \eqref{eq:work-resolvent},
		\[
		\begin{aligned}
			B'_d(D)[X]
			&=-2\sum_{j=1}^m d_j a_{C_*}\bigl(z_{E_jx}(X),z_{U_j}(D)\bigr)\\
			&=2\int_B\left\langle X,\sum_{j=1}^m d_j E_j\odot_V
			\eps\bigl(z_{U_j}(D)\bigr)\right\rangle_{\mathrm{HS}}\,\dd x .
		\end{aligned}
		\]
		For $X=\eta E\otimes E$ with $\eta\in C_c^\infty(B)$ and $E\in V$,
		we have $XE_j=\eta(E_j:E)E$. The definition of $\mathcal L_d$ then gives
		\begin{equation}\label{eq:mixed-derivative}
			B'_d(D)[\eta E\otimes E]
			=2\int_B\eta E:\eps\bigl(z_{U_{\mathcal L_d(E)}}(D)\bigr)\,\dd x .
		\end{equation}
		Here only $D$ is required to be divergence-free. The directions
		$\eta E\otimes E$ span $C_c^\infty(B;\E)$ by polarization.
		
		In Steps~3 and~4 we construct a single divergence-free field $D$
		such that, for every $d\in\mathcal R$, the condition $B'_d(D)=0$
		implies the identities \eqref{eq:all-mixed-tests}.
		
		\smallskip
		\noindent\emph{Step~2.}
		We show that, for $d\in\mathcal R$, the identities
		\begin{equation}\label{eq:all-mixed-tests}
			(En)\cdot\Gamma(n)^{-1}F_GT_{\mathcal L_d(E)}=0
			\quad(n\in S^2,\ G\in\E_n,\ E\in V)
		\end{equation}
		imply $d\in\mathcal R_0$. To apply Lemma~\ref{lem:mixed-test}
		we first bound the rank of $\mathcal L_d$.
		
		By \eqref{eq:skew-test}--\eqref{eq:skew-factor} with
		$\mathcal L=\mathcal L_d$ and $n=\nu$,
		\[
		\Gamma(\nu)^{-1}F_GT_{\mathcal L_d(E)}=K_{\nu,G}E\nu,
		\qquad K_{\nu,G}^{\mathsf T}=-K_{\nu,G}.
		\]
		Since $E\mapsto E\nu$ is onto, $K_{\nu,G}$ depends linearly
		on $G$. This is a linear map from the six-dimensional space
		$\E_\nu$ to the three-dimensional space of skew-symmetric
		matrices. Some nonzero $G\in\E_\nu$ therefore satisfies
		$K_{\nu,G}=0$. For this $G$ we have
		\[
		F_GT_L=0\qquad(L\in\operatorname{ran}\mathcal L_d).
		\]
		Since $\mathcal L_d=\mathbf L D_d\mathbf E^{\mathsf T}$,
		$\operatorname{ran}\mathcal L_d\subset\operatorname{ran}\mathbf L$.
		Equality would give $F_GT_{L_j}=0$ for all $j$, contrary to
		\eqref{eq:list-injectivity}. Thus, writing
		$\rho=\operatorname{rank}\mathbf L$, we have
		$\operatorname{rank}\mathcal L_d\le\rho-1$.
		
		The other bound follows from
		$\mathbf L D_d\mathbf L^{\mathsf T}=0$, since
		$\operatorname{ran}(D_d\mathbf L^{\mathsf T})\subset\ker\mathbf L$.
		Consequently
		\[
		\begin{aligned}
			\operatorname{rank}\mathcal L_d
			&=\operatorname{rank}(\mathbf E D_d\mathbf L^{\mathsf T})
			\le m-\rho,\\
			2\operatorname{rank}\mathcal L_d
			&\le(\rho-1)+(m-\rho)=m-1\le9.
		\end{aligned}
		\]
		Since $m\le10$ and the rank is an integer,
		$\operatorname{rank}\mathcal L_d\le4$.
		If $\mathcal L_d\ne0$, Lemma~\ref{lem:mixed-test}
		contradicts \eqref{eq:all-mixed-tests} with $G=A\otimes A$.
		Thus $\mathcal L_d=0$, proving the claim.
		
		\smallskip
		\noindent\emph{Step~3.}
		We choose $D$ so that the densities of the functionals $B'_d(D)$
		are supported strictly inside $B$. This will separate them
		from the polynomial densities of the first variations.
		
		First let $D_0\in C_c^\infty(B;\E)$ be any divergence-free
		field and set $D=p_*(\partial)D_0$, where $p_*=\det\Gamma$.
		Then $\Div D=0$. With $\operatorname{adj}$ denoting the
		classical adjugate, we have
		\begin{equation}\label{eq:local-variation}
			z_{U_L}(D)=-\operatorname{adj}\bigl(\Gamma(\partial)\bigr)F_{D_0}T_L .
		\end{equation}
		Indeed, by \eqref{eq:work-resolvent} and
		\eqref{eq:two-equilibrium}, $z_{U_L}(D)$ solves the zero
		Dirichlet problem for $L_*z=-F_DT_L$. The right side of
		\eqref{eq:local-variation} is supported in $\supp D_0$, and
		applying $L_*=\Gamma(\partial)$ to it gives
		\[
		-\Gamma(\partial)\operatorname{adj}\bigl(\Gamma(\partial)\bigr)
		F_{D_0}T_L
		=-p_*(\partial)F_{D_0}T_L=-F_DT_L .
		\]
		Uniqueness proves \eqref{eq:local-variation}.
		
		To derive \eqref{eq:all-mixed-tests} from a single field, we
		multiply six transverse quartics by successive powers of
		$\xi\cdot\nu$. The resulting summands have degrees $4,\ldots,9$.
		Choose a basis $G_0,\ldots,G_5$ of $\E_\nu$ and a nonzero real
		$\phi\in C_c^\infty(B)$. With the quartics defined in
		\eqref{eq:quartic}, set
		\[
		\begin{aligned}
			S(\xi)&=\sum_{k=0}^5(\xi\cdot\nu)^k S_{G_k,\nu}(\xi),\\
			D_0&=S(\partial)\phi,\\
			D&=p_*(\partial)D_0 .
		\end{aligned}
		\]
		Each $S_{G_k,\nu}$ is transverse and homogeneous of degree four.
		Thus $D_0$ is divergence-free. At $\xi=t\nu$ we have
		$S(t\nu)=\sum_{k=0}^5 t^{4+k}G_k$, so $p_*S$ is a nonzero
		polynomial. Fourier transformation gives $D\ne0$, since
		$\widehat\phi$ is nonzero on some open set. All terms of
		$p_*S$ have degree at least ten. Integration by parts gives
		\[
		\begin{aligned}
			\int_B x^\alpha D(x)\,\dd x&=0 &&(|\alpha|\le2),\\
			\Phi'_b(0)[D]&=0 &&(b\in\R^{m+1}),
		\end{aligned}
		\]
		where the second equality uses the degree bound on the strain
		products. By \eqref{eq:local-variation}, all $z_{U_L}(D)$ are
		supported in $\supp\phi\Subset B$. The same holds for the
		densities of $B'_d(D)$ in Step~1.
		
		\smallskip
		\noindent\emph{Step~4.}
		We separate the homogeneous terms to identify the kernel of
		the derivative. Let $d\in\mathcal R$ satisfy $B'_d(D)=0$ as a functional on
		$C_c^\infty(B;\E)$. For each $E\in V$, varying $\eta$ in
		\eqref{eq:mixed-derivative} gives
		\[
		E:\eps\bigl(z_{U_{\mathcal L_d(E)}}(D)\bigr)=0
		\quad\text{in }B .
		\]
		The left side vanishes on all of $\R^3$ by the support property.
		Since $E:\eps(z)=(E\nabla)\cdot z$, \eqref{eq:local-variation}
		turns this identity into $P_E(\partial)\phi=0$ for the polynomial
		\[
		P_E(\xi)=(E\xi)\cdot\operatorname{adj}(\Gamma(\xi))
		F_{S(\xi)}T_{\mathcal L_d(E)} .
		\]
		In Fourier variables $P_E(\mathrm i\xi)\widehat\phi(\xi)=0$.
		The second factor is nonzero on an open set, so $P_E$ vanishes
		identically. The factors $E\xi$, $\operatorname{adj}(\Gamma(\xi))$
		and $S_{G_k,\nu}(\xi)$ have degrees $1,4,4$. For $n\in S^2$,
		the identity $P_E(tn)=0$ therefore reads
		\[
		\sum_{k=0}^5 t^{9+k}(n\cdot\nu)^k
		(En)\cdot\operatorname{adj}(\Gamma(n))
		F_{S_{G_k,\nu}(n)}T_{\mathcal L_d(E)}=0
		\qquad(t\in\R).
		\]
		Each coefficient vanishes separately. When $n\cdot\nu\ne0$,
		division by $(n\cdot\nu)^k p_*(n)$ gives
		\[
		(En)\cdot\Gamma(n)^{-1}F_{S_{G_k,\nu}(n)}T_{\mathcal L_d(E)}=0
		\qquad(0\le k\le5).
		\]
		For $v\in\nu^\perp$ the projection of $L_{n,\nu}v$ onto
		$\nu^\perp$ equals $(n\cdot\nu)v$. Thus $L_{n,\nu}$ maps
		$\nu^\perp$ isomorphically onto $n^\perp$, and the six tensors
		$S_{G_k,\nu}(n)$ form a basis of $\E_n$. This proves
		\eqref{eq:all-mixed-tests} for every $G\in\E_n$ when
		$n\cdot\nu\ne0$. For any remaining direction $n$, approximate
		$n$ by such directions $n_j$ and $G$ by $\Pi_{n_j}^{\otimes4}G$.
		Continuity gives \eqref{eq:all-mixed-tests} also at $n$.
		Step~2 yields $d\in\mathcal R_0$. Conversely, if $d\in\mathcal R_0$,
		then $\mathcal L_d=0$ and \eqref{eq:mixed-derivative} gives
		$B'_d(D)=0$. We have proved
		\begin{equation}\label{eq:kernel-mixed-variation}
			\{d\in\mathcal R:B'_d(D)=0\}=\mathcal R_0 .
		\end{equation}
		
		\smallskip
		\noindent\emph{Step~5.}
		We now solve the exact equations. Let $b$ and $d$ run through
		the representatives chosen above
		for $\R^{m+1}/\mathcal R$ and $\mathcal R/\mathcal R_0$,
		respectively. By the definition of $\mathcal R$, the functionals $\Phi'_b(0)$ are independent.
		By \eqref{eq:kernel-mixed-variation}, the $B'_d(D)$ are also
		independent. In a relation involving both families, the polynomial
		part of the density must vanish on $B\setminus\supp\phi$ and
		hence everywhere. The two families together are therefore
		independent.
		
		Let $N$ be the total number of representatives. The map
		\[
		\mathcal J\colon C_c^\infty(B;\E)\longrightarrow\R^N,\qquad
		X\longmapsto
		\bigl((\Phi'_b(0)[X])_b,(B'_d(D)[X])_d\bigr)
		\]
		is onto, since a proper range would have a nonzero annihilator.
		Choosing preimages of the coordinate vectors gives a linear
		right inverse $R$ with $\mathcal J R=I_N$.
		
		For $s\in\R^N$ put $Y(s)=D+Rs$. For $t\ne0$ define
		\[
		\mathcal F(t,s)=
		\left(\left(\frac{\Phi_b(tY(s))}{t}\right)_b,
		\left(\frac{\Phi_d(tY(s))}{t^2}\right)_d\right).
		\]
		For $d\in\mathcal R$ the linear term in
		\eqref{eq:weighted-work-resolvent} vanishes for every $Y(s)$.
		The Neumann series for the inverse in that identity thus gives
		an analytic extension near $(0,0)$ with
		\[
		\mathcal F(0,s)=
		\bigl((\Phi'_b(0)[Y(s)])_b,(B_d(Y(s)))_d\bigr).
		\]
		By the moment conditions in Step~3 and the cancellation
		$B_d(D)=0$ in Step~1,
		\[
		\mathcal F(0,0)=0,\qquad
		\partial_s\mathcal F(0,0)=\mathcal J R=I_N .
		\]
		The analytic implicit function theorem gives $s(t)$ with
		$s(0)=0$ and $\mathcal F(t,s(t))=0$. The chosen representatives
		and $\mathcal R_0$ span $\R^{m+1}$. Since $\Phi_d$ vanishes
		identically for $d\in\mathcal R_0$, linearity in the coefficients
		now gives
		\[
		H(t)=t\bigl(D+Rs(t)\bigr),\qquad
		\Phi_b(H(t))=0\quad\text{for every }b\in\R^{m+1}.
		\]
		Thus all the measurements are preserved. We have $H'(0)=D\ne0$,
		and the curve lies in the span of finitely many smooth fields
		compactly supported in $B$. Hence $H(t)\to0$ in every $C^k$ norm,
		and $C_*+H(t)$ is admissible and distinct from $C_*$ for all
		sufficiently small $t\ne0$.
	\end{proof}
	
	We can now count the independent strains. Let
	$\rho=\operatorname{rank}\mathbf L$. This is also the
	dimension of the span of the quadratic parts, since
	$U\mapsto\eps(U)$ is injective on homogeneous quadratics.
	Proposition~\ref{prop:rank-recognition} gives $\rho\ge3$ for
	every family that recognizes $C_*$ with $\T$.
	
	For $d_0=1$, the block representation \eqref{eq:relation-matrix}
	shows that \eqref{eq:two-point-relation} is equivalent to
	\begin{equation}\label{eq:affine-range}
		\mathsf{P} D_d \mathsf{P}^{\mathsf T}=\begin{pmatrix}I_6&0\\0&0\end{pmatrix}.
	\end{equation}
	Suppose \eqref{eq:affine-range} holds. Then
	$V\oplus\{0\}\subset\operatorname{ran}\mathsf{P}$.
	The projection of $\operatorname{ran}\mathsf{P}$ onto the second factor
	has kernel $V\oplus\{0\}$ and range $\operatorname{span}\{L_1,\ldots,L_m\}$.
	If $\rho\ge3$, the rank--nullity theorem therefore gives
	\begin{equation}\label{eq:work-count}
		m\ge\operatorname{rank}\mathsf{P}=6+\rho\ge9 .
	\end{equation}
	
	\subsection{Classification of minimal families}
	\label{subsec:classification}
	
	The two-point identity places every constant strain in the span
	of the reference strains $S_1,\ldots,S_m$. We now identify the
	affine displacements in any family satisfying \eqref{eq:affine-range}
	and $m=\operatorname{rank}\mathsf{P}$. The same argument applies
	to ten boundary displacements in Section~\ref{sec:full-form}.
	
	Full column rank makes $\mathsf{P}^{\mathsf T}$ onto $\R^m$.
	Consequently
	\begin{equation}\label{eq:affine-columns}
		\operatorname{ran}(\mathsf{P}D_d)
		=\operatorname{ran}(\mathsf{P}D_d\mathsf{P}^{\mathsf T})
		=V\oplus\{0\}.
	\end{equation}
	The nonzero columns of $\mathsf{P}D_d$ are the vectors
	$d_j(E_j,L_j)$ with $d_j\ne0$. They are independent, since the
	columns of $\mathsf{P}$ are independent. By \eqref{eq:affine-columns}
	there are exactly six such columns, each with $L_j=0$. After
	reordering, these are the first six. Since they span
	$V\oplus\{0\}$, independence of the columns of $\mathsf P$
	gives $L_j\ne0$ for every $j>6$.
	
	In orthonormal coordinates on $V$ let $A$ be the invertible
	matrix with columns $E_1,\ldots,E_6$. The upper left block
	of \eqref{eq:affine-range} gives
	\begin{equation}\label{eq:affine-normalization}
		\begin{aligned}
			A\operatorname{diag}(d_1,\ldots,d_6)A^{\mathsf T}&=I_6,\\
			\operatorname{diag}(d_1,\ldots,d_6)&=(A^{\mathsf T}A)^{-1}.
		\end{aligned}
	\end{equation}
	Thus $d_j>0$ for $1\le j\le6$, and the six strains
	$\sqrt{d_j}E_j$ form an orthonormal basis of $V$. This argument
	uses only rescaling and permutation of the prescribed displacements.
	Determining the work for their linear combinations would in
	general require additional measurements.
	
	\begin{proof}[Proof of Theorem~\ref{thm:classify}]
		Suppose first that a family of nine boundary displacements recognizes $C_*$ with $\T$.
		Proposition~\ref{prop:rank-recognition} gives $\rho\ge3$, and
		Proposition~\ref{prop:two-point} gives \eqref{eq:affine-range}.
		By \eqref{eq:work-count},
		\[
		9\ge\operatorname{rank}\mathsf{P}=6+\rho\ge9 .
		\]
		Hence $\rho=3$ and $\mathsf{P}$ has full column rank.
		Equations~\eqref{eq:affine-columns} and
		\eqref{eq:affine-normalization} give the six normalized affine boundary displacements. The three remaining quadratic parts are independent
		because they span a space of dimension three. Rescaling preserves
		recognition by $W_C(\alpha f)=\alpha^2W_C(f)$ for $\alpha\ne0$,
		and adding a rigid motion leaves each work measurement unchanged.
		
		To see why the affine parts of the last three displacements are
		arbitrary, suppose the six work measurements for affine displacements and $\T$ have their
		reference values. By \eqref{eq:affine-rigidity},
		$\Delta\Lambda h=0$ for all $h\in\mathscr A$. Thus for
		$g\in\mathscr Q_*$,
		\[
		\begin{aligned}
			\Delta W(h+g)
			&=\Delta W(g)+\Delta W(h)
			+2\langle\Delta\Lambda h,g\rangle_{\partial\Omega}\\
			&=\Delta W(g).
		\end{aligned}
		\]
		It follows that exact recognition depends only on the three
		quadratic parts once the six affine boundary displacements have been normalized.
		Propositions~\ref{prop:rank-recognition} and
		\ref{prop:energy-necessity} prove the necessity of the rank
		condition \eqref{eq:joint-rank} and the energy condition of
		Section~\ref{subsec:choice-loads}, respectively.
		
		Conversely, under these two conditions
		Proposition~\ref{prop:rank-recognition} gives recognition for
		every choice of the affine parts. Proposition~\ref{prop:joint-triple}
		provides the stated rational choice of the quadratic fields.
	\end{proof}
	
	\begin{proof}[Proof of Theorem~\ref{thm:minimal}]
		Proposition~\ref{prop:joint-triple} gives nine displacements
		for which the equalities in \eqref{eq:main-recognition} determine
		$C_*$ uniquely.
		For any family of $m\le10$ boundary displacements that recognizes
		$C_*$ with $\T$,
		Propositions~\ref{prop:rank-recognition} and \ref{prop:two-point}
		give $\rho\ge3$ and \eqref{eq:affine-range}, respectively.
		Equation~\eqref{eq:work-count} therefore gives $m\ge9$, which
		is automatic for $m>10$. Theorem~\ref{thm:classify} describes
		the case of equality.
	\end{proof}
	
	\phantomsection\label{step:local-loss}
	The sharpness argument for Theorem~\ref{thm:stability} requires
	contrasts supported in an arbitrary interior ball. Suppose that
	a family $\boldsymbol f$ of at most nine boundary displacements
	fails to recognize $C_*$ with $\T$. For every ball $B\Subset\Omega$,
	the preceding proofs give a real analytic curve $H(t)$ of smooth
	contrasts supported in a common compact subset of $B$. For the
	data map in \eqref{eq:intro-observations}, this curve satisfies
	\begin{equation}\label{eq:analytic-curve}
		\begin{aligned}
			H(0)&=0,\qquad H'(0)\ne0,\\
			\mathfrak F_{\boldsymbol f}(C_*+H(t))
			&=\mathfrak F_{\boldsymbol f}(C_*).
		\end{aligned}
	\end{equation}
	If $\rho\le2$, the line constructed in the proof of
	Proposition~\ref{prop:rank-recognition} satisfies \eqref{eq:analytic-curve}.
	If $\rho\ge3$ and the system \eqref{eq:affine-range} is inconsistent,
	the proof of Proposition~\ref{prop:two-point} provides the required
	curve.
	
	In the remaining case \eqref{eq:work-count} forces $m=9$ and
	$\rho=3$. Full column rank and \eqref{eq:affine-range} now yield
	\eqref{eq:affine-columns} and \eqref{eq:affine-normalization},
	and hence the form \eqref{eq:minimal-family}.
	If \eqref{eq:joint-rank} fails, the proof of
	Proposition~\ref{prop:rank-recognition} gives a line. Otherwise,
	both \eqref{eq:positive-cancellation} and \eqref{eq:zero-moment-coefficient}
	must fail, and the construction in Proposition~\ref{prop:energy-necessity}
	gives the curve.
	In all cases $H(t)\to0$ in every $C^k$ norm.
	
	\section{Construction of optimal measurement families}\label{sec:polynomial-stability}
	
	Under the energy condition, injectivity of the transverse map in
	one direction suffices for exact recognition. Stability also
	requires estimates near directions where the map loses rank.
	For the ordered family in Theorem~\ref{thm:stability}, the first
	nine work measurements control $H$ in $H^{-2}$ and all ten control
	it in $H^{-1}$, with the trace integral included in both cases.
	Adding the fourth quadratic field improves the Sobolev order by one
	while preserving the H\"older exponent $1/4$.
	
	\subsection{The sources and the transverse determinant}
	\label{subsec:transverse-determinant}
	
	We retain the six affine boundary displacements $f^1,\ldots,f^6$
	from \eqref{eq:minimal-family}. For the remaining displacements,
	write
	\[
	\begin{aligned}
		u_a(x)&{}=A_ax+U_a(x), & g_a&{}=u_a|_{\partial\Omega},\\
		T^a&{}=\nabla^2U_a, & Q_a&{}=Q(U_a).
	\end{aligned}
	\]
	Here $A_a\in V$ and $U_a$ is a homogeneous quadratic reference solution.
	For $\ell=3,4$, we denote by $d_{6+\ell}$ the discrepancy
	\eqref{eq:common-errors} for the first $6+\ell$ displacements.
	We assume \eqref{eq:uniform-class-bounds} and \eqref{eq:fixed-support}.
	
	Suppose that the first nine boundary displacements form a minimal
	family. By Theorem~\ref{thm:classify} the corresponding triple satisfies the
	energy condition. For $d_9\le1$, Corollary~\ref{cor:three-sources}
	gives
	\begin{equation}\label{eq:stability-sources}
		\|\Div H\|_{H^{-1}}\lesssim d_9^{1/2},\qquad
		\|F_HT^a\|_{H^{-1}}\lesssim d_9^{\gamma_a}\quad(1\le a\le3).
	\end{equation}
	Here $\gamma_a$ is defined by \eqref{eq:energy-exponents}.
	
	For the fourth field we take $A_4=0$ and $Q_4=0$.
	The estimate \eqref{eq:energy-moment-error} with $\ell=4$
	then gives $a_C(w_{g_4},w_{g_4})\lesssim d_{10}^{1/2}$ when
	$d_{10}\le1$. Since $d_9\le d_{10}$, the estimate \eqref{eq:single-load-source} for $g_4$ yields
	\begin{equation}\label{eq:fourth-source}
		\|F_HT^4\|_{H^{-1}}
		\lesssim a_C(w_{g_4},w_{g_4})^{1/2}+\|\Div H\|_{H^{-1}}
		\lesssim d_{10}^{1/4}.
	\end{equation}
	If the first three fields satisfy \eqref{eq:positive-cancellation},
	\eqref{eq:stability-sources} and \eqref{eq:fourth-source} thus
	give the exponent $1/4$ for every contraction in both families.
	
	For inexact data, the divergence controls the component of
	$\widehat H(\xi)$ orthogonal to $\E_\omega$, where
	$\omega=\xi/|\xi|$ for $\xi\ne0$. For $\omega\in S^2$ write
	\[
	B_\omega G=(\omega_jG_{ijk\ell})_{ik\ell},\qquad
	G_\perp=\Pi_\omega^{\otimes4}G,\qquad
	\Pi_\omega=I_3-\omega\otimes\omega .
	\]
	The telescoping identity
	\[
	I_3^{\otimes4}-\Pi_\omega^{\otimes4}
	=\sum_{j=0}^{3}\Pi_\omega^{\otimes j}\otimes
	(\omega\otimes\omega)\otimes I_3^{\otimes(3-j)}
	\]
	isolates one contraction with $\omega$ in each summand. By the minor and
	major symmetries, each summand applied to $G$ has norm at most
	$|B_\omega G|$. Hence, for real or complex tensors,
	\begin{equation}\label{eq:projection-loss}
		\begin{aligned}
			|G-G_\perp|&\le4|B_\omega G|,\\
			B_\omega\widehat H(\xi)&=\frac{\widehat{\Div H}(\xi)}{\mathrm i|\xi|}
			\quad\left(\omega=\frac{\xi}{|\xi|},\ \xi\ne0\right).
		\end{aligned}
	\end{equation}
	
	For a fixed family $\boldsymbol T=(T^1,\ldots,T^m)$ the map
	$G\mapsto(F_GT^a)_{a=1}^m$ is bounded, uniformly in the direction
	$\omega$. The same bound applies to $\sigma_{\boldsymbol T}(\omega)$.
	By the triangle inequality and the definition of this singular
	value,
	\[
	\begin{aligned}
		\sigma_{\boldsymbol T}(\omega)|G|
		&\le |\mathcal A_{\boldsymbol T}(\omega)G_\perp|
		+\sigma_{\boldsymbol T}(\omega)|G-G_\perp|\\
		&\le \left(\sum_{a=1}^m|F_GT^a|^2\right)^{1/2}
		+C_{\boldsymbol T}|G-G_\perp|.
	\end{aligned}
	\]
	Using \eqref{eq:projection-loss} we conclude that
	\begin{equation}\label{eq:transverse-extension}
		\sigma_{\boldsymbol T}(\omega)|G|
		\lesssim |B_\omega G|+
		\left(\sum_{a=1}^m|F_GT^a|^2\right)^{1/2}.
	\end{equation}
	The estimate holds also for complex $G$ since complexification
	preserves singular values.
	
	When $m=3$, the transverse map is square. We seek a polynomial
	whose zeros describe the loss of rank and polynomial formulas
	that recover $G$ from the three contractions wherever the map
	is invertible. The individual terms in this reconstruction will
	be used in Section~\ref{sec:fixed} to measure the loss of
	derivatives for each field. Recall that $X_\xi v=\xi\times v$.
	
	\begin{lemma}\label{lem:characteristic}
		For any triple $\boldsymbol T=(T^1,T^2,T^3)$ there are real
		homogeneous polynomials $P$ of degree nine and
		$\mathsf D_a:\R^3\to\operatorname{Hom}(\R^3,\E)$ of degree ten,
		possibly zero. The characteristic set is
		\begin{equation}\label{eq:characteristic-set}
			\mathcal Z=\{\omega\in S^2:\sigma_{\boldsymbol T}(\omega)=0\}
			=\{\omega\in S^2:P(\omega)=0\}.
		\end{equation}
		The rank condition \eqref{eq:joint-rank} is equivalent to $P\not\equiv0$,
		and every great circle meets $\mathcal Z$. For $\xi\ne0$,
		$v\in\R^3$, $G\in\E_\xi$ and $1\le a,c\le3$, the identities
		below hold even at zeros of $P$.
		\begin{gather}
			\mathsf D_a(\xi)v\in\E_\xi,\qquad \mathsf D_a(\xi)\xi=0,
			\label{eq:column-transverse}\\
			F_{\mathsf D_a(\xi)v}T^c=\delta_{ac}P(\xi)X_\xi v,
			\label{eq:column-contraction}\\
			-\sum_{a=1}^3\mathsf D_a(\xi)X_\xi F_GT^a=|\xi|^2P(\xi)G.
			\label{eq:column-reconstruction}
		\end{gather}
	\end{lemma}
	
	\begin{proof}
		Fix $\xi\ne0$ and choose any basis $p,q$ of $\xi^\perp$ satisfying
		$p\times q=\xi$. Write $L=(p,q)$. Applying $L$ in each of the
		four slots gives an isomorphism
		\[
		\mathcal U_L=L^{\otimes4}\colon
		\Sym^2(\Sym^2\R^2)\longrightarrow\E_\xi .
		\]
		For a planar elasticity tensor $A$, the vectors
		$F_{\mathcal U_L A}T^a$ belong to $\xi^\perp$. In the basis $p,q$
		for $\xi^\perp$ and the coordinates of \eqref{eq:planar-rank}
		for $A$, the three contractions are represented by a matrix $R_L$
		with one pair of rows per contraction. Explicitly,
		\[
		\begin{aligned}
			F_{\mathcal U_L A}T^a&=L(R_L A)_a,\\
			(R_L A)_{a,\alpha}
			&=\sum_{\beta,\gamma,\delta=1}^2 A_{\alpha\beta\gamma\delta}
			L_{j\beta}L_{k\gamma}L_{\ell\delta}T^a_{kj\ell}.
		\end{aligned}
		\]
		Let $\iota_a\colon\R^2\to(\R^2)^3$ insert a vector in block
		$a$ and put $\mathsf J=\left(\begin{smallmatrix}0&-1\\1&0\end{smallmatrix}\right)$.
		The choice of this sign gives
		\[
		L\mathsf J L^{\mathsf T}v=q(p\cdot v)-p(q\cdot v)=X_\xi v .
		\]
		Using the classical adjugate, define
		\begin{equation}\label{eq:frame-determinant}
			\begin{aligned}
				P(p\times q)&=\det R_L,\\
				\mathsf D_a(p\times q)&=\mathcal U_L\operatorname{adj}(R_L)\iota_a \mathsf J L^{\mathsf T}.
			\end{aligned}
		\end{equation}
		We next verify that these expressions are independent of the
		frame and depend polynomially on $\xi$.
		
		For an invertible $2\times2$ matrix $S$ write
		$\mathcal U_S=S^{\otimes4}$ on the planar tensors.
		Changing the frame from $L$ to $LS$ gives
		\[
		\mathcal U_{LS}=\mathcal U_L\mathcal U_S,\qquad
		R_{LS}=(I_3\otimes S^{-1})R_L\mathcal U_S.
		\]
		For a $d\times d$ matrix $D$, the induced map $\Sym^2 D$ on
		symmetric tensors acts by $v\odot w\mapsto Dv\odot Dw$.
		Triangularization over $\mathbb C$ shows that its eigenvalues are
		$\lambda_i\lambda_j$ for $i\le j$, where $\lambda_i$ are the
		eigenvalues of $D$. Hence $\det(\Sym^2 D)=(\det D)^{d+1}$.
		On planar strains $d=2$ and on their symmetric square $d=3$, so
		\[
		\det\mathcal U_S=\bigl(\det(\Sym^2 S)\bigr)^4=(\det S)^{12}.
		\]
		The factor $I_3\otimes S^{-1}$ contributes $(\det S)^{-3}$. Thus
		\[
		\begin{aligned}
			\det R_{LS}&=(\det S)^9\det R_L,\\
			\operatorname{adj}(R_{LS})
			&=(\det S)^9 \mathcal U_S^{-1}\operatorname{adj}(R_L)(I_3\otimes S).
		\end{aligned}
		\]
		The adjugate formula follows from the product rule and remains
		valid when $R_L$ is singular. Since
		$(I_3\otimes S)\iota_a=\iota_a S$ and
		$S\mathsf J S^{\mathsf T}=(\det S)\mathsf J$, we obtain
		\[
		\begin{aligned}
			&\mathcal U_{LS}\operatorname{adj}(R_{LS})
			\iota_a\mathsf J(LS)^{\mathsf T}\\
			&\qquad=(\det S)^9\mathcal U_L\operatorname{adj}(R_L)
			\iota_a S\mathsf J S^{\mathsf T}L^{\mathsf T}\\
			&\qquad=(\det S)^{10}\mathcal U_L\operatorname{adj}(R_L)
			\iota_a\mathsf J L^{\mathsf T}.
		\end{aligned}
		\]
		The cross product of the columns of $LS$ is $(\det S)\xi$.
		Two frames with the same cross product are related by a matrix
		$S$ of determinant one. This proves independence of the frame.
		Allowing $\det S$ to be any nonzero real number gives
		homogeneity of degrees nine and ten, respectively.
		
		To prove polynomial dependence, we choose the frame
		\[
		p=(1,0,-\xi_1/\xi_3)^{\mathsf T},\qquad
		q=(0,\xi_3,-\xi_2)^{\mathsf T}\qquad(\xi_3\ne0).
		\]
		Here $p\times q=\xi$. Since $R_L$ and $\mathcal U_L$
		are polynomial in the frame entries, each component in
		\eqref{eq:frame-determinant} has the form $a(\xi)/\xi_3^u$.
		Cyclic permutation gives a representation $b(\xi)/\xi_1^v$
		on $\{\xi_1\ne0\}$. On the overlap, and hence as a polynomial
		identity,
		\[
		\xi_1^v a(\xi)=\xi_3^u b(\xi).
		\]
		Since $\xi_1$ and $\xi_3$ are coprime, $\xi_3^u$ divides $a$.
		Thus each component agrees with a polynomial on $\{\xi_3\ne0\}$.
		Continuity in the other two coordinate charts gives agreement
		for all $\xi\ne0$. Homogeneity gives the extension at zero.
		
		The range of $\mathcal U_L$ and the identity $L^{\mathsf T}\xi=0$
		give \eqref{eq:column-transverse}. For \eqref{eq:column-contraction},
		we use the adjugate identity $R_L\operatorname{adj}(R_L)=P(\xi)I_6$
		to compute
		\[
		\begin{aligned}
			F_{\mathsf D_a(\xi)v}T^c
			&=L\bigl(R_L\operatorname{adj}(R_L)\iota_a
			\mathsf J L^{\mathsf T}v\bigr)_c\\
			&=\delta_{ac}P(\xi)L\mathsf J L^{\mathsf T}v
			=\delta_{ac}P(\xi)X_\xi v .
		\end{aligned}
		\]
		To prove \eqref{eq:column-reconstruction}, write $G=\mathcal U_L A$.
		Since $p\times q=\xi$, the scalar triple product gives
		$L^{\mathsf T}X_\xi L=|\xi|^2\mathsf J$. Thus
		\[
		\begin{aligned}
			-\sum_{a=1}^3\mathsf D_a(\xi)X_\xi F_GT^a
			&=-\mathcal U_L\operatorname{adj}(R_L)
			\sum_{a=1}^3\iota_a\mathsf J L^{\mathsf T}X_\xi L(R_L A)_a\\
			&=|\xi|^2\mathcal U_L\operatorname{adj}(R_L)R_L A\\
			&=|\xi|^2 P(\xi)G ,
		\end{aligned}
		\]
		where we used $\mathsf J^2=-I_2$. Since the adjugate identities
		are polynomial, \eqref{eq:column-contraction} and
		\eqref{eq:column-reconstruction} remain valid at the zeros of $P$.
		
		Finally, $R_L$ represents the transverse map in the chosen bases,
		so its determinant vanishes exactly at the directions of rank
		loss. This proves \eqref{eq:characteristic-set} and the criterion
		for \eqref{eq:joint-rank}. Since $P(-\omega)=-P(\omega)$, every
		closed semicircle contains a zero.
	\end{proof}
	
	\subsection{The choice of three and four quadratic fields}
	\label{subsec:regular-fields}
	
	Lemma~\ref{lem:characteristic} forces every triple to lose rank
	in some directions. We choose a triple for which the smallest
	singular value is bounded below by a constant times the distance
	to these directions. A fourth field will ensure that the four
	contractions are jointly injective in every direction.
	
	We identify a homogeneous quadratic reference solution $U$
	with its Hessian $T$. By Section~\ref{subsec:polynomial-preliminaries}, these
	Hessians form the $15$-dimensional space
	\[
	\mathcal H=\{T\in\R^3\otimes V:F_{C_*}T=0\}.
	\]
	For $S=\nabla^2U$ and $T=\nabla^2U'$ in $\mathcal H$, we write
	$Q(S,T)=Q(U,U')$ and $Q(S)=Q(S,S)$. For
	$\boldsymbol T=(T^1,T^2,T^3)\in\mathcal H^3$, we study the
	transverse map as a function of both the direction $\omega$ and
	a real unit tensor $G\in\E_\omega$. Set
	\[
	\begin{aligned}
		X&=\{(\omega,G):\omega\in S^2,\ G\in\E_\omega,\ |G|=1\},\\
		f_{\boldsymbol T}(\omega,G)&=\mathcal A_{\boldsymbol T}(\omega)G\in(\omega^\perp)^3.
	\end{aligned}
	\]
	The set $X$ is compact. Over a coordinate patch of $S^2$,
	a smooth orthonormal frame of $\omega^\perp$ identifies the
	part of $X$ above the patch with the product of that patch and
	$S^5$. In the same frame $(\omega^\perp)^3$ is identified with
	$\R^6$. Thus $\dim X=7$. We call $\boldsymbol T$ \emph{regular} if,
	at every zero of $f_{\boldsymbol T}$, the derivative with respect
	to the seven local coordinates on $X$ maps onto $\R^6$.
	Under a change of orthonormal frame in the target space the map is multiplied by an
	invertible matrix depending on $\omega$. At a zero the term
	obtained by differentiating this matrix vanishes. The rank
	condition is therefore independent of the frame.
	
	\begin{proposition}\label{prop:regular-choice}
		For every $C_*$ there is a regular triple satisfying
		\eqref{eq:joint-rank}, with $Q(T^1)<0<Q(T^2)$, for which
		\begin{equation}\label{eq:regular-angular}
			\operatorname{dist}(\omega,\mathcal Z)|G|
			\lesssim |B_\omega G|+\sum_{a=1}^3|F_GT^a|.
		\end{equation}
		It can be extended by $T^4\in\mathcal H$ with $Q(T^4)=0$ so that
		\begin{equation}\label{eq:four-angular}
			|G|\lesssim |B_\omega G|+\sum_{a=1}^4|F_GT^a| .
		\end{equation}
		Both estimates hold for all $\omega\in S^2$ and complex $G$.
	\end{proposition}
	
	\begin{proof}
		\emph{Step~1.}
		Fix $(\omega,G)\in X$. We determine the rank of
		$S\mapsto F_GS$ from $\mathcal H$ to $\omega^\perp$.
		After a rotation we may assume that $\omega=e_3$. Given two
		planar symmetric matrices $Z_1,Z_2$, we prescribe the planar
		components of a Hessian by
		\[
		S_{ijk}=(Z_k)_{ij}+(Z_j)_{ik}-(Z_i)_{jk},
		\qquad 1\le i,j,k\le2 .
		\]
		This array is symmetric in $j,k$ and
		$(S_{ijk}+S_{jik})/2=(Z_k)_{ij}$. Thus the $Z_k$ are precisely
		the planar derivatives of the strain. We first set the remaining
		components to zero. Adding the field $x_3^2h/2$ as in
		\eqref{eq:corrected-trials} then enforces equilibrium and preserves
		the planar derivatives. Since $G$ has only planar components,
		the range in question is the range of
		\[
		(Z_1,Z_2)\longmapsto (GZ_1)e_1+(GZ_2)e_2 .
		\]
		Suppose a nonzero planar vector $y$ annihilates this range.
		Varying the two matrices separately and using self-adjointness,
		we obtain
		\[
		0=y\cdot(GZ)e_j=G(y\odot e_j):Z
		\qquad(Z\in\Sym(2),\ j=1,2).
		\]
		Thus $G$ annihilates both $y\odot e_1$ and $y\odot e_2$. Their
		orthogonal complement in $\Sym(2)$ is generated by $v\otimes v$,
		where $v$ is a unit planar vector perpendicular to $y$. Since
		$G$ is self-adjoint and $|G|=1$, this forces
		$G=\pm v^{\otimes4}$. Conversely, for these tensors
		\[
		F_GS=\pm v\bigl(S_{kj\ell}v_kv_jv_\ell\bigr),
		\]
		and the range is the line spanned by $v$ because the planar
		strain derivatives are arbitrary. In all other cases the range
		is the whole plane.
		
		\smallskip
		\noindent\emph{Step~2.}
		To choose a regular triple, we first exclude zeros with
		$G=\pm v^{\otimes4}$. For a unit
		vector $v$ the equations for such a zero are
		\[
		T^a_{kj\ell}v_kv_jv_\ell=0\qquad(1\le a\le3).
		\]
		These equations are independent of the choice of $\omega\perp v$.
		By Step~1, each left-hand side is a nonzero linear functional of
		the corresponding Hessian. The
		set of solutions $(v,\boldsymbol T)$ in $S^2\times\mathcal H^3$
		is therefore a smooth manifold of dimension $2+45-3=44$.
		Its projection onto the $45$-dimensional space $\mathcal H^3$
		has measure zero by Sard's theorem \cite[\S\S~2--3]{Milnor}.
		
		At all other points of $X$ the three Hessians can be varied
		independently. Step~1 shows that the derivative in the parameter
		$\boldsymbol T$ of the map
		\[
		(x,\boldsymbol T)\longmapsto f_{\boldsymbol T}(x),
		\qquad x=(\omega,G),
		\]
		is onto $\R^6$ in local frames. We give the projection argument
		for parametric transversality \cite[Ch.~2, \S3]{GP} in this setting.
		The zero set of this map on the open set under consideration is
		a smooth manifold. At a zero, a tangent vector
		$(\dot x,\dot{\boldsymbol T})$ satisfies
		\[
		D_x f_{\boldsymbol T}(x)\dot x+
		D_{\boldsymbol T} f_{\boldsymbol T}(x)\dot{\boldsymbol T}=0 .
		\]
		The projection onto $\mathcal H^3$ is a submersion there precisely
		when this equation can be solved for $\dot x$ for every
		$\dot{\boldsymbol T}$. Since $D_{\boldsymbol T} f_{\boldsymbol T}(x)$
		is onto, this is equivalent to surjectivity of
		$D_x f_{\boldsymbol T}(x)$. Sard's theorem applied to the
		projection now gives regularity for almost every triple.
		
		By \eqref{eq:moment-inertia}, the inequalities $Q(T^1)<0<Q(T^2)$ define
		a nonempty open set of triples. The polynomial $\det R_{(e_1,e_2)}$
		is nonzero at the triple of Proposition~\ref{prop:joint-triple},
		so its zero set has measure zero. We may therefore choose a regular
		triple in this open set with full rank at $e_3$ and no exceptional
		zeros. Set $p_3=1$ and choose $p_1>0$ sufficiently large that
		\[
		p_2=-\frac{p_1Q(T^1)+Q(T^3)}{Q(T^2)}>0 .
		\]
		These weights satisfy $\sum_{a=1}^3 p_a Q(T^a)=0$.
		
		\smallskip
		\noindent\emph{Step~3.}
		We estimate the distance to the characteristic set. For the
		chosen triple let $Y=f_{\boldsymbol T}^{-1}(0)$.
		Its projection onto $S^2$ is exactly $\mathcal Z$. It is
		nonempty by Lemma~\ref{lem:characteristic}, and regularity makes
		$Y$ a compact smooth manifold of dimension $7-6=1$.
		
		At each point of $Y$, regularity means that
		$D_x f_{\boldsymbol T}$ maps onto $\R^6$ in a local frame.
		The submersion theorem therefore gives local coordinates $(u,t)$
		in which $u=f_{\boldsymbol T}(x)\in\R^6$ and $t\in\R$.
		In a smaller coordinate box centered at the point, the inverse
		coordinate map has bounded derivative. Replacing $(u,t)$ by
		$(0,t)$ therefore moves $x$ to $Y$ by a distance at most
		$C|f_{\boldsymbol T}(x)|$. Finitely many such boxes cover $Y$.
		On the compact complement of their union $|f_{\boldsymbol T}|$
		has a positive minimum if the complement is nonempty. Surjectivity
		of $D_x f_{\boldsymbol T}$ along $Y$ thus gives a uniform distance
		estimate on $X$. Since the projection $(\omega,G)\mapsto\omega$
		is $1$-Lipschitz in the Euclidean product metric, we obtain
		\[
		\operatorname{dist}(\omega,\mathcal Z)
		\le\operatorname{dist}((\omega,G),Y)
		\lesssim|\mathcal A_{\boldsymbol T}(\omega)G|,\qquad (\omega,G)\in X .
		\]
		Minimization over the unit sphere in $\E_\omega$ gives
		$\operatorname{dist}(\omega,\mathcal Z)\lesssim\sigma_{\boldsymbol T}(\omega)$.
		Together with \eqref{eq:transverse-extension}, this proves
		\eqref{eq:regular-angular}.
		
		\smallskip
		\noindent\emph{Step~4.}
		We choose a fourth field to remove the remaining kernel.
		On $Y$ its Hessian must satisfy $F_GS\ne0$ at every
		$(\omega,G)$. Consider the set
		\[
		\{((\omega,G),S)\in Y\times\mathcal H:F_GS=0\}.
		\]
		The exceptional tensors of Step~1 were excluded in Step~2.
		Thus the two components of $F_GS$ in a local frame have
		independent derivatives with respect to $S$. This set is a
		smooth manifold of dimension $1+15-2=14$. Its projection into
		$\mathcal H$ has measure zero by Sard's theorem. Choose $S$
		outside that projection.
		
		On $Y$ we have $F_GT^1=F_GT^2=0$. We can therefore add a
		linear combination of $T^1$ and $T^2$ to $S$ while preserving
		$F_GS$. We choose this combination so that the resulting Hessian
		$T^4$ satisfies $Q(T^4)=0$. Since
		\[
		\lim_{\lambda\to\infty}\lambda^{-2}Q(S+\lambda T^a)
		=Q(T^a)\qquad(a=1,2),
		\]
		$Q$ has opposite signs at the endpoints $S+\lambda T^1$
		and $S+\lambda T^2$ for all sufficiently large $\lambda$. The segment
		joining them contains a Hessian $T^4$ with $Q(T^4)=0$.
		At every point of $Y$ we still have $F_GT^4=F_GS\ne0$.
		
		Put $\boldsymbol T'=(T^1,T^2,T^3,T^4)$. For $G\in\E_\omega$,
		\begin{equation}\label{eq:normal-update}
			|\mathcal A_{\boldsymbol T'}(\omega)G|^2
			=|\mathcal A_{\boldsymbol T}(\omega)G|^2+|F_GT^4|^2 .
		\end{equation}
		If the left side vanished for a real unit tensor $G$, then
		$(\omega,G)\in Y$ and $F_GT^4=0$, a contradiction.
		The continuous function $|\mathcal A_{\boldsymbol T'}(\omega)G|$
		therefore has a positive minimum on $X$. Applying
		\eqref{eq:transverse-extension} to $\boldsymbol T'$ proves
		\eqref{eq:four-angular}, including for complex tensors.
	\end{proof}
	
	\subsection{Fourier estimates for the two optimal exponents}
	\label{subsec:attainment}
	
	For the three fields of Proposition~\ref{prop:regular-choice},
	the factor $\operatorname{dist}(\omega,\mathcal Z)$ in
	\eqref{eq:regular-angular} vanishes on the characteristic
	directions. We remove a neighborhood of fixed width around the
	corresponding cone in frequency space. Compact support lets us
	estimate the full Sobolev norm from the frequencies that remain.
	The fourth field eliminates the angular degeneracy, and only
	a small ball about the origin needs to be removed.
	
	Let $B_1$ be the open unit ball in $\R^3$ and write
	$\langle\xi\rangle=(1+|\xi|^2)^{1/2}$. For a scalar-, vector-,
	tensor- or operator-valued polynomial $S$, we set
	$[S]_z=\max_{|\zeta|\le1}|S(z+\zeta)|$ for $z\in\R^3$.
	We use the Hilbert--Schmidt norm for tensors and the induced
	operator norm for linear maps. The center $z$ in $[S]_z$ is
	arbitrary. For the cubes $Q_z=z+[-1/2,1/2)^3$ we take $z\in\mathbb Z^3$.
	
	In Section~\ref{sec:fixed} we will also need to exclude points
	where a polynomial is small relative to its maximum on a nearby
	ball. The same estimate covers both exclusions.
	
	\begin{lemma}\label{lem:frequency-sets}
		Given a compact set $K\subset\R^3$ and $s\ge0$, there is a
		$\delta>0$ such that for every measurable $E$ with
		$\sup_z|E\cap Q_z|\le\delta$ and every $h\in L^2$ supported
		in $K$,
		\begin{equation}\label{eq:frequency-absorption}
			\int_{\R^3}\langle\xi\rangle^{-2s}|\widehat h|^2\,\dd\xi
			\le 2\int_{\R^3\setminus E}\langle\xi\rangle^{-2s}|\widehat h|^2\,\dd\xi .
		\end{equation}
		For a nonzero scalar polynomial $p$ of bounded degree one may
		discard simultaneously $|\xi|<\epsilon$, the $\epsilon$-neighborhood
		of $\{p=0\}$, and the part of each $Q_z$ where
		$|p(\xi)|<\epsilon[p]_z$, with $\epsilon>0$ depending only on
		$K,s$ and the degree bound.
	\end{lemma}
	
	\begin{proof}
		Choose $\chi\in C_c^\infty(\R^3)$ equal to one near $K$, and set
		\[
		g(\xi)=\langle\xi\rangle^{-s}|\widehat h(\xi)|,\qquad
		k(\xi)=C_s\langle\xi\rangle^s|\widehat\chi(\xi)|.
		\]
		Since $h=\chi h$, the Fourier transform of $h$ is
		$(2\pi)^{-3}\widehat\chi*\widehat h$. The inequality
		\[
		\langle\xi\rangle^{-s}
		\lesssim_s\langle\xi-\zeta\rangle^s\langle\zeta\rangle^{-s}
		\]
		therefore gives $g\le k*g$ for a suitable $C_s$. The same
		convolution estimate and Young's inequality show that
		multiplication by any fixed smooth compactly supported function
		is bounded on $H^{-s}$.
		
		By Cauchy--Schwarz, $g^2\le\|k\|_1(k*g^2)$. The bound on the
		measure of $E$ in each cube gives
		\[
		\sup_\zeta\int_E k(\xi-\zeta)\,\dd\xi
		\le\delta\sup_\zeta\sum_{z\in\mathbb Z^3}
		\sup_{\xi\in Q_z} k(\xi-\zeta)\lesssim_{K,s}\delta .
		\]
		Indeed, translation of $\zeta$ by an integer vector reindexes
		the cubes. For $\zeta$ in a fixed unit cube the sum converges
		uniformly by rapid decay. Integrating the convolution inequality
		over $E$ and interchanging the integrals, we obtain
		\[
		\begin{aligned}
			\int_E g(\xi)^2\,\dd\xi
			&\le \|k\|_1\int_{\R^3} g(\zeta)^2
			\left(\int_E k(\xi-\zeta)\,\dd\xi\right)\dd\zeta\\
			&\le C_{K,s}\delta\,\|g\|_2^2 .
		\end{aligned}
		\]
		Taking $C_{K,s}\delta\le1/2$ proves \eqref{eq:frequency-absorption}.
		
		We now choose the threshold uniformly over the cubes. For
		$z\in\mathbb Z^3$ put $p_z(\eta)=p(z+\eta)/[p]_z$.
		The denominator is positive because the zero set of a nonzero
		polynomial has empty interior. The polynomials $p_z$ lie on the compact unit
		sphere of the space of polynomials of the prescribed degree bound,
		with the supremum norm on $B_1$. In particular, their gradients
		are uniformly bounded on the ball of radius two.
		
		For $\xi\in Q_z$ we have $|\xi-z|\le\sqrt3/2$. If such a $\xi$
		lies within distance $\epsilon<1$ of a zero of $p$, the mean
		value theorem gives $|p_z(\xi-z)|\le C\epsilon$. Enlarging
		$C$ to at least one also covers the set $|p(\xi)|<\epsilon[p]_z$.
		It remains to show that
		\[
		\sup_{\|q\|_{L^\infty(B_1)}=1}
		\big|\{\eta\in B_1:|q(\eta)|\le C\epsilon\}\big|
		\longrightarrow0\qquad(\epsilon\downarrow0),
		\]
		where $q$ ranges over the same polynomial space. Otherwise
		there would be $\epsilon_j\downarrow0$ and unit polynomials
		$q_j$ for which these volumes stay bounded away from zero.
		A subsequence converges uniformly on $B_1$ to a polynomial
		of norm one. Away from its zero set the corresponding indicators
		converge to zero. The zero set has measure zero, so dominated
		convergence gives a contradiction.
		
		The ball $|\xi|<\epsilon$ adds at most $4\pi\epsilon^3/3$ to the
		volume in any cube. Choosing $\epsilon$ small enough makes the
		combined volume at most the $\delta$ chosen in the proof of
		\eqref{eq:frequency-absorption}.
	\end{proof}
	
	We apply this lemma at two Sobolev orders. For
	$H\in L^2(\R^3;\E)$ supported in a fixed compact set $K$ and the
	ordered fields of Proposition~\ref{prop:regular-choice}, we claim that
	\begin{equation}\label{eq:two-linear-estimates}
		\|H\|_{H^{-k}}\lesssim
		\|\Div H\|_{H^{-1}}+\sum_{a=1}^{\ell}\|F_HT^a\|_{H^{-1}},
		\qquad (\ell,k)=(3,2),\ (4,1).
	\end{equation}
	For the triple, $P$ is nonzero by \eqref{eq:joint-rank}.
	The set $\mathcal K=\{\xi:P(\xi)=0\}$
	is the cone over $\mathcal Z$. By Lemma~\ref{lem:frequency-sets}
	with $s=2$ and $p=P$, it suffices to estimate the $H^{-2}$ norm
	on the set $\operatorname{dist}(\xi,\mathcal K)\ge\epsilon$
	for some fixed $\epsilon>0$.
	
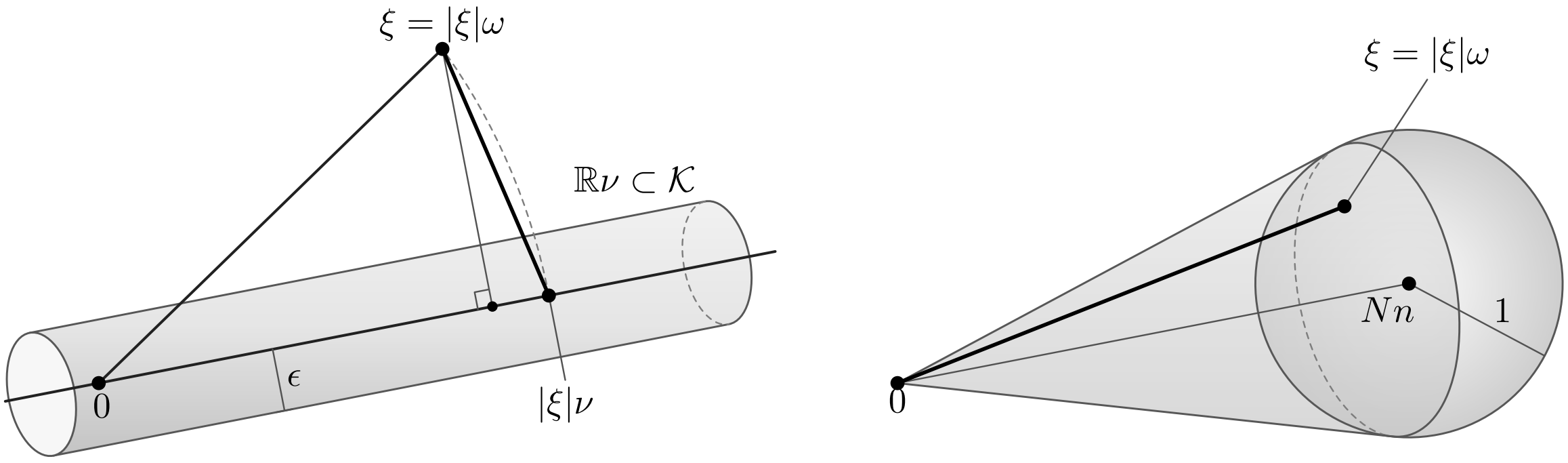
	\begin{figure}[hbp]
		\centering
		\begin{tikzpicture}[
			x=1cm,y=1cm,line join=round,line cap=round,
			every node/.style={font=\small,inner sep=1.6pt},
			edge line/.style={line width=.55pt,black!66},
			guide/.style={line width=.45pt,black!68},
			behind/.style={line width=.45pt,black!51,dash pattern=on 1.65pt off 1.6pt},
			ray/.style={line width=.75pt,black!87},
			key segment/.style={line width=1.05pt,black},
			dot/.style={circle,inner sep=1.38pt,fill=black},
			small dot/.style={circle,inner sep=1.02pt,fill=black}]
			
			\def\fgviewangle{32}
			\def\fgtilt{11}
			\pgfmathsetmacro{\fgcb}{cos(\fgviewangle)}
			\pgfmathsetmacro{\fgsb}{sin(\fgviewangle)}
			\path[use as bounding box] (-.97,-1.56) rectangle (14.79,3.65);
		
			\begin{scope}[rotate=\fgtilt]
				\def\fgtuberad{.61}
				\def\fgleftend{-.57}
				\def\fgrightend{6.15}
				\def\fgfreq{5.28}
				\def\fgang{29}
				\pgfmathsetmacro{\fgtubehalf}{\fgtuberad*\fgsb}
				\pgfmathsetmacro{\fgchordbase}{\fgfreq*\fgcb}
				\coordinate (O) at (0,0);
				\coordinate (A) at (\fgchordbase,0);
				\coordinate (H) at ({\fgchordbase*cos(\fgang)},0);
				\coordinate (X) at ({\fgchordbase*cos(\fgang)},{\fgfreq*sin(\fgang)});
				
				\begin{scope}
					\clip (\fgleftend,\fgtuberad) -- (\fgrightend,\fgtuberad)
					arc[start angle=90,end angle=-90,x radius=\fgtubehalf cm,y radius=\fgtuberad cm]
					-- (\fgleftend,-\fgtuberad) -- cycle;
					\shade[top color=black!5,bottom color=black!24,middle color=black!10]
					(-1,-\fgtuberad) rectangle (6.7,\fgtuberad);
				\end{scope}
				\draw[edge line] (\fgleftend,\fgtuberad) -- (\fgrightend,\fgtuberad)
				arc[start angle=90,end angle=-90,x radius=\fgtubehalf cm,y radius=\fgtuberad cm]
				-- (\fgleftend,-\fgtuberad);
				\draw[behind] (\fgrightend,\fgtuberad)
				arc[start angle=90,end angle=270,x radius=\fgtubehalf cm,y radius=\fgtuberad cm];
				\filldraw[edge line,fill=black!3] (\fgleftend,0)
				ellipse[x radius=\fgtubehalf cm,y radius=\fgtuberad cm];
				\draw[ray] (-.93,0) -- (6.73,0);
				\draw[guide] (1.73,0) -- (1.73,-\fgtuberad)
				(1.65,-\fgtuberad) -- (1.81,-\fgtuberad);
				\node[right] at (1.75,-.29) {$\epsilon$};
				\draw[guide] (X) -- (H);
				\draw[guide] (H) ++({-.17*\fgcb},0) -- ++(0,.17) -- ++({.17*\fgcb},0);
				\draw[behind] (A) arc[start angle=0,end angle=\fgang,
				x radius=\fgchordbase cm,y radius=\fgfreq cm];
				\draw[ray] (O)--(X);
				\draw[key segment] (X)--(A);
				\node[dot] at (O) {};
				\node[below] at (.02,-.055) {$0$};
				\node[dot] at (X) {};
				\node[above] at (X) {$\xi=|\xi|\omega$};
				\node[small dot] at (H) {};
				\draw[guide] (A) -- ++(0,-.84) node[below,black] {$|\xi|\nu$};
				\node[dot] at (A) {};
				\node[above] at (5.48,.76) {$\mathbb R\nu\subset\mathcal K$};
			\end{scope}
		
			\begin{scope}[shift={(7.8,0)},rotate=\fgtilt]
				\def\fgRpic{1.50}
				\def\fgNpic{4}
				\pgfmathsetmacro{\fgLpic}{\fgRpic*\fgNpic*\fgcb}
				\pgfmathsetmacro{\fgtangentx}{\fgLpic*(1-1/(\fgNpic*\fgNpic))}
				\pgfmathsetmacro{\fgminor}{\fgRpic*sqrt(1-1/(\fgNpic*\fgNpic))*\fgsb}
				\pgfmathsetmacro{\fgmajor}{\fgRpic*sqrt(1-1/(\fgNpic*\fgNpic))}
				\pgfmathsetmacro{\fgphipic}{acos(-\fgsb/(\fgcb*sqrt(\fgNpic*\fgNpic-1)))}
				\coordinate (B) at (0,0);
				\coordinate (C) at (\fgLpic,0);
				\coordinate (U) at ({\fgtangentx+\fgminor*cos(\fgphipic)},{\fgmajor*sin(\fgphipic)});
				\coordinate (Z) at ({\fgLpic-.56*\fgcb},.86);
				\shade[inner color=black!1,outer color=black!21]
				(C) circle[radius=\fgRpic cm];
				\begin{scope}
					\clip (B) -- (U)
					arc[start angle=\fgphipic,end angle=-\fgphipic,
					x radius=\fgminor cm,y radius=\fgmajor cm] -- cycle;
					\shade[top color=black!6,middle color=black!12,bottom color=black!26,opacity=.70]
					(-.1,-1.58) rectangle (6.95,1.58);
				\end{scope}
				\draw[edge line] (C) circle[radius=\fgRpic cm];
				\draw[behind] (U) arc[start angle=\fgphipic,end angle={360-\fgphipic},
				x radius=\fgminor cm,y radius=\fgmajor cm];
				\draw[edge line] (B) -- (U)
				arc[start angle=\fgphipic,end angle=-\fgphipic,x radius=\fgminor cm,y radius=\fgmajor cm]
				-- cycle;
				\draw[guide] (B) -- (C);
				\draw[guide] (C) -- ++(-39:\fgRpic) node[pos=.69,above,black,yshift=1.3pt] {$1$};
				\draw[key segment] (B) -- (Z);
				\node[dot] at (B) {};
				\node[below] at (B) {$0$};
				\node[dot] at (C) {};
				\node[below,xshift=-6pt,yshift=-2pt] at (C) {$Nn$};
				\draw[guide] (Z) -- ++(1.03,1.06) node[above,black] {$\xi=|\xi|\omega$};
				\node[dot] at (Z) {};
			\end{scope}
			\node at (2.88,-1.26)
			{\textup{(a)}\enspace $\epsilon\le\operatorname{dist}(\xi,\mathcal K)
				\le|\xi|\operatorname{dist}(\omega,\mathcal Z)$};
			\node at (11.01,-1.26)
			{\textup{(b)}\enspace $N|\omega-n|\le 2|\xi-Nn|\le 2$};
		\end{tikzpicture}\par
		\caption{Frequency localization near characteristic directions.
			\textup{(a)} The cylinder has radius $\epsilon$ and axis
			$\mathbb R\nu\subset\mathcal K$. The chord joins $\xi$ to $|\xi|\nu$.
			\textup{(b)} For $n\in\mathcal Z$ and $N>1$, the rays from the origin
			tangent to the unit ball centered at $Nn$ form a cone of half-angle
			$\arcsin(1/N)$.}
		\label{fig:frequency-geometry}
	\end{figure}

	For such a frequency $\xi$, set $\omega=\xi/|\xi|$ and choose
	$\nu\in\mathcal Z$ nearest to $\omega$. Since $\mathcal Z=-\mathcal Z$,
	this choice maximizes $|\omega\cdot\nu|$ and hence minimizes
	the distance from $\xi$ to the line $\mathbb R\nu$.
	Comparing the perpendicular segment and the chord in
	Figure~\ref{fig:frequency-geometry}\textup{(a)} gives
	\[
	\operatorname{dist}(\xi,\mathcal K)
	=\operatorname{dist}(\xi,\mathbb R\nu)
	\le \bigl|\xi-|\xi|\nu\bigr|
	=|\xi|\operatorname{dist}(\omega,\mathcal Z).
	\]
	
	We apply \eqref{eq:regular-angular} to $G=\widehat H(\xi)$ and
	multiply by $|\xi|$. The preceding distance bound and the Fourier
	identity in \eqref{eq:projection-loss} then give
	\[
	\operatorname{dist}(\xi,\mathcal K)|\widehat H(\xi)|
	\lesssim |\widehat{\Div H}(\xi)|
	+|\xi|\sum_{a=1}^3|F_{\widehat H(\xi)}T^a|.
	\]
	Since $\operatorname{dist}(\xi,\mathcal K)\ge\epsilon$ on the retained set,
	\[
	|\widehat H(\xi)|\lesssim_\epsilon
	|\widehat{\Div H}(\xi)|+|\xi|\sum_{a=1}^3|F_{\widehat H(\xi)}T^a|.
	\]
	The factor $|\xi|$ multiplying the contractions accounts for the loss of one derivative.
	
	For four fields, \eqref{eq:four-angular} and
	\eqref{eq:projection-loss} give directly
	\[
	|\widehat H(\xi)|\lesssim
	|\xi|^{-1}|\widehat{\Div H}(\xi)|
	+\sum_{a=1}^4|F_{\widehat H(\xi)}T^a| .
	\]
	By the first part of Lemma~\ref{lem:frequency-sets} with $s=1$,
	it suffices to retain the frequencies $|\xi|\ge\epsilon$. On this set,
	$|\xi|^{-1}\lesssim_\epsilon\langle\xi\rangle^{-1}$.
	
	Multiplying the first bound by $\langle\xi\rangle^{-2}$ and
	the second by $\langle\xi\rangle^{-1}$ gives, on the respective
	retained sets,
	\[
	\langle\xi\rangle^{-k}|\widehat H(\xi)|
	\lesssim_\epsilon\langle\xi\rangle^{-1}
	\left(|\widehat{\Div H}(\xi)|+\sum_{a=1}^{\ell}|F_{\widehat H(\xi)}T^a|\right).
	\]
	Since $F_{\widehat H(\xi)}T^a=\widehat{F_HT^a}(\xi)$,
	taking the $L^2$ norm and applying \eqref{eq:frequency-absorption}
	componentwise proves \eqref{eq:two-linear-estimates}.
	The four-field argument uses only \eqref{eq:four-angular}, so
	it applies to any quadruple with a uniform lower bound on the
	least singular value.
	
	To obtain the stability exponents, we take the six affine boundary
	displacements followed by the traces of the four homogeneous
	quadratic fields of Proposition~\ref{prop:regular-choice}.
	The first three fields satisfy \eqref{eq:positive-cancellation}
	and the fourth satisfies $Q_4=0$. With $K=\Sigma$,
	\eqref{eq:stability-sources}, \eqref{eq:fourth-source} and
	\eqref{eq:two-linear-estimates} give
	\begin{equation}\label{eq:nested-base}
		\|H\|_{H^{-2}}\lesssim d_9^{1/4},\qquad
		\|H\|_{H^{-1}}\lesssim d_{10}^{1/4}
	\end{equation}
	whenever the corresponding data discrepancy is at most one. For the
	general indices of Theorem~\ref{thm:stability}, take
	$(\ell,k)=(3,2)$ or $(4,1)$. If $0\le s<k$, put
	$\alpha=(r+s)/(r+k)$. Then $0<\alpha<1$ and
	$-s=-k\alpha+r(1-\alpha)$. H\"older's inequality in
	\eqref{eq:fourier-sobolev} gives
	\[
	\|H\|_{H^{-s}}\le
	\|H\|_{H^{-k}}^\alpha\|H\|_{H^r}^{1-\alpha}.
	\]
	We estimate $\|H\|_{H^{-k}}$ by \eqref{eq:nested-base} and
	$\|H\|_{H^r}$ by the uniform $L^2$ bound when $r=0$ or by
	\eqref{eq:prior} when $r>0$. For $s\ge k$, it suffices to use
	$\|H\|_{H^{-s}}\le\|H\|_{H^{-k}}$ in \eqref{eq:nested-base}.
	Thus
	\[
	\|H\|_{H^{-s}}\lesssim
	d_{6+\ell}^{\,\frac14\min\{1,(r+s)/(r+k)\}},
	\qquad(\ell,k)=(3,2),(4,1).
	\]
	The same ten boundary displacements suffice for every $m\ge10$. This proves
	attainment in \eqref{eq:optimal-count}.
	
	For this family, \eqref{eq:quadratic-obstruction} gives
	\begin{equation}\label{eq:polynomial-comparison}
		d_{10}\lesssim d_{\mathrm{pol}}+|\T(C)-\T(C_*)| .
	\end{equation}
	If $d_{10}\le1$, substitution in the estimate for ten work measurements gives
	the claimed upper bound for the full polynomial boundary form with $\T$. If
	$d_{10}>1$, \eqref{eq:polynomial-comparison} gives
	$d_{\mathrm{pol}}+|\T(C)-\T(C_*)|\gtrsim1$, and the uniform
	$L^2$ bound suffices. When $q(H)=0$ pointwise,
	the trace integral is unchanged. The matching lower
	bounds are proved in Section~\ref{sec:full-form}.
	
	\subsection{Localized oscillations and exact preservation of selected pairings}
	\label{subsec:work-corrections}
	
	To prove sharpness we need contrasts whose norms are large
	relative to the corresponding data discrepancies. An oscillatory field will give
	the required lower bound on the norm. A smooth correction will
	make selected pairings agree exactly with their reference values.
	
	Assume that the bounds in \eqref{eq:uniform-class-bounds} are
	strict at $C_*$ and that $\Sigma$ contains a ball. Choose two
	balls $O_1,O_2$ with disjoint closures inside this ball.
	We place the oscillation in $O_1$ and the correction in $O_2$.
	Disjointness is used to recover the lower bound after correction.
	The equation for the correction itself permits overlapping
	supports.
	
	The symbol may vary with the central frequency and vanish
	there. We therefore normalize it by the maximum of its norm
	on the unit ball about that frequency.
	
	\begin{lemma}\label{lem:frequency-shift}
		Fix $0\ne\chi\in C_c^\infty(O_1;\R)$, $|z_N|=N\to\infty$, and
		nonzero real homogeneous tensor polynomials $S_N$ of the same
		degree $\ell$. For $a_N>0$ put
		\begin{equation}\label{eq:oscillation}
			D_N=\frac{a_N}{[S_N]_{z_N}}S_N(\partial)
			\bigl(\chi(x)\cos(z_N\cdot x)\bigr).
		\end{equation}
		Then $\|D_N\|_\infty\lesssim a_N$ and
		$\|D_N\|_{H^t}\asymp_t a_N N^t$ for each fixed real $t$.
		For any fixed linear map $A$ on the tensor values,
		\begin{equation}\label{eq:oscillation-output}
			\|A D_N\|_{H^t}\lesssim_t
			a_N N^t\,\frac{[A S_N]_{z_N}}{[S_N]_{z_N}} .
		\end{equation}
		The constants may depend on $\chi$, $\ell$, $t$ and, in
		\eqref{eq:oscillation-output}, on $A$. They are uniform in
		$a_N$, the direction of $z_N$ and the coefficients of $S_N$.
		All moments of order less than $\ell$ vanish. If $S_N(\xi)\in\E_\xi$
		for $\xi\ne0$, then $\Div D_N=0$.
	\end{lemma}
	
	\begin{proof}
		Taking the Fourier transform in \eqref{eq:oscillation} gives
		\[
		\widehat D_N(\xi)=\frac{\mathrm i^\ell a_N S_N(\xi)}{2[S_N]_{z_N}}
		\bigl(\widehat\chi(\xi-z_N)+\widehat\chi(\xi+z_N)\bigr).
		\]
		The translated polynomial $\zeta\mapsto S_N(z_N+\zeta)$ has
		degree at most $\ell$ and supremum norm $[S_N]_{z_N}$ on $B_1$.
		This norm controls all its coefficients, with a constant depending
		only on the degree and the fixed target space. Homogeneity gives
		$S_N(-z_N+\zeta)=(-1)^\ell S_N(z_N-\zeta)$. Thus for either sign,
		\[
		\begin{aligned}
			|S_N(\pm z_N+\zeta)|&\lesssim_\ell [S_N]_{z_N}\langle\zeta\rangle^\ell,\\
			\langle\pm z_N+\zeta\rangle^t&\lesssim_t N^t\langle\zeta\rangle^{|t|}.
		\end{aligned}
		\]
		The second inequality follows from
		$\langle x+y\rangle\le\sqrt2\langle x\rangle\langle y\rangle$
		applied in both directions. Applying the polynomial bound to
		$AS_N$ and translating separately in the two Fourier integrals
		gives
		\[
		\|AD_N\|_{H^t}\lesssim_{\ell,t}
		a_N N^t\,\frac{[AS_N]_{z_N}}{[S_N]_{z_N}}\,
		\bigl\|\langle\zeta\rangle^{\ell+|t|}\widehat\chi(\zeta)
		\bigr\|_{L^2_\zeta}.
		\]
		The last factor is finite by rapid decay. This proves
		\eqref{eq:oscillation-output}, including the upper bound for
		$D_N$ when $A$ is the identity. The same polynomial estimate
		gives
		\[
		\|D_N\|_\infty\lesssim\|\widehat D_N\|_{L^1}
		\lesssim_\ell a_N
		\bigl\|\langle\zeta\rangle^\ell\widehat\chi\bigr\|_{L^1}
		\lesssim a_N .
		\]
		
		For the lower bound it suffices to consider the ball
		$\xi=z_N+\zeta$, $|\zeta|<1$. Since $\chi$ is nonzero and
		compactly supported, $\widehat\chi$ is real analytic and is
		nonzero on some open subset of $B_1$. Hence
		$S\mapsto\|S\widehat\chi\|_{L^2(B_1)}$ is a norm on the same
		finite-dimensional polynomial space. Norm equivalence gives
		\[
		\|S_N(z_N+\cdot)\widehat\chi\|_{L^2(B_1)}\asymp [S_N]_{z_N}.
		\]
		On this ball the other Fourier translate satisfies, for every
		$M>0$,
		\[
		\|S_N(z_N+\cdot)\widehat\chi(2z_N+\cdot)\|_{L^2(B_1)}
		\lesssim_M N^{-M}[S_N]_{z_N}.
		\]
		The reverse triangle inequality therefore gives a lower bound
		by a fixed positive multiple of $[S_N]_{z_N}$ for the norm of
		the sum of the two products when $N$ is large. Since
		$\langle z_N+\zeta\rangle\asymp N$ on $B_1$, the Fourier formula
		yields $\|D_N\|_{H^t}\gtrsim_t a_N N^t$.
		
		Finally, the factor $S_N(\xi)$ vanishes to order at least
		$\ell$ at the origin. Thus
		\[
		\int_{\R^3}x^\alpha D_N(x)\,\dd x
		=\mathrm i^{|\alpha|}\partial^\alpha\widehat D_N(0)=0
		\qquad(|\alpha|<\ell).
		\]
		If $S_N(\xi)\in\E_\xi$ for $\xi\ne0$, then
		$\widehat{\Div D_N}_{ik\ell}=\mathrm i\xi_j(\widehat D_N)_{ijk\ell}=0$.
	\end{proof}
	
	To correct selected pairings, fix a family of $q_0$ pairs $(f,g)$
	of boundary displacements and
	give $\R^{q_0}$ its Euclidean norm. We collect the energy
	pairings of the displacement corrections and the linear terms
	of Section~\ref{subsec:energy-defect} in the two vectors
	\[
	\mathfrak e(H)=(\mathfrak e_{fg}(H))_{(f,g)},\qquad
	\mathcal JH=(b_H(u_f,u_g))_{(f,g)}.
	\]
	
	By \eqref{eq:polarized-defect}, the vector of differences in the selected pairings is
	\[
	\bigl(\langle\Delta\Lambda f,g\rangle_{\partial\Omega}\bigr)_{(f,g)}
	=\mathcal JH-\mathfrak e(H).
	\]
	A right inverse of $\mathcal J$ allows us to correct the contrast
	so that the selected pairings agree exactly with their reference
	values. The initial discrepancy bounds the size of the correction.
	
	\begin{lemma}\label{lem:work-correction}
		Suppose $\mathcal J$ has a linear right inverse $S$ with values in
		$C_c^\infty(O_2;\E)$. Put $\Delta(D)=\mathcal JD-\mathfrak e(D)$.
		For every $D\in L^\infty(\Omega;\E)$ with $\|D\|_\infty$
		sufficiently small there is a correction $R=Sz$ such that
		\begin{equation}\label{eq:exact-correction}
			\begin{aligned}
				\Delta(D+R)&=0,\\
				|z|&\le2|\Delta(D)|,\\
				\|R\|_{C^j}&\lesssim_j|\Delta(D)|\quad(j\ge0).
			\end{aligned}
		\end{equation}
		
		The threshold depends on the fixed family and $S$. The supports of
		$D$ and $R$ may overlap.
	\end{lemma}
	
	\begin{proof}
		The series \eqref{eq:neumann-correction} gives analyticity near zero,
		and \eqref{eq:energy-expansion} gives
		$\mathfrak e(0)=\mathfrak e'(0)=0$. Since $\mathfrak e''$
		is bounded on a sufficiently small ball,
		\[
		\|\mathfrak e'(H)\|_{\mathcal L(L^\infty(\Omega;\E),\R^{q_0})}
		\lesssim\|H\|_\infty .
		\]
		Integration along the segment from $H'$ to $H$ yields
		\begin{equation}\label{eq:energy-lipschitz}
			|\mathfrak e(H)-\mathfrak e(H')|
			\lesssim(\|H\|_\infty+\|H'\|_\infty)\|H-H'\|_\infty .
		\end{equation}
		For fixed $D$ we seek $R=Sz$. Since $\mathcal JS=\operatorname{Id}$,
		the equation $\Delta(D+Sz)=0$ is equivalent to
		\[
		z=\Phi(z),\qquad \Phi(z)=\mathfrak e(D+Sz)-\mathcal JD .
		\]
		We have $\Phi(0)=-\Delta(D)$. On the closed ball
		$|z|\le2|\Delta(D)|$,
		\[
		\|D+Sz\|_\infty
		\le\|D\|_\infty+2\|S\|_{\mathcal L(\R^{q_0},L^\infty)}
		|\Delta(D)|
		\lesssim_S\|D\|_\infty ,
		\]
		where the last step uses $\mathfrak e(D)=O(\|D\|_\infty^2)$
		and boundedness of $\mathcal J$. Hence for $z,z'$ in this ball,
		\eqref{eq:energy-lipschitz} gives
		\[
		|\Phi(z)-\Phi(z')|
		\lesssim_S \|D\|_\infty |z-z'| .
		\]
		For $\|D\|_\infty$ small the Lipschitz constant is at most $1/2$.
		The same ball is invariant because
		\[
		|\Phi(z)|\le|\Delta(D)|+\frac{1}{2}|z|\le2|\Delta(D)|.
		\]
		The contraction mapping theorem gives a fixed point in the ball.
		The map $S$ is bounded into every $C^j$ since its domain is
		finite-dimensional and its image consists of smooth fields
		with a common compact support. This proves \eqref{eq:exact-correction}.
		In particular, when $\mathcal JD=0$,
		$\|R\|_{C^j}\lesssim_j|\mathfrak e(D)|$.
	\end{proof}
	
	In a basis adapted to $\mathscr A\oplus\mathscr Q_*$, the $231$
	upper-triangular entries of the boundary form comprise $21$ affine,
	$90$ mixed and $120$ quadratic pairings. To apply
	Lemma~\ref{lem:work-correction} to the quadratic block, we need
	a correction that preserves the trace pointwise and leaves the
	linear terms of the other two blocks unchanged.
	
	\begin{lemma}
		\label{lem:quadratic-inverse}
		Let $U_1,\ldots,U_{15}$ be a basis of the homogeneous quadratic
		reference solutions. For the $120$ pairs $b=(i,j)$ with
		$1\le i\le j\le15$, define
		\[
		(\mathcal JH)_b=b_H(U_i,U_j).
		\]
		There exists a linear map $S\colon\R^{120}\to C_c^\infty(O_2;\E)$
		such that $\mathcal JS=I_{120}$ and, for every $z\in\R^{120}$,
		\begin{equation}\label{eq:trace-free-correction}
			\begin{aligned}
				q(Sz)&\equiv0,\\
				\int_\Omega Sz\,\dd x&=0,\\
				\int_\Omega x_k Sz\,\dd x&=0\qquad(1\le k\le3).
			\end{aligned}
		\end{equation}
	\end{lemma}
	
	\begin{proof}
		Write $L_i=\eps(U_i)$. Since
		\[
		b_H(U_i,U_j)=\int_\Omega
		\langle H,L_i\odot_V L_j\rangle_{\mathrm{HS}}\,\dd x ,
		\]
		only the trace-free part of $L_i\odot_V L_j$ contributes when
		$q(H)=0$. For each pair $b=(i,j)$, define
		\[
		P_b=L_i\odot_V L_j,\qquad
		P_b^\circ=P_b-\frac{1}{6}\Tr_V(P_b)I_V.
		\]
		For each multi-index $\alpha$ of order two, set
		$B_{b\alpha}=\partial^\alpha P_b^\circ$. The associated Gram matrix has entries
		\[
		\mathsf M_{bd}=\sum_{|\alpha|=2}
		\langle B_{b\alpha},B_{d\alpha}\rangle_{\mathrm{HS}}.
		\]
		If $\mathsf M c=0$, then
		\[
		0=c^{\mathsf T}\mathsf M c
		=\sum_{|\alpha|=2}
		\left|\partial^\alpha\sum_b c_b P_b^\circ\right|^2.
		\]
		All second derivatives of the homogeneous quadratic
		$\sum_b c_bP_b^\circ$ vanish, so this polynomial is zero.
		Consequently $\sum_b c_b P_b=p_2 I_V$ for a homogeneous quadratic
		scalar polynomial $p_2$.
		To determine $p_2$, put $\sigma^i=C_*L_i$. These stresses are
		linear and satisfy $\Div\sigma^i=0$. Composing the polynomial
		identity on the left and right with the self-adjoint map $C_*$
		gives
		\[
		\sum_{b=(i,j)}c_b\,\sigma^i\odot_V\sigma^j=p_2 C_*^2 .
		\]
		For any two of these linear stresses $\sigma,\tau$, symmetry
		and equilibrium give
		\[
		\begin{aligned}
			\partial_i\partial_j(\sigma_{ij}\tau_{k\ell})
			&=\partial_i(\sigma_{ij}\partial_j\tau_{k\ell})\\
			&=(\partial_i\sigma_{ij})\partial_j\tau_{k\ell}
			+\sigma_{ij}\partial_i\partial_j\tau_{k\ell}=0 .
		\end{aligned}
		\]
		The same identity holds with the factors interchanged. Taking
		the double divergence in the first index pair therefore yields
		\[
		0=\partial_i\partial_j\bigl(p_2(C_*^2)_{ijk\ell}\bigr)
		=\bigl(C_*^2(\nabla^2p_2)\bigr)_{k\ell}.
		\]
		As $C_*^2$ is invertible on $V$, $\nabla^2 p_2=0$. Homogeneity
		of degree two gives $p_2=0$.
		
		We now have $\sum_b c_bP_b=0$. The associated symmetric matrix
		has diagonal entries $c_{(i,i)}$ and off-diagonal entries
		$c_{(i,j)}/2$ in positions $(i,j)$ and $(j,i)$ for $i<j$.
		Diagonalization expresses the relation as a weighted sum of
		squares of linear strains. Lemma~\ref{lem:linear-products} then gives
		\[
		\sum_{b=(i,j)}c_b\,\frac{L_i\otimes L_j+L_j\otimes L_i}{2}
		=0\quad\text{in }\Sym^2\mathscr S_1 .
		\]
		Since the $L_i$ form a basis, $c=0$. Thus $\mathsf M$ is positive
		definite.
		There are six monomials of degree two in three variables, and
		the trace-free subspace of $\E$ has dimension $21-1$. Hence the
		space of homogeneous quadratic polynomials with values in this
		subspace has dimension $6(21-1)=120$. The independent polynomials
		$P_b^\circ$ therefore form a basis of this space.
		
		We use this basis to construct the right inverse. Let
		$\mathbf e_b$ be the coordinate vector in $\R^{120}$
		corresponding to the pair $b$. Fix $\psi\in C_c^\infty(O_2;\R)$
		with $\int_{O_2}\psi\,\dd x=1$ and define $S$ on the coordinate
		vectors by
		\[
		S\mathbf e_b=\sum_{d,\,|\alpha|=2}(\mathsf M^{-1})_{db}
		B_{d\alpha}\partial^\alpha\psi .
		\]
		Every $B_{d\alpha}$ is trace-free. Each derivative
		$\partial^\alpha\psi$ has zero integral against affine functions,
		so \eqref{eq:trace-free-correction} holds. For any pair $e$,
		we may replace $P_e$ by $P_e^\circ$ in the pairing with
		$S\mathbf e_b$. Two integrations by parts and $\int\psi=1$ give
		\[
		\begin{aligned}
			\int_\Omega\langle S\mathbf e_b,P_e\rangle_{\mathrm{HS}}\,\dd x
			&=\sum_{d,\,|\alpha|=2}(\mathsf M^{-1})_{db}
			\langle B_{d\alpha},B_{e\alpha}\rangle_{\mathrm{HS}}\\
			&=\sum_d\mathsf M_{ed}(\mathsf M^{-1})_{db}=\delta_{eb}.
		\end{aligned}
		\]
		Thus $\mathcal JS\mathbf e_b=\mathbf e_b$ for every $b$.
	\end{proof}
	
	Given linearly independent quadratic parts $U_1,\ldots,U_\ell$,
	extend them to a basis of $\mathscr Q_*$ and let $S$ be the
	right inverse in Lemma~\ref{lem:quadratic-inverse}.
	Set $R_a=S\mathbf e_{(a,a)}$.
	Adding affine displacements changes the strain products only by
	terms of degree at most one. These terms integrate to zero against
	$R_a$ by \eqref{eq:trace-free-correction}. Hence for arbitrary
	$A_i\in V$,
	\begin{equation}\label{eq:dual-pairings}
		b_{R_a}(A_ix+U_i,A_jx+U_j)=\delta_{ai}\delta_{aj}
		\qquad(1\le a,i,j\le\ell).
	\end{equation}
	Thus the diagonal columns of $S$ give a right inverse for the
	linear terms of the individual work measurements.
	
	More generally, for any nonempty subset $I$ of the $120$ pairs,
	let $\pi_I$ denote projection onto the coordinates in $I$ and
	$\iota_I$ extension by zero. Selecting the components of $\mathcal J$ indexed by $I$ and retaining the corresponding columns of $S$
	gives $\mathcal J_I=\pi_I\mathcal J$ and $S_I=S\iota_I$, with
	\[
	\mathcal J_I S_I=\pi_I(\mathcal J S)\iota_I
	=\pi_I\iota_I=I_{|I|}.
	\]
	Every such correction satisfies \eqref{eq:trace-free-correction}.
	For the affine and
	mixed pairings the correction contributes only through the
	energy term in \eqref{eq:polarized-defect}.
	
	We next estimate the remaining data discrepancy when the last
	three work measurements agree with their reference values. Let $g_a$ be the traces of $u_a=A_ax+U_a$ for $1\le a\le3$.
	Suppose that $C=C_*+H$ satisfies \eqref{eq:uniform-class-bounds}
	and \eqref{eq:fixed-support}, and that
	\[
	\int_\Omega H\,\dd x=0,\qquad
	\Delta W(g_a)=0\quad(1\le a\le3).
	\]
	The mean condition gives $\T(C)=\T(C_*)$. For each affine boundary displacement
	the linear term in \eqref{eq:defect} also vanishes, so
	\[
	\Delta W(f^j)=
	\left(\left(\int_\Omega H\,\dd x\right)E^j\right):E^j
	-\mathfrak e_{f^j f^j}(H)
	=-\mathfrak e_{f^j f^j}(H)\le0 .
	\]
	Consequently the absolute work differences in \eqref{eq:common-errors}
	sum to the affine energy defect. By \eqref{eq:affine-work-sum}
	and \eqref{eq:quant-div},
	\begin{equation}\label{eq:matched-error}
		d_9(C_*+H)=\sum_{j=1}^6\mathfrak e_{f^j f^j}(H)
		=\mathcal G(C_*+H)\asymp\|\Div H\|_{H^{-1}}^2 .
	\end{equation}
	The comparison constants depend only on $\Omega,\Sigma,c,M$.
	
	The disjoint supports allow us to bound the corrected contrast
	from below. Fix $\chi_1\in C_c^\infty(\Omega)$ equal to one on $\overline O_1$
	and zero on $\overline O_2$. If $D$ is supported in $O_1$ and
	$R$ in $O_2$, then $\chi_1(D+R)=D$. The multiplier bound in
	the proof of Lemma~\ref{lem:frequency-sets} gives
	\begin{equation}\label{eq:cutoff-lower}
		\|D\|_{H^{-s}}=\|\chi_1(D+R)\|_{H^{-s}}
		\lesssim_{s,\chi_1}\|D+R\|_{H^{-s}}\qquad(s\ge0).
	\end{equation}
	Thus the oscillation gives a lower bound for the norm of the
	corrected contrast even when the correction is larger in the
	same Sobolev norm.
	
	\section{Sharp stability for minimal families}\label{sec:fixed}
	
	To prove sharpness in \eqref{eq:all-triple-power}, we isolate
	one contraction at a time and then ensure that all three work measurements for the nonaffine
	displacements agree with their reference values.
	
	\subsection{The loss of derivatives for each quadratic field}
	\label{subsec:output-indices}
	
	Fix a minimal family as in \eqref{eq:minimal-family} and
	assume \eqref{eq:uniform-class-bounds} and \eqref{eq:fixed-support}.
	For $T^a=\nabla^2U_a$ and $d_9\le1$, the estimate
	\eqref{eq:stability-sources} bounds $\|F_HT^a\|_{H^{-1}}$ by a
	constant times $d_9^{\gamma_a}$.
	To isolate the contribution of this contraction, we use
	\eqref{eq:single-output-index}, where the divergence and the other
	two contractions vanish.
	
	To compute $k_a$, recall the polynomials $P$ and $\mathsf D_a$
	from Lemma~\ref{lem:characteristic}. The rank condition
	\eqref{eq:joint-rank} gives $P\not\equiv0$, although $P$ vanishes
	in some directions. We compare the sizes of the two polynomials
	on a ball of fixed radius. With $[S]_z=\max_{|\zeta|\le1}|S(z+\zeta)|$
	as in Section~\ref{subsec:attainment}, put
	\[
	M_a(N)=\max_{|z|=N}\frac{[\mathsf D_a]_z}{[P]_z},
	\qquad N\ge2 .
	\]
	The zero set of $P$ has empty interior, so $[P]_z>0$ for every $z$.
	The numerator and denominator are separate maxima. Their ratio
	is continuous in $z$ and hence bounded on the sphere $|z|=N$.
	
	\begin{lemma}\label{lem:column-inverse}
		Let $B\subset\R^3$ be an open ball of finite radius and let
		$\kappa\ge0$. Estimate~\eqref{eq:single-output-index} holds with
		$B_1$ replaced by $B$ if and only if
		\begin{equation}\label{eq:growth-criterion}
			M_a(N)=O(N^\kappa)\qquad(N\to\infty).
		\end{equation}
	\end{lemma}
	
	\begin{proof}
		Suppose first that $M_a(N)\lesssim N^\kappa$.
		We apply Lemma~\ref{lem:frequency-sets} with $K=\overline B$,
		$s=\kappa$ and $p=P$. In each cube $Q_z$, we retain the points
		satisfying
		\[
		|\xi|\ge\epsilon,\qquad |P(\xi)|\ge\epsilon[P]_z .
		\]
		Here $\epsilon$ is the threshold in that lemma. Since
		$|\xi-z|\le\sqrt3/2<1$, \eqref{eq:column-reconstruction} gives,
		for $G\in\E_\xi$,
		\[
		\begin{aligned}
			|\xi|^2 |P(\xi)|\,|G|
			&\le |\xi|\sum_{b=1}^3[\mathsf D_b]_z\,|F_GT^b|,\\
			|G|&\le\frac{1}{\epsilon|\xi|}
			\sum_{b=1}^3\frac{[\mathsf D_b]_z}{[P]_z}\,|F_GT^b|.
		\end{aligned}
		\]
		These inequalities also hold for complex transverse tensors.
		
		For a test field $D$ on $B$, the divergence constraint puts
		$\widehat D(\xi)$ in the complexification of $\E_\xi$. Only the
		summand $b=a$ remains. For large $|z|$ its quotient is at most
		$M_a(|z|)\lesssim|z|^\kappa$ and $|z|\asymp|\xi|$. On the
		remaining finitely many cubes the coefficient is bounded since
		$|\xi|\ge\epsilon$ and $[P]_z>0$.
		It follows that
		\[
		\langle\xi\rangle^{-\kappa}|\widehat D(\xi)|
		\lesssim_\epsilon
		\langle\xi\rangle^{-1}|\widehat{F_DT^a}(\xi)|.
		\]
		Taking the $L^2$ norm on the retained set and using
		\eqref{eq:frequency-absorption} on the left proves
		\eqref{eq:single-output-index}.
		
		Conversely, suppose \eqref{eq:single-output-index} holds on $B$.
		For each large $N$, choose $z_N$ attaining $M_a(N)$ and a unit
		vector $v_N$ such that
		\[
		S_N(\xi)=\mathsf D_a(\xi)v_N,\qquad
		[S_N]_{z_N}=[\mathsf D_a]_{z_N}.
		\]
		The existence of $z_N$ follows from continuity in the center.
		At a point where the operator norm attains its maximum on the
		chosen ball, a real unit vector $v_N$ attains that norm.
		By \eqref{eq:column-contraction}, $[S_N]_{z_N}>0$ and
		\[
		F_{S_N(\xi)}T^b=\delta_{ab}P(\xi)X_\xi v_N .
		\]
		
		For this $S_N$ and any amplitude $a_N>0$, we define $D_N$ by
		\eqref{eq:oscillation} with a fixed nonzero real cutoff in $B$.
		Lemma~\ref{lem:frequency-shift} applies on $B$ since its proof
		uses only the fixed cutoff. For the $a$th contraction, the factor
		$N^{-1}$ in \eqref{eq:oscillation-output} at order $-1$ compensates
		for the bound $|X_\xi v_N|\le N+1$ on the ball. More precisely,
		\[
		\|F_{D_N}T^a\|_{H^{-1}}
		\lesssim a_N N^{-1}
		\frac{(N+1)[P]_{z_N}}{[\mathsf D_a]_{z_N}}
		\lesssim \frac{a_N}{M_a(N)} .
		\]
		Since $S_N$ is homogeneous of degree ten, $S_N(\partial)$
		annihilates every polynomial of degree at most nine. Integration
		by parts for the moments, together with \eqref{eq:column-transverse}
		and \eqref{eq:column-contraction}, gives
		\begin{equation}\label{eq:oscillation-identities}
			\begin{gathered}
				\Div D_N=0,\qquad F_{D_N}T^b=0\quad(b\ne a),\\
				\int_{\R^3}x^\alpha D_N(x)\,\dd x=0\qquad(|\alpha|\le9).
			\end{gathered}
		\end{equation}
		Lemma~\ref{lem:frequency-shift} and the preceding estimate yield
		\begin{equation}\label{eq:oscillation-estimates}
			\begin{gathered}
				\|D_N\|_\infty\lesssim a_N,\qquad \|D_N\|_{H^t}\asymp_t a_N N^t,\\
				\|F_{D_N}T^a\|_{H^{-1}}\lesssim\frac{a_N}{M_a(N)}.
			\end{gathered}
		\end{equation}
		Testing \eqref{eq:single-output-index} with $D_N$ gives
		\[
		a_NN^{-\kappa}\lesssim\|D_N\|_{H^{-\kappa}}
		\lesssim a_N/M_a(N).
		\]
		Canceling $a_N$ proves the required growth bound.
	\end{proof}
	
	\begin{proposition}
		\label{prop:column-indices}
		For each $a$ the infimum $k_a$ in \eqref{eq:single-output-index}
		is attained and is independent of the ball. Moreover,
		\begin{equation}\label{eq:column-growth}
			M_a(N)\asymp N^{k_a}\qquad(N\to\infty).
		\end{equation}
		The indices are rational, $1\le k_a\le10$, and $\max_a k_a\ge2$.
		For the triple of Proposition~\ref{prop:regular-choice},
		$\max_a k_a=2$.
	\end{proposition}
	
	\begin{proof}
		The degree-nine part of $P(z+\cdot)$ is $P$ for every center $z$.
		Equivalence of norms on polynomials of degree at most nine thus
		gives $[P]_z\gtrsim1$ uniformly in $z$. Homogeneity gives
		$[\mathsf D_a]_z\lesssim N^{10}$ on $|z|=N\ge2$.
		For the lower bound choose $\xi$ attaining $[P]_z$ and a unit
		vector $v\perp\xi$. By \eqref{eq:column-contraction},
		\[
		(N-1)[P]_z\le |\xi|\,|P(\xi)|
		=|F_{\mathsf D_a(\xi)v}T^a|\lesssim[\mathsf D_a]_z.
		\]
		Hence $N\lesssim M_a(N)\lesssim N^{10}$.
		
		The maxima defining $M_a$, including the maximization over unit
		vectors in the operator norm, can be expressed by first-order
		formulas involving polynomial equalities and inequalities.
		The Tarski--Seidenberg theorem \cite[Theorem~2.6]{Coste} therefore
		implies that $M_a$ is semialgebraic on $[2,\infty)$.
		The growth dichotomy \cite[Lemma~2.3, preprint version]{DGP}
		gives $M_a(1/t)=c_at^{q_a}+o(t^{q_a})$ as $t\downarrow0$,
		with $c_a>0$ and $q_a\in\mathbb Q$. Thus \eqref{eq:growth-criterion}
		holds precisely when $\kappa\ge-q_a$. By Lemma~\ref{lem:column-inverse},
		the admissible indices on every ball form $[-q_a,\infty)$.
		This proves attainment, \eqref{eq:column-growth} and
		$1\le k_a=-q_a\le10$.
		
		To prove $\max_a k_a\ge2$, we use a characteristic direction
		$n\in\mathcal Z$, which exists by Lemma~\ref{lem:characteristic}.
		Choose a unit $G\in\E_n$ such that $F_GT^a=0$ for every $a$.
		For $N\ge2$ and $|\xi-Nn|\le1$, set $\omega=\xi/|\xi|$.
		The triangle inequality and its reverse give the estimate in
		Figure~\ref{fig:frequency-geometry}\textup{(b)},
		\[
		N|\omega-n|
		\le \bigl|N-|\xi|\bigr|+|\xi-Nn|
		\le 2|\xi-Nn|\le 2.
		\]
		Set $G_\perp=\Pi_\omega^{\otimes4}G$. Since $B_nG=0$, we have
		$|B_\omega G|=|B_\omega G-B_nG|\le|\omega-n|$ by linearity
		of the contraction in its direction. Thus
		\eqref{eq:projection-loss} gives
		\[
		|G_\perp-G|\le4|\omega-n|\lesssim N^{-1},\qquad
		\max_a|F_{G_\perp}T^a|\lesssim N^{-1}.
		\]
		Now choose $\xi$ in this ball where $|P(\xi)|=[P]_{Nn}$.
		Here $|\xi|\asymp N$ and $|G_\perp|\ge1/2$ for large $N$.
		Although $G_\perp$ has size bounded below, all three contractions
		are $O(N^{-1})$. Applying \eqref{eq:column-reconstruction} to
		$G_\perp$ gives
		\[
		\begin{aligned}
			N^2[P]_{Nn}
			&\lesssim |\xi|^2 |P(\xi)|\,|G_\perp|\\
			&\le \sum_a[\mathsf D_a]_{Nn}\,|\xi|\,|F_{G_\perp}T^a|
			\lesssim\max_a[\mathsf D_a]_{Nn}.
		\end{aligned}
		\]
		Since $[P]_{Nn}>0$, we obtain
		$N^2\lesssim\max_a M_a(N)$. The growth law
		\eqref{eq:column-growth} therefore forces $\max_a k_a\ge2$.
		For the triple of Proposition~\ref{prop:regular-choice}, apply
		\eqref{eq:two-linear-estimates} with $(\ell,k)=(3,2)$ to the
		test fields in \eqref{eq:single-output-index}. Only one term on the right can be nonzero, so $k_a\le2$ for each $a$.
	\end{proof}
	
	\subsection{Matching work measurements at different energy scales}
	\label{subsec:balance}
	
	When the nonzero moment coefficients have the same sign, a
	single moment can supply a positive linear term in each of the
	corresponding work equations. To cancel these terms we must
	prescribe several correction energies simultaneously. The prescribed energies may have different orders of magnitude.
	
	For a reference displacement $u_i=A_ix+U_i$, with $A_i\in V$
	and $U_i$ a homogeneous quadratic reference solution, we write
	$g_i$ for its trace and $z_i$ for the map $z_{u_i}$ defined in
	\eqref{eq:work-resolvent}. With $g_i$ fixed, the first variation
	of the displacement field in the direction $D\in L^\infty(\Omega;\E)$ is
	\[
	z_i(D)=
	\left.\frac{\dd}{\dd\tau}u_{C_*+\tau D,g_i}\right|_{\tau=0}
	\in H^1_0(\Omega;\R^3).
	\]
	For a prescribed correction energy $\tau_i^2$ with $\tau_i>0$,
	we normalize $z_i(D)$ by dividing it by $\tau_i$. Recall that
	$\|w\|_*^2=a_{C_*}(w,w)$.
	For a finite index set $I$, $\mathbf 1$ denotes the vector of ones
	in $\R^I$, equipped with the maximum norm.
	
	\begin{lemma}
		Let $I$ be a nonempty finite index set.\label{lem:balance} Suppose
		$B_0,P_i\in C_c^\infty(\Omega;\E)$ and $\tau_i>0$ satisfy
		\begin{equation}\label{eq:balance-moments}
			\begin{aligned}
				b_{B_0}(u_i,u_i)&=\tau_i^2,\\
				b_{P_j}(u_i,u_i)&=0\qquad(i,j\in I),\\
				\|z_i(P_i)\|_*&=\tau_i\qquad(i\in I).
			\end{aligned}
		\end{equation}
		Put
		\begin{equation}\label{eq:balance-small}
			\epsilon=\|B_0\|_\infty+\sum_{j\in I}\|P_j\|_\infty+
			\max_{i\in I}
			\frac{\|z_i(B_0)\|_*+\sum_{j\in I\setminus\{i\}}\|z_i(P_j)\|_*}
			{\tau_i}.
		\end{equation}
		For sufficiently small $\epsilon$, there is a unique $y$ in
		$\|y-\mathbf 1\|_\infty\le1/4$ for which the contrast
		$B_y=B_0+\sum_{j\in I}y_jP_j$ satisfies $\Delta W(g_i)=0$ for
		every $i\in I$. The threshold depends only on $\Omega,C_*$ and
		$|I|$. Moreover, $y=\mathbf 1+O(\epsilon)$ and the choice is
		continuous in the tensor fields in $L^\infty$, the displacements
		in $H^1$ and the positive parameters $\tau_i$.
	\end{lemma}
	
	\begin{proof}
		By \eqref{eq:balance-moments} and linearity,
		$b_{B_y}(u_i,u_i)=\tau_i^2$ for every $i\in I$ throughout the box.
		By \eqref{eq:defect}, it remains to solve
		$\mathfrak e_{g_i g_i}(B_y)=\tau_i^2$ for every $i$.
		Put
		\[
		\begin{aligned}
			x_i(y)&=z_i(B_y)/\tau_i,\\
			\zeta_i&=z_i(P_i)/\tau_i,\\
			\mathcal R_y&=(\operatorname{Id}+\mathcal K_{B_y})^{-1}.
		\end{aligned}
		\]
		Here $\|\zeta_i\|_*=1$. We use $C^1_y$ for the supremum norm
		of a function and its first derivatives on the box, measured
		in the energy norm for fields and the induced norm for operators.
		Linearity gives
		\[
		x_i(y)-y_i\zeta_i
		=\frac{z_i(B_0)+\sum_{j\in I\setminus\{i\}}y_jz_i(P_j)}{\tau_i}
		=O_{C^1_y}(\epsilon)
		\]
		by \eqref{eq:balance-small}. On the same box,
		$\|\mathcal K_{B_y}\|\lesssim\|B_y\|_\infty\lesssim\epsilon$.
		For small $\epsilon$ the inverse has norm at most two. The
		identities
		\[
		\mathcal R_y-\operatorname{Id}=-\mathcal R_y\mathcal K_{B_y},\qquad
		\partial_{y_j}\mathcal R_y=-\mathcal R_y\mathcal K_{P_j}\mathcal R_y
		\]
		therefore give $\mathcal R_y=\operatorname{Id}+O_{C^1_y}(\epsilon)$.
		By \eqref{eq:displacement-resolvent},
		$w_{g_i}(B_y)=\tau_i\mathcal R_y x_i(y)$. Substitution into
		the energy identity gives
		\[
		\begin{aligned}
			\tau_i^{-2}\Delta W(g_i)
			&=1-a_{C_*}(x_i(y),\mathcal R_y x_i(y))\\
			&=1-y_i^2+\rho_i(y),
			\qquad \|\rho_i\|_{C^1_y}\lesssim\epsilon .
		\end{aligned}
		\]
		On the box $y_i\ge3/4$, so the required solution is a fixed
		point of the map $\Phi$ with components
		\[
		\Phi_i(y)=\sqrt{1+\rho_i(y)} .
		\]
		For small $\epsilon$ each radicand is at least $1/2$, and
		\[
		|\Phi_i(y)-1|=\frac{|\rho_i(y)|}{1+\Phi_i(y)},\qquad
		\partial_{y_j}\Phi_i(y)=\frac{\partial_{y_j}\rho_i(y)}{2\Phi_i(y)} .
		\]
		Thus $\Phi$ maps the box into itself with Lipschitz constant
		at most $1/2$ for sufficiently small $\epsilon$. Its unique
		fixed point satisfies $y=\mathbf 1+O(\epsilon)$. The bounds in
		\eqref{eq:operator-estimates} and the continuity of inversion show
		that $\Phi$ depends continuously on the stated data, uniformly
		on the box. The same holds for its fixed point by the uniform
		contraction bound.
	\end{proof}
	
	We apply Lemma~\ref{lem:balance} to the work equations for three
	quadratic fields in Theorem~\ref{thm:fixed-family} and for four
	in Theorem~\ref{thm:tenth-test}.
	
	Let $U_1,\ldots,U_\ell$ be linearly independent and put
	$Q_i=Q(U_i)$. Assume that $I=\{i:Q_i\ne0\}$ is nonempty and that
	all $Q_i$ with $i\in I$ have the same sign. Denote this sign by
	$\sigma$.
	We first impose $\Delta W(g_i)=0$ for $i\in I$. The indices
	with $Q_j=0$ require a separate estimate.
	
	For $i\in I$ write $\beta_i=\sqrt{|Q_i|}$.
	Choose $Z=\mathsf K(\partial)\psi$ with $\psi\in C_c^\infty(O_2)$
	of integral one. By \eqref{eq:potential-moments} and
	\eqref{eq:quadratic-moment},
	\begin{equation}\label{eq:unit-moment-field}
		\begin{gathered}
			\int_\Omega Z\,\dd x=0,\qquad \Div Z=0,\\
			b_Z(u_i,u_j)=Q(U_i,U_j).
		\end{gathered}
	\end{equation}
	Fix $0<t\le1$ and $v\ge0$. For each $i\in I$, let
	$V_i\in C_c^\infty(O_1\cup O_2;\E)$ be divergence-free with
	vanishing moments through degree two. Assume that
	\begin{equation}\label{eq:scaled-responses}
		\|z_i(V_i)\|_*=t,\qquad
		\|z_j(V_i)\|_*\le v\quad(1\le j\le\ell,\ j\ne i).
	\end{equation}
	The bound $v$ applies also to $j\notin I$.
	To apply Lemma~\ref{lem:balance}, take
	\[
	B_0=\sigma t^2Z,\qquad
	P_i=\beta_iV_i,\qquad \tau_i=t\beta_i\quad(i\in I).
	\]
	The products of the affine strains have degree at most two,
	so the moment conditions on $V_j$ give $b_{V_j}(u_i,u_i)=0$.
	Using \eqref{eq:unit-moment-field} and \eqref{eq:scaled-responses}
	we find, for $i,j\in I$,
	\[
	\begin{aligned}
		b_{B_0}(u_i,u_i)&=\sigma t^2Q_i=t^2\beta_i^2=\tau_i^2,\\
		b_{P_j}(u_i,u_i)&=0,\\
		\|z_i(P_i)\|_*&=\beta_i t=\tau_i .
	\end{aligned}
	\]
	This verifies \eqref{eq:balance-moments}. The normalized term in
	\eqref{eq:balance-small} satisfies
	\[
	\frac{\|z_i(B_0)\|_*+\sum_{j\in I\setminus\{i\}}\|z_i(P_j)\|_*}{\tau_i}
	\le\frac{t\|z_i(Z)\|_*}{\beta_i}
	+\frac{v}{t}\sum_{j\in I\setminus\{i\}}\frac{\beta_j}{\beta_i}.
	\]
	Since $0<t\le1$, for the fixed family we obtain
	\begin{equation}\label{eq:epsilon-estimate}
		\epsilon\lesssim t+v/t+\sum_{i\in I}\|V_i\|_\infty .
	\end{equation}
	The implicit constant may grow as
	$\min_{i\in I}\beta_i$ tends to zero. If the right-hand side
	is small enough, Lemma~\ref{lem:balance} gives $B_y$ with
	$\Delta W(g_i)=0$ for $i\in I$.
	
	For $j\notin I$ the moment coefficient is zero. At $C_*+B_y$
	we therefore have
	\[
	\begin{aligned}
		b_{B_y}(u_j,u_j)&=\sigma t^2Q_j=0,\\
		\|z_j(B_y)\|_*&\le t^2\|z_j(Z)\|_*
		+\sum_{i\in I}\beta_i|y_i|\,\|z_j(V_i)\|_*
		\lesssim t^2+v,\\
		|\Delta W(g_j)|&=\mathfrak e_{g_jg_j}(B_y)
		\lesssim (t^2+v)^2 .
	\end{aligned}
	\]
	The last bound follows from \eqref{eq:energy-comparison}.
	A correction for the indices outside $I$ can change the
	nonlinear energy terms for indices in $I$. We therefore apply
	Lemma~\ref{lem:work-correction} to all $\ell$ diagonal pairs
	$(g_j,g_j)$, using the columns in \eqref{eq:dual-pairings}.
	For this family the residual vector satisfies
	\[
	\Delta(B_y)_i=0\quad(i\in I),\qquad
	|\Delta(B_y)|\lesssim(v+t^2)^2 .
	\]
	Solving $\Delta(B_y+R)=0$ with $R$ supported in $O_2$ gives the
	contrast $H=B_y+R$. By \eqref{eq:exact-correction},
	\begin{equation}\label{eq:balanced-representation}
		\begin{aligned}
			H&=\sigma t^2Z+\sum_{i\in I}\beta_i y_i V_i+R,\\
			\|R\|_{C^k}&\lesssim_k(v+t^2)^2\qquad(k=0,1,\ldots).
		\end{aligned}
	\end{equation}
	The fields $Z$ and $V_i$ are divergence-free and have zero mean.
	Since $R$ has zero mean by \eqref{eq:trace-free-correction},
	the corrected contrast satisfies
	\begin{equation}\label{eq:balanced-identities}
		\begin{gathered}
			\int_\Omega H\,\dd x=0,\qquad \Div H=\Div R,\\
			\Delta W(g_j)=0\qquad(1\le j\le\ell).
		\end{gathered}
	\end{equation}
	If $I$ contains every index, we may take $R=0$.
	
	For the trace $f$ of an affine field $Ex$, the zero mean of $H$
	gives $b_H(Ex,Ex)=0$. Since $\Div(H-R)=0$, integration by parts
	gives $b_H(Ex,w)=b_R(Ex,w)$ for $w\in H^1_0(\Omega;\R^3)$.
	Consequently \eqref{eq:defect} and \eqref{eq:energy-dual} give
	\begin{equation}\label{eq:affine-estimate}
		|\Delta W(f)|=a_{C_*+H}(w_f,w_f)
		\lesssim |E|^2\|R\|_\infty^2
		\lesssim |E|^2(v+t^2)^4 .
	\end{equation}
	In particular, if $v=0$, the work differences for $j\notin I$
	are $O(t^4)$ before the final correction, and those for the
	affine displacements are $O(t^8)$ afterwards.
	This is the case needed for three quadratic fields. In
	Section~\ref{sec:full-form} we will use the estimate with
	$v>0$ for four fields.
	
	\subsection{The sharp exponent for each minimal family}
	\label{subsec:fixed-family}
	
	For each $a$ the inner minimum in \eqref{eq:all-triple-power}
	comes from interpolation when $s<k_a$. To prove sharpness we
	isolate the contraction for which the outer minimum is attained.
	
	\begin{proof}[Proof of Theorem~\ref{thm:fixed-family}]
		\emph{Step~1.}
		By Theorem~\ref{thm:classify}, we may normalize the family as in
		\eqref{eq:minimal-family}. Adding a rigid motion leaves the
		strain unchanged. Rescaling a nonaffine boundary displacement $g_a$ by
		$\alpha\ne0$ multiplies $Q_a$ by $\alpha^2$ and $F_DT^a$ by
		$\alpha$. The substitution $p_a\mapsto p_a/\alpha^2$ preserves
		\eqref{eq:positive-cancellation}, and the class of test fields
		defining $k_a$ is unchanged. Thus normalization preserves both $\gamma_a$ and $k_a$.
		The data discrepancies before and after normalization are comparable.
		Let $d=d_9$ denote the discrepancy after normalization.
		It suffices to consider $d\le1$, since the uniform $L^2$ bound
		gives the estimate when the discrepancy is bounded away from zero.
		
		Let $\epsilon$ be the threshold in Lemma~\ref{lem:frequency-sets}
		for $K=\Sigma$, Sobolev order $s$ and $p=P$. As in the proof
		of Lemma~\ref{lem:column-inverse}, we retain the frequencies in
		\[
		\mathcal V_\epsilon=\bigcup_{z\in\mathbb Z^3}
		\{\xi\in Q_z:|\xi|\ge\epsilon,\quad |P(\xi)|\ge\epsilon[P]_z\}.
		\]
		For $\xi\in\mathcal V_\epsilon$ put $\omega=\xi/|\xi|$ and
		$G_\perp=\Pi_\omega^{\otimes4}\widehat H(\xi)$.
		The pointwise bound for $G_\perp$ in that proof, applied to all
		three contractions and combined with \eqref{eq:column-growth}, gives
		\[
		|G_\perp|\lesssim
		\sum_{a=1}^3\langle\xi\rangle^{k_a-1}|F_{G_\perp}T^a|.
		\]
		On $\mathcal V_\epsilon$ we have $|\xi|\ge\epsilon$. Hence
		\eqref{eq:projection-loss} gives
		\[
		|\widehat H(\xi)-G_\perp|
		\le 4|\xi|^{-1}|\widehat{\Div H}(\xi)|
		\lesssim_\epsilon\langle\xi\rangle^{-1}|\widehat{\Div H}(\xi)|.
		\]
		This also bounds the error in each contraction up to a constant
		depending on $T^a$. Since $k_a\ge1$, the triangle inequality gives
		\begin{equation}\label{eq:projected-inverse-bound}
			|\widehat H(\xi)|\lesssim
			\sum_{a=1}^3\langle\xi\rangle^{k_a-1}
			\left(|F_{\widehat H(\xi)}T^a|
			+\langle\xi\rangle^{-1}|\widehat{\Div H}(\xi)|\right).
		\end{equation}
		
		We partition $\mathcal V_\epsilon$ according to the largest summand in
		\eqref{eq:projected-inverse-bound}. More precisely, assign each
		$\xi$ to $\mathcal V_{\epsilon,a}$ if $a$ is the least index at which the
		maximum is attained. The sets $\mathcal V_{\epsilon,a}$ are measurable
		and disjoint. On $\mathcal V_{\epsilon,a}$ the sum is at most three times
		its $a$th term. Multiplying by $\langle\xi\rangle^{-k_a}$ gives
		\[
		\langle\xi\rangle^{-k_a}|\widehat H(\xi)|
		\lesssim\langle\xi\rangle^{-1}|F_{\widehat H(\xi)}T^a|
		+\langle\xi\rangle^{-2}|\widehat{\Div H}(\xi)|.
		\]
		Since $F_{\widehat H}T^a=\widehat{F_HT^a}$,
		\eqref{eq:stability-sources} yields
		\[
		\begin{aligned}
			\|\langle\xi\rangle^{-k_a}\widehat H\|_{L^2(\mathcal V_{\epsilon,a})}
			&\lesssim\|F_HT^a\|_{H^{-1}}+\|\Div H\|_{H^{-1}}\\
			&\lesssim d^{\gamma_a}+d^{1/2}\lesssim d^{\gamma_a}.
		\end{aligned}
		\]
		Thus the estimate on each $\mathcal V_{\epsilon,a}$ involves the corresponding
		pair $(k_a,\gamma_a)$.
		
		Put $\lambda_a=\min\{1,(r+s)/(r+k_a)\}$. When $s<k_a$ we have
		$-s=r(1-\lambda_a)-k_a\lambda_a$, so H\"older's inequality gives
		\[
		\begin{aligned}
			\|\langle\xi\rangle^{-s}\widehat H\|_{L^2(\mathcal V_{\epsilon,a})}
			&\le
			\|\langle\xi\rangle^r\widehat H\|_{L^2(\mathcal V_{\epsilon,a})}^{1-\lambda_a}
			\|\langle\xi\rangle^{-k_a}\widehat H\|_{L^2(\mathcal V_{\epsilon,a})}^{\lambda_a}\\
			&\lesssim d^{\gamma_a\lambda_a}.
		\end{aligned}
		\]
		The first factor is uniformly bounded by \eqref{eq:prior} for
		$r>0$ and by the $L^2$ bound for $r=0$. When $s\ge k_a$ the same
		conclusion follows directly from
		$\langle\xi\rangle^{-s}\le\langle\xi\rangle^{-k_a}$.
		Summing the squared norms and using
		\eqref{eq:frequency-absorption} componentwise, we conclude that
		\[
		\|H\|_{H^{-s}}^2
		\lesssim\sum_{a=1}^3
		\|\langle\xi\rangle^{-s}\widehat H\|_{L^2(\mathcal V_{\epsilon,a})}^2
		\lesssim\sum_{a=1}^3 d^{2\gamma_a\lambda_a}.
		\]
		Since $d\le1$, this proves \eqref{eq:all-triple-power}.
		
		\smallskip
		\noindent\emph{Step~2.}
		Under the sharpness assumptions, let $O_1,O_2$ be the balls
		chosen in Section~\ref{subsec:work-corrections}. To isolate the
		contraction with index $a\in\{1,2,3\}$, we choose fields $D_N$
		in $O_1$ satisfying \eqref{eq:oscillation-identities} and
		\eqref{eq:oscillation-estimates}, with
		\[
		0<a_N\le\eta N^{-r},\qquad t=a_NN^{-k_a}.
		\]
		Here $\eta>0$ will be chosen independently of $N$ and $a_N$.
		The amplitude $a_N$ fixes the size of $D_N$ in $L^2$. We first
		show that $\|z_{u_a}(D_N)\|_*$ is comparable to $t$, uniformly
		in $N$ and $a_N$.
		
		Write $u_i=A_ix+U_i$ and $z_i=z_{u_i}$ as in
		Section~\ref{subsec:balance}. Since the products of the strains have
		degree at most two, \eqref{eq:oscillation-identities} and
		\eqref{eq:two-equilibrium} give
		\[
		\begin{aligned}
			b_{D_N}(u_i,u_i)&=0,\\
			\Div(D_N\eps(u_i))&=F_{D_N}T^i
			=\begin{cases}
				F_{D_N}T^a & i=a,\\
				0 & i\ne a .
			\end{cases}
		\end{aligned}
		\]
		Thus the sources depend only on the quadratic parts $U_i$, and
		$z_i(D_N)=0$ for $i\ne a$.
		
		By Proposition~\ref{prop:column-indices}, estimate
		\eqref{eq:single-output-index} holds on $O_1$ at $\kappa=k_a$.
		Together with \eqref{eq:oscillation-estimates} and
		\eqref{eq:column-growth}, it gives the first line below.
		For $\eta$ sufficiently small, $C_*+D_N$ satisfies the uniform
		bounds. The second line then follows from the source estimates
		\eqref{eq:global-source}--\eqref{eq:common-traction} at $C_*+D_N$
		and the energy comparison \eqref{eq:energy-comparison}.
		\begin{equation}\label{eq:one-small-source}
			\begin{aligned}
				t\asymp\|D_N\|_{H^{-k_a}}
				&\lesssim\|F_{D_N}T^a\|_{H^{-1}}
				\lesssim a_N/M_a(N)\asymp t,\\
				\|F_{D_N}T^a\|_{H^{-1}}
				&\asymp\mathfrak e_{g_ag_a}(D_N)^{1/2}
				\asymp\|z_a(D_N)\|_* .
			\end{aligned}
		\end{equation}
		All comparisons are uniform for $N$ sufficiently large and
		$0<a_N\le\eta N^{-r}$.
		
		\smallskip
		\noindent\emph{Step~3.}
		In both cases below we construct $H$ of zero mean with
		$\Delta W(g_i)=0$ for all three indices. By \eqref{eq:matched-error}
		the remaining data discrepancy is comparable to
		$\|\Div H\|_{H^{-1}}^2$ under the coefficient bounds
		\eqref{eq:uniform-class-bounds}.
		Only the final correction $R$ contributes to this divergence.
		We verify the uniform choice of $\eta$ in Step~4.
		
		By Theorem~\ref{thm:minimal}, the three quadratic parts are
		linearly independent. Hence Lemma~\ref{lem:quadratic-inverse}
		provides the right inverse \eqref{eq:dual-pairings} in both cases.
		
		\smallskip
		\noindent\emph{Case~1.} Suppose that $\gamma_a=1/4$.
		Since $b_{D_N}(u_i,u_i)=0$ by Step~2, \eqref{eq:defect}
		and \eqref{eq:one-small-source} give
		\[
		|\Delta W(g_i)|=\mathfrak e_{g_i g_i}(D_N)
		=\begin{cases}
			O(t^2)&i=a,\\
			0&i\ne a .
		\end{cases}
		\]
		Lemma~\ref{lem:work-correction} gives $H=D_N+R$ with $\Delta W(g_i)=0$ for $1\le i\le3$,
		$\int_\Omega R\,\dd x=0$ and $\|R\|_{C^j}\lesssim_j t^2$.
		Thus
		\[
		d_9(C_*+H)\asymp\|\Div R\|_{H^{-1}}^2
		\lesssim\|R\|_2^2\lesssim t^4 .
		\]
		
		\smallskip
		\noindent\emph{Case~2.} Suppose that $\gamma_a=1/8$.
		By \eqref{eq:energy-exponents}, $Q_a\ne0$ and
		\eqref{eq:positive-cancellation} fails. Hence the nonzero
		coefficients $Q_i$ have a common sign $\sigma\in\{-1,1\}$.
		By \eqref{eq:zero-moment-coefficient},
		at least one index lies outside $I=\{i:Q_i\ne0\}$.
		We use the common moment to impose $\Delta W(g_i)=0$ for $i\in I$
		before correcting the remaining discrepancies.
		
		We first normalize the oscillation in $O_1$ by setting
		\[
		\nu_N=\frac{t}{\|z_a(D_N)\|_*},\qquad V_a=\nu_ND_N .
		\]
		Equation \eqref{eq:one-small-source} gives $\nu_N\asymp1$
		uniformly, even as $a_N$ tends to zero at fixed $N$.
		For each $i\in I\setminus\{a\}$, the construction in Step~2
		with index $i$ and a fixed large frequency gives a field $D$ in
		$O_2$ with $\|z_i(D)\|_*>0$ by \eqref{eq:one-small-source}.
		Fix such a field for each $i$ and set
		$Y_i=D/\|z_i(D)\|_*$ and $V_i=tY_i$.
		The $V_i$ are divergence-free, have vanishing moments through
		degree two and satisfy
		\[
		\begin{aligned}
			\|z_j(V_i)\|_*&=t\,\delta_{ij}
			&&(i\in I,\ 1\le j\le3),\\
			\sum_{i\in I}\|V_i\|_\infty&\lesssim a_N+t .
		\end{aligned}
		\]
		This is \eqref{eq:scaled-responses} with $v=0$. Since $t\le a_N$,
		\eqref{eq:epsilon-estimate} gives $\epsilon\lesssim a_N\le\eta$.
		
		With $\beta_i=\sqrt{|Q_i|}$ and $Z$ as in
		\eqref{eq:unit-moment-field}, formula \eqref{eq:balanced-representation}
		now reads
		\[
		H=\beta_a y_a\nu_ND_N+\sigma t^2Z
		+t\sum_{i\in I\setminus\{a\}}\beta_i y_iY_i+R,
		\qquad \|R\|_{C^j}\lesssim_j t^4 .
		\]
		By \eqref{eq:balanced-identities}, $\Div H=\Div R$ and the three
		quadratic work measurements agree with their reference values.
		Applying \eqref{eq:matched-error} and the affine estimate
		\eqref{eq:affine-estimate} with $v=0$, we obtain
		\[
		d_9(C_*+H)\asymp\|\Div R\|_{H^{-1}}^2
		\lesssim\|R\|_{L^2}^2\lesssim t^8 .
		\]
		
		\smallskip
		\noindent\emph{Step~4.}
		Every term added to the oscillation in $O_1$ is supported
		in $O_2$. Thus for the cutoff $\chi_1$ in \eqref{eq:cutoff-lower},
		\[
		\chi_1 H=c_ND_N,\qquad
		c_N=\begin{cases}
			1&\text{if }\gamma_a=1/4,\\
			\beta_a y_a\nu_N&\text{if }\gamma_a=1/8 .
		\end{cases}
		\]
		In Case~2, $\beta_a>0$ is fixed, $3/4\le y_a\le5/4$ and
		$\nu_N\asymp1$. Hence $c_N\asymp1$ in both cases. The remainder
		$H-c_ND_N$ is $O_{C^j}(t)$ for every fixed $j$. Using a fixed
		integer $j\ge r$ and \eqref{eq:oscillation-estimates} gives
		\[
		\|H\|_\infty\lesssim a_N+t\lesssim\eta,\qquad
		\|H\|_{H^r}\lesssim_r a_N N^r+t\lesssim_r\eta.
		\]
		We can now choose $\eta>0$ uniformly so that \eqref{eq:uniform-class-bounds}
		and, for $r>0$, \eqref{eq:prior} hold. The
		bounds in Step~3 then give $d_9\le1$ after a further decrease
		of $\eta$ if necessary.
		
		Multiplication by $\chi_1$ is bounded on $H^{-s}$, so
		$\|H\|_{H^{-s}}\gtrsim_s\|D_N\|_{H^{-s}}$. We also have
		$\chi_1F_HT^a=c_NF_{D_N}T^a$ because this contraction is
		pointwise. Using the same multiplier on $H^{-1}$, we obtain
		from \eqref{eq:one-small-source} and \eqref{eq:stability-sources}
		\[
		t\asymp\|F_{D_N}T^a\|_{H^{-1}}
		\asymp\|\chi_1 F_HT^a\|_{H^{-1}}
		\lesssim\|F_HT^a\|_{H^{-1}}\lesssim d_9^{\gamma_a}.
		\]
		This gives the reverse inequality to the bound on the data discrepancy in Step~3.
		Since $\int_\Omega H\,\dd x=0$ in both cases, we have proved
		\begin{equation}\label{eq:column-sharpness}
			\begin{aligned}
				\|H\|_{H^{-s}}&\gtrsim_s a_NN^{-s},\\
				d_9(C_*+H)&\asymp(a_N N^{-k_a})^{1/\gamma_a},\\
				\T(C_*+H)&=\T(C_*).
			\end{aligned}
		\end{equation}
		
		\smallskip
		\noindent\emph{Step~5.}
		Let $\theta$ be any exponent attainable for tensors satisfying
		$\T(C)=\T(C_*)$.
		Substituting \eqref{eq:column-sharpness} into
		\eqref{eq:stability-at-reference} gives
		\[
		a_N N^{-s}\lesssim
		(a_NN^{-k_a})^{\theta/\gamma_a}
		\qquad (N\ge N_0,\quad 0<a_N\le\eta N^{-r}).
		\]
		Taking $a_N=\eta N^{-r}$ and letting $N\to\infty$ yields
		\[
		N^{-(r+s)}\lesssim_\eta N^{-(r+k_a)\theta/\gamma_a},
		\qquad
		\theta\le\gamma_a\frac{r+s}{r+k_a}.
		\]
		Next fix $N\ge N_0$ and let $a_N\downarrow0$. Then
		\[
		a_N\lesssim_N a_N^{\theta/\gamma_a},
		\qquad \theta\le\gamma_a .
		\]
		The first bound is stronger for $s<k_a$ and the second for
		$s>k_a$. At $s=k_a$ the two coincide.
		Taking both bounds for each $a$ proves sharpness in
		\eqref{eq:all-triple-power}.
	\end{proof}
	
	We now compare the sharp exponent for a fixed minimal family
	in \eqref{eq:all-triple-power} with the optimal exponent
	for nine work measurements in \eqref{eq:optimal-count}.
	Under the sharpness assumptions, a minimal family of nine boundary
	displacements of degree at most two attains the optimal exponent
	$\Theta_9(r,s)$ for every admissible pair $(r,s)$ if and only if
	\begin{equation}\label{eq:optimal-design}
		\gamma_1=\gamma_2=\gamma_3=\frac{1}{4},\qquad
		\max_{1\le a\le3} k_a=2.
	\end{equation}
	By \eqref{eq:energy-exponents}, condition
	\eqref{eq:positive-cancellation} implies $\gamma_a=1/4$ for all $a$.
	Conversely, if all three exponents equal $1/4$ and some $Q_a\ne0$,
	then \eqref{eq:energy-exponents} gives \eqref{eq:positive-cancellation}.
	If all $Q_a$ vanish, equal positive weights suffice.
	
	For necessity it suffices to assume that the family attains
	$\Theta_9(r,s)$ for one pair with $r>0$ and $0\le s<2$.
	If $\gamma_a=1/8$ for some $a$, then by
	Theorem~\ref{thm:fixed-family} and $k_a\ge1$ the sharp exponent
	is at most
	\[
	\frac18\min\left\{1,\frac{r+s}{r+k_a}\right\}
	\le\frac{r+s}{8(r+1)}
	<\frac{r+s}{4(r+2)}=\Theta_9(r,s).
	\]
	The strict inequality follows from $r>0$ and contradicts
	attainment. Thus $\gamma_1=\gamma_2=\gamma_3=1/4$, and
	\eqref{eq:all-triple-power} reduces to
	\[
	\theta=\frac14\min\left\{1,\frac{r+s}{r+\max_a k_a}\right\}.
	\]
	Proposition~\ref{prop:column-indices} gives $\max_a k_a\ge2$.
	For $s<2$ the displayed expression decreases strictly as
	$\max_a k_a$ increases from two. Equality with $\Theta_9(r,s)$
	therefore forces $\max_a k_a=2$. Conversely, substituting this
	value gives the optimal rate for every admissible pair $(r,s)$.
	
	\section{The full polynomial boundary form and ten work measurements}
	\label{sec:full-form}
	
	We first prove that $\Theta_{10}(r,s)$ is sharp even for the
	full polynomial boundary form together with the trace integral.
	We then turn to the criterion in Theorem~\ref{thm:tenth-test}.
	
	A nontrivial common transverse kernel in a single direction
	limits the stability attainable from all pairings on the span
	of the affine and quadratic fields. For families of the form
	\eqref{eq:ten-affine} satisfying the rank condition
	\eqref{eq:four-rank-test}, the signs of the moment coefficients
	determine whether ten work measurements improve on the optimal
	rate for nine when $s<2$.
	
	\subsection{Bounds for the full matrix of pairings}
	
	For a subspace $W\subset\mathscr Q_*$, choose a basis
	$(h_j)_{j=1}^{6+\dim W}$ of $\mathscr A\oplus W$ and set
	\[
	d_W(C)=
	\left(\sum_{i\le j}
	|\langle\Delta\Lambda h_i,h_j\rangle_{\partial\Omega}|^2
	\right)^{1/2}.
	\]
	A change of basis gives an equivalent norm. With the basis
	used in Section~\ref{subsec:stability-setting},
	$d_{\mathscr Q_*}=d_{\mathrm{pol}}$.
	For every fixed family $\boldsymbol f$ in $\mathscr A\oplus W$,
	the argument proving \eqref{eq:quadratic-obstruction} in the
	chosen basis gives
	\[
	d_{\boldsymbol f,\T}(C)\lesssim_{\boldsymbol f}d_W(C)
	\qquad\text{if }\T(C)=\T(C_*).
	\]
	The estimate includes boundary displacements with both affine and quadratic parts.
	
	In the sharpness constructions we use the balls $O_1,O_2$
	with disjoint closures in $\Sigma$ chosen in
	Section~\ref{subsec:work-corrections}.
	For an oscillation of amplitude $a$ and frequency $N$, a common
	transverse kernel yields an additional factor of $N^{-4}$ in the
	bound for the data discrepancy on the prescribed subspace.
	
	\begin{proposition}\label{prop:power-obstructions}
		Under the sharpness assumptions of Theorem~\ref{thm:stability},
		fix $r,s\ge0$ with $r+s>0$. Consider either of the following cases.
		\begin{itemize}
			\item[(i)] $k=1$ and $W=\mathscr Q_*$.
			\item[(ii)] $k=2$ and there exist $n\in S^2$ and $0\ne G\in\E_n$
			such that $F_G\nabla^2U=0$ for every $U\in W$.
		\end{itemize}
		Fix $\eta>0$ sufficiently small. For all sufficiently large $N$
		and every $0<a\le\eta N^{-r}$, there exists an admissible contrast
		$H\in C_c^\infty(O_1\cup O_2;\E)$ with zero mean such that
		\begin{equation}\label{eq:whole-form-upper}
			\|H\|_\infty\lesssim a,\qquad
			\|H\|_{H^r}\lesssim_r aN^r.
		\end{equation}
		The same contrast satisfies
		\begin{equation}\label{eq:whole-form-sharpness}
			\|H\|_{H^{-s}}\gtrsim_s aN^{-s},\qquad
			d_W(C_*+H)\lesssim (aN^{-k})^4.
		\end{equation}
		In case~(i) we may also impose $q(H)=0$ pointwise.
		On the class $\T(C)=\T(C_*)$ and, in case~(i), also on the
		subclass $q(H)=0$, every attainable exponent $\theta$ for $d_W$
		satisfies
		\[
		\theta\le\frac14\min\left\{1,\frac{r+s}{r+k}\right\}.
		\]
	\end{proposition}
	
	\begin{proof}
		We work in a basis adapted to the decomposition $\mathscr A\oplus W$
		and construct an oscillation $D$ in $O_1$ and a correction $R$ in
		$O_2$. Set
		\[
		\mu=a/N,\qquad h=aN^{-k}.
		\]
		Here $\mu$ measures the size of $D$ in $H^{-1}$, and $h$ bounds,
		up to a constant, the energy norm of the first variation $z_U(D)$
		for each fixed $U\in W$. We choose $R$ so that the quadratic
		block of the matrix of pairing differences vanishes and both
		the affine and mixed blocks are $O(h^4)$.
		All estimates are uniform in $a,N$ for the fixed basis.
		
		\smallskip
		\noindent\emph{Step~1.}
		To localize the first variations, we choose a homogeneous quartic $S$ with
		$S(\xi)\in\E_\xi$ for $\xi\ne0$ and $S(n)=G\ne0$.
		In case~(i), we take any unit $n$ and set
		\[
		\begin{aligned}
			P_\xi&=|\xi|^2I_3-\xi\otimes\xi,\\
			S(\xi)E&=3(P_\xi:E)P_\xi-2P_\xi E P_\xi,\qquad G=S(n).
		\end{aligned}
		\]
		The identity $P_\xi\xi=0$ gives transversality. For any unit
		$n$, $P_n$ is the orthogonal projection onto $n^\perp$.
		The first map $E\mapsto(P_n:E)P_n$ has trace $|P_n|^2=2$ on
		$V$. The second map $E\mapsto P_n E P_n$ is the orthogonal
		projection onto the three-dimensional space $\Sym(n^\perp)$.
		Hence
		\[
		q(S(n))=3\cdot2-2\cdot3=0,\qquad S(n)P_n=4P_n .
		\]
		By homogeneity $q(S(\xi))=0$ for all $\xi$.
		In case~(ii), we take $S=S_{G,n}$ from~\eqref{eq:quartic}.
		
		Fix $0\ne\chi\in C_c^\infty(O_1;\R)$ and put
		$\vartheta=Nn\cdot x$. The factor $p_*=\det\Gamma$ in the
		following construction makes the first variations local by
		\eqref{eq:local-variation}. Since $\Gamma(n)$ is positive
		definite, $p_*(n)>0$. Set
		\begin{equation}\label{eq:localized-packet}
			\begin{aligned}
				D_0&=-\frac{a}{p_*(n)N^{10}}S(\partial)(\chi\cos\vartheta),\\
				D&=p_*(\partial)D_0 .
			\end{aligned}
		\end{equation}
		Transversality gives $\Div D_0=\Div D=0$. The symbol $p_*S$
		has degree ten and is nonzero at $n$. Thus $D$ has vanishing
		moments through degree nine and
		$[p_*S]_{Nn}\asymp N^{10}$. By Lemma~\ref{lem:frequency-shift},
		\[
		\|D\|_\infty\lesssim a,\qquad
		\|D\|_{H^b}\asymp_b aN^b\quad(b\in\R).
		\]
		In (i) the identity $q(S(\xi))=0$ also gives $q(D)=0$
		pointwise.
		
		For a homogeneous quadratic reference solution $U$ with Hessian
		$T=\nabla^2 U$, define the degree-eight vector symbol
		\[
		A_U(\xi)=\frac{\operatorname{adj}(\Gamma(\xi))F_{S(\xi)}T}{p_*(n)} .
		\]
		The adjugate has degree four, and
		$A_U(n)=\Gamma(n)^{-1}F_GT$. Applying \eqref{eq:local-variation}
		to $D_0$ gives
		\[
		\begin{aligned}
			z=z_U(D)
			&=-\operatorname{adj}(\Gamma(\partial))F_{D_0}T\\
			&=\frac{a}{N^{10}}A_U(\partial)(\chi\cos\vartheta),
			\qquad \supp z\subset\supp\chi .
		\end{aligned}
		\]
		For a polynomial symbol $B$, the product rule reads
		\[
		B(\partial)(\chi e^{\mathrm i\vartheta})
		=e^{\mathrm i\vartheta}
		\sum_\alpha\frac{\partial_\xi^\alpha B(\mathrm iNn)}{\alpha!}
		\partial^\alpha\chi .
		\]
		Taking the terms of orders zero and one in the derivatives
		of $\chi$ for $B=A_U$, and writing
		$V_U=\sum_j\partial_{\xi_j}A_U(n)\partial_j\chi$, we obtain
		\[
		A_U(\partial)(\chi e^{\mathrm i\vartheta})
		=e^{\mathrm i\vartheta}
		\bigl((\mathrm iN)^8 A_U(n)\chi+(\mathrm iN)^7 V_U+
		O_{L^\infty}(N^6)\bigr).
		\]
		Taking real parts and applying the same expansion to the
		degree-ten symbol $p_*S$, we obtain
		\begin{equation}\label{eq:phase-fields}
			\begin{aligned}
				D&=aG\chi\cos\vartheta+O_{L^\infty}(a/N),\\
				z&=\frac{a}{N^2}\Gamma(n)^{-1}F_GT\,\chi\cos\vartheta
				+\frac{a}{N^3}V_U\sin\vartheta+e_U.
			\end{aligned}
		\end{equation}
		In each term of $e_U$, at least two derivatives fall on $\chi$.
		A further spatial derivative introduces at most one factor of $N$.
		Consequently,
		\begin{equation}\label{eq:phase-remainder}
			\|e_U\|_\infty+N^{-1}\|\nabla e_U\|_\infty\lesssim aN^{-4}.
		\end{equation}
		The minus sign in $D_0$ cancels $\mathrm i^{10}=-1$ in $D$.
		For $z$ the factors $\mathrm i^8=1$ and $\mathrm i^7=-\mathrm i$
		give the cosine and sine terms, respectively. Their relative
		phase will enter the mixed pairings in Step~3.
		
		For $U\in W$, case~(ii) gives $F_GT=0$, so the term of order
		$a/N^2$ in $z$ vanishes. Differentiating the expansion for $z$
		in \eqref{eq:phase-fields} and using \eqref{eq:phase-remainder}
		in both cases gives
		\[
		\eps(z)=
		\begin{cases}
			-h\chi\sin\vartheta\,n\odot A_U(n)+O_{L^\infty}(h/N)
			&\text{in (i)},\\
			h\cos\vartheta\,n\odot V_U+O_{L^\infty}(h/N)
			&\text{in (ii)}.
		\end{cases}
		\]
		It follows that $\|z\|_*\lesssim h$. In both cases the leading
		strain is of the form $n\odot b$. Since $G\in\E_n$, we have
		$G(n\odot b)=0$ for every $b$. The product of the two leading
		terms in $D\eps(z)$ therefore vanishes. The remaining products
		are bounded by a constant times $a(h/N)+(a/N)h$, so
		\begin{equation}\label{eq:transverse-gain}
			\|D\eps(z)\|_2\lesssim ah/N=\mu h .
		\end{equation}
		
		\smallskip
		\noindent\emph{Step~2.}
		We treat the quadratic and affine blocks separately.
		At $C_*+D$ the linear term in \eqref{eq:polarized-defect}
		vanishes for every pair of basis fields, since the products
		of their strains have degree at most two. For $U,U'\in W$
		with traces $g,g'$, Cauchy--Schwarz and
		\eqref{eq:energy-comparison} give
		\[
		\begin{aligned}
			|\mathfrak e_{gg'}(D)|
			&\le\mathfrak e_{gg}(D)^{1/2}\mathfrak e_{g'g'}(D)^{1/2}\\
			&\lesssim\|z_U(D)\|_*\,\|z_{U'}(D)\|_*\lesssim h^2 .
		\end{aligned}
		\]
		It suffices to consider pairs from a fixed basis of $W$.
		If $W\ne\{0\}$, complete this basis to one of $\mathscr Q_*$
		and retain the columns of the right inverse in
		Lemma~\ref{lem:quadratic-inverse} corresponding to the chosen
		pairs. Since $\|D\|_\infty\lesssim\eta$, for sufficiently small
		$\eta$ Lemma~\ref{lem:work-correction} gives a correction
		$R\in C_c^\infty(O_2;\E)$ satisfying the trace and moment conditions
		\eqref{eq:trace-free-correction} of Lemma~\ref{lem:quadratic-inverse}.
		By \eqref{eq:exact-correction} and the preceding bound on
		$\mathfrak e_{gg'}(D)$,
		\begin{equation}\label{eq:R-estimate}
			\|R\|_{C^j}\lesssim_j h^2\qquad(j\ge0).
		\end{equation}
		For $W=\{0\}$ take $R=0$. In either case, setting $H=D+R$
		and $C=C_*+H$ gives
		\[
		\langle\Delta\Lambda g,g'\rangle_{\partial\Omega}=0
		\qquad(g,g'\in W).
		\]
		
		For the trace $f$ of $Ex$, set $v=z_{Ex}(R)$. Since
		$\Div D=0$, the first variation $z_{Ex}(D)$ vanishes.
		Equations \eqref{eq:work-resolvent} and \eqref{eq:correction-weak}
		give, for every $w\in H^1_0(\Omega;\R^3)$,
		\[
		a_C(w_f,w)=-b_R(Ex,w)=a_{C_*}(v,w).
		\]
		Coercivity and \eqref{eq:R-estimate} give
		$\|v\|_*+\|w_f\|_*\lesssim h^2$ for each affine basis field.
		Since $\int_\Omega H\,\dd x=0$, the affine
		block satisfies, for any two elements of the affine basis $f,f'$,
		\[
		|\langle\Delta\Lambda f,f'\rangle_{\partial\Omega}|
		=|a_C(w_f,w_{f'})|\lesssim h^4 .
		\]
		The reference equation $L_*v=0$ holds in a fixed neighborhood of
		$\overline O_1$ disjoint from $\overline O_2$. The
		interior estimate \eqref{eq:interior-reference} therefore yields
		\begin{equation}\label{eq:interior-v}
			\|\nabla^2v\|_{W^{1,\infty}(O_1)}\lesssim h^2 .
		\end{equation}
		
		\smallskip
		\noindent\emph{Step~3.}
		It remains to control the mixed pairings. For $U\in W$ with
		trace $g$, the vanishing first moments of
		$H$ give $b_H(Ex,U)=0$. A direct energy estimate would bound
		$|a_C(w_f,w_g)|$ by a constant times $h^3$. To gain the
		remaining factor of $h$ we separate the localized variation
		$z=z_U(D)$ from the rest of $w_g$.
		
		Put $y=w_g-z$. By \eqref{eq:correction-weak} for $w_g$ and
		\eqref{eq:work-resolvent} for $z=z_U(D)$,
		\[
		\begin{aligned}
			a_C(y,w)
			&=-b_H(U,w)-a_{C_*}(z,w)-b_H(z,w)\\
			&=-b_R(U,w)-b_D(z,w).
		\end{aligned}
		\]
		Here $b_R(z,w)=0$ since $R$ and $z$ have disjoint supports.
		Coercivity and \eqref{eq:transverse-gain} yield
		\[
		\|y\|_*\lesssim \|R\|_\infty+\|D\eps(z)\|_2
		\lesssim h^2+\mu h\lesssim\mu h .
		\]
		Disjointness also gives $a_{C_*}(v,z)=-b_R(Ex,z)=0$.
		Testing the equation for $y$ with $v$ and using symmetry,
		we obtain
		\[
		\begin{aligned}
			a_C(w_f,w_g)
			&=a_{C_*}(v,z+y)=a_{C_*}(v,y)\\
			&=a_C(y,v)-b_H(v,y)\\
			&=-b_R(U,v)-b_D(v,z)-b_H(v,y).
		\end{aligned}
		\]
		The first term is bounded by a constant times
		$\|R\|_\infty\|v\|_*\lesssim h^4$.
		
		To estimate $b_D(v,w)$ for $w\in H^1_0(\Omega;\R^3)$, choose
		$\zeta\in C_c^\infty(O_1)$ equal to one near $\supp\chi$.
		The interior estimate \eqref{eq:interior-v} and the product rule give
		\[
		\|\zeta\,\partial_{j\ell}v_k\,w_i\|_{H^1(\R^3)}
		\lesssim\|\nabla^2v\|_{W^{1,\infty}(O_1)}
		\|w\|_{H^1(\Omega)}
		\lesssim h^2\|w\|_* .
		\]
		Integration by parts using $\Div D=0$, followed by duality, gives
		\begin{equation}\label{eq:mixed-dual}
			\begin{aligned}
				b_D(v,w)&{}=-\int_{O_1} D_{ijk\ell}\partial_{j\ell}v_k\,w_i\,\dd x,\\
				|b_D(v,w)|&{}\lesssim\|D\|_{H^{-1}}h^2\|w\|_*
				\lesssim\mu h^2\|w\|_* .
			\end{aligned}
		\end{equation}
		Applying \eqref{eq:mixed-dual} to $w=y$ and using the bounds
		for $v$ and $y$ gives
		\[
		\begin{aligned}
			|b_D(v,y)|&\lesssim\mu h^2\|y\|_*
			\lesssim\mu^2h^3,\\
			|b_R(v,y)|&\lesssim\|R\|_\infty\|v\|_*\|y\|_*
			\lesssim\mu h^5 .
		\end{aligned}
		\]
		Both terms are $O(h^4)$ since $\mu^2/h=aN^{k-2}\le\eta$
		and $\mu h\le\eta^2$. These bounds are uniform also for $r=0$.
		
		It remains to estimate $b_D(v,z)$.
		For $U\in W$ we have $\|z\|_*\lesssim h$, so
		\eqref{eq:mixed-dual} gives $|b_D(v,z)|\lesssim\mu h^3$.
		In case~(i), $\mu=h$ and this suffices. In case~(ii),
		$\mu=Nh$ and we need a further factor $N^{-1}$.
		
		In case~(ii), $F_GT=0$ eliminates the cosine term in the
		expansion of $z$. Equations \eqref{eq:phase-fields} and
		\eqref{eq:phase-remainder} then give
		\[
		\begin{aligned}
			D&=aG\chi\cos\vartheta+O_{L^\infty}(a/N),\\
			z&=\frac{a}{N^3}V_U\sin\vartheta+O_{L^\infty}(a/N^4).
		\end{aligned}
		\]
		In \eqref{eq:mixed-dual} the derivatives fall on $v$. The product
		of the leading terms therefore contains the oscillatory factor
		$\cos\vartheta\sin\vartheta=\frac{1}{2}\sin(2\vartheta)$, whose mean
		over a period is zero. Each product containing a remainder contributes
		at most a constant times
		\[
		\|\nabla^2 v\|_{L^\infty(O_1)}
		\left(\frac aN\frac a{N^3}+a\frac a{N^4}\right)
		\lesssim a^2N^{-4}h^2 .
		\]
		Putting $f_N=\chi G_{ijk\ell}\partial_{j\ell}v_k(V_U)_i$, we obtain
		\[
		b_D(v,z)=-\frac{a^2}{2N^3}
		\int_{O_1} f_N\sin(2\vartheta)\,\dd x+O(a^2N^{-4}h^2).
		\]
		Since $\chi$ and $V_U$ are fixed, \eqref{eq:interior-v} gives
		$\|n\cdot\nabla f_N\|_{L^1(O_1)}\lesssim h^2$ uniformly in $a,N$.
		Since $f_N$ is supported in $\supp\chi\Subset O_1$ and
		$n\cdot\nabla\vartheta=N$, integration by parts yields
		\[
		\int_{O_1} f_N\sin(2\vartheta)\,\dd x
		=\frac1{2N}\int_{O_1}(n\cdot\nabla f_N)\cos(2\vartheta)\,\dd x
		=O(h^2/N).
		\]
		Thus, with $h=a/N^2$,
		\[
		|b_D(v,z)|\lesssim
		\frac{a^2}{N^3}\frac{h^2}{N}+\frac{a^2}{N^4}h^2
		\lesssim h^4 .
		\]
		This proves $|a_C(w_f,w_g)|\lesssim h^4$ in both cases.
		Equation \eqref{eq:polarized-defect} now bounds every mixed
		entry by the same quantity.
		
		\smallskip
		\noindent\emph{Step~4.}
		The estimates for the three blocks give $d_W(C)\lesssim h^4$.
		The mean of $H$ is zero, and in (i) both $D$ and $R$ are
		trace-free. For $j=\lceil r\rceil$, the support condition
		$\supp R\subset O_2$ and \eqref{eq:R-estimate} yield
		$\|R\|_{H^r}\lesssim_r\|R\|_{C^j}\lesssim_j h^2$.
		Using Step~1 and \eqref{eq:cutoff-lower} we obtain
		\[
		\begin{aligned}
			\|H\|_\infty&\lesssim a+h^2\lesssim a,\\
			\|H\|_{H^r}&\lesssim_r aN^r+h^2\lesssim_r aN^r,\\
			\|H\|_{H^{-s}}&\gtrsim_s\|D\|_{H^{-s}}\gtrsim_s aN^{-s}.
		\end{aligned}
		\]
		By \eqref{eq:whole-form-upper}, we can choose $\eta$ independently
		of $a$ and $N$ so that \eqref{eq:uniform-class-bounds} holds and,
		if $r>0$, the contrast also satisfies~\eqref{eq:prior}.
		
		If $\theta$ is attainable, \eqref{eq:whole-form-sharpness} implies
		\[
		aN^{-s}\lesssim (aN^{-k})^{4\theta}.
		\]
		Taking $a=\eta N^{-r}$ and letting $N\to\infty$ gives
		$4\theta\le(r+s)/(r+k)$. Letting $a\downarrow0$ at fixed large
		$N$ gives $4\theta\le1$.
	\end{proof}
	
	\begin{proof}[Completion of the proof of Theorem~\ref{thm:stability}]
		The estimates in Section~\ref{subsec:attainment} prove
		attainment for the ordered family of ten boundary displacements and its first
		nine members. They also give the upper bounds for the full
		polynomial boundary form by \eqref{eq:polynomial-comparison}. For the
		converse bounds, assume that the coefficient inequalities are
		strict at $C_*$ and that $\Sigma$ contains a ball.
		
		First consider a family of at most nine boundary displacements.
		If it fails to recognize $C_*$ with $\T$, the
		\hyperref[step:local-loss]{local construction} gives a curve
		satisfying \eqref{eq:analytic-curve} with support in that ball.
		For all sufficiently small $t\ne0$, $H(t)$ is nonzero and the data
		discrepancy vanishes. As $t\to0$, $H(t)$ tends to zero in every
		$C^j$ norm, hence also in $H^r$ for $j\ge r$.
		A sufficiently small such contrast is admissible and rules
		out every positive exponent.
		
		Otherwise the family has exactly nine members by
		Theorem~\ref{thm:minimal}. Proposition~\ref{prop:column-indices}
		gives an index $a$ with $k_a\ge2$. Since $\gamma_a\le1/4$,
		the sharp exponent in Theorem~\ref{thm:fixed-family} satisfies
		\[
		\theta\le\gamma_a\min\left\{1,\frac{r+s}{r+k_a}\right\}
		\le\frac14\min\left\{1,\frac{r+s}{r+2}\right\}
		=\Theta_9(r,s).
		\]
		
		For ten or more work measurements, it suffices to consider the
		full polynomial boundary form. The contrasts in Proposition~\ref{prop:power-obstructions}(i) satisfy
		$q(H)=0$ pointwise. In particular,
		\[
		\begin{aligned}
			d_{\mathrm{pol}}(C)+|\T(C)-\T(C_*)|&=d_{\mathrm{pol}}(C),\\
			d_{\boldsymbol f,\T}(C)&\lesssim_{\boldsymbol f}d_{\mathrm{pol}}(C)
		\end{aligned}
		\]
		for every fixed finite family of boundary displacements of degree
		at most two. Any stability exponent attainable with these data
		would therefore hold for the same contrasts with discrepancy
		$d_{\mathrm{pol}}$.
		Part~(i) bounds it by $\Theta_{10}(r,s)$, proving both
		sharpness assertions for the full form as well.
	\end{proof}
	
	\subsection{Lower bounds for the stability moduli}\label{subsec:modulus-bounds}
	
	The proof of Theorem~\ref{thm:tenth-test} requires a lower bound
	for every sufficiently small $\delta>0$. Throughout the remainder
	of this section we impose the sharpness assumptions of
	Theorem~\ref{thm:stability} and fix $r,s\ge0$ with $r+s>0$.
	We use the moduli $\mathcal W_{\boldsymbol f}$ and
	$\mathcal W_{\boldsymbol f}^0$ defined in
	Section~\ref{subsec:tenth-result}.
	
	Let $d$ denote the data discrepancy under consideration.
	Suppose that for every sufficiently large integer $N$ and every
	$0<a\le\eta N^{-r}$ there is an admissible contrast $H$ with
	$\T(C_*+H)=\T(C_*)$ such that
	\begin{equation}\label{eq:tested-modulus}
		\|H\|_{H^{-s}}\gtrsim aN^{-s},\qquad
		d\le C_0(aN^{-k})^{1/\gamma}
	\end{equation}
	with $k,\gamma,\eta,C_0>0$ fixed and constants independent
	of $a,N$. Given $\delta>0$, set $e=(\delta/C_0)^\gamma$.
	It suffices to arrange $aN^{-k}\le e$ while keeping
	$a\le\eta N^{-r}$.
	
	If $s<k$, take $N=\lceil(\eta/e)^{1/(r+k)}\rceil$ and
	$a=\eta N^{-r}$. For small $\delta$, $N$ is sufficiently
	large and $N\asymp(\eta/e)^{1/(r+k)}$. Consequently
	\[
	\begin{aligned}
		aN^{-k}&=\eta N^{-(r+k)}\le e,\\
		aN^{-s}&=\eta N^{-(r+s)}
		\asymp\delta^{\gamma(r+s)/(r+k)} .
	\end{aligned}
	\]
	If $s\ge k$, fix a sufficiently large $N$ and set $a=eN^k$.
	For small $\delta$ the amplitude satisfies $a\le\eta N^{-r}$ since $aN^r=eN^{r+k}\to0$.
	Now $aN^{-k}=e$ and $aN^{-s}=eN^{k-s}\asymp_N\delta^\gamma$.
	In either case the contrast gives $d\le\delta$ and
	satisfies
	\[
	\|H\|_{H^{-s}}\gtrsim
	\delta^{\,\gamma\min\{1,(r+s)/(r+k)\}} .
	\]
	
	For a minimal family of nine boundary displacements, let $\theta$
	be the exponent in \eqref{eq:all-triple-power} and choose an index
	$a_0$ at which the minimum is attained.
	With $a=a_N$ and $(k,\gamma)=(k_{a_0},\gamma_{a_0})$,
	\eqref{eq:column-sharpness} yields \eqref{eq:tested-modulus}.
	The lower bound holds with the integral fixed, while the
	upper bound in Theorem~\ref{thm:fixed-family} allows the trace integral to differ from its reference value. Thus
	\[
	\delta^\theta\lesssim
	\mathcal W_{\boldsymbol f}^0(\delta)
	\le\mathcal W_{\boldsymbol f}(\delta)
	\lesssim\delta^\theta .
	\]
	
	For any fixed family, Proposition~\ref{prop:power-obstructions}(i)
	and \eqref{eq:quadratic-obstruction} give
	\eqref{eq:tested-modulus} for $d=d_{\boldsymbol f,\T}$ with
	$(k,\gamma)=(1,1/4)$, even with $q(H)=0$ pointwise. Hence
	\begin{equation}\label{eq:full-modulus-floor}
		\mathcal W_{\boldsymbol f}^0(\delta)\gtrsim
		\delta^{\Theta_{10}(r,s)} .
	\end{equation}
	If the contractions of the quadratic parts have a common
	nonzero transverse kernel in some direction, let $W$ be the
	span of these quadratic parts. For tensors satisfying
	$\T(C)=\T(C_*)$, we have
	$d_{\boldsymbol f,\T}\lesssim_{\boldsymbol f}d_W$.
	Proposition~\ref{prop:power-obstructions}(ii) then gives
	\eqref{eq:tested-modulus} with $(k,\gamma)=(2,1/4)$.
	It follows that
	\begin{equation}\label{eq:common-kernel-modulus}
		\mathcal W_{\boldsymbol f}^0(\delta)\gtrsim\delta^{\Theta_9(r,s)} .
	\end{equation}
	
	\subsection{The rank and energy conditions for ten measurements}\label{subsec:ten-proof}
	
	Permuting the boundary displacements, rescaling them by nonzero factors and
	adding rigid motions preserve comparisons of both moduli
	with a fixed power of $\delta$.
	
	The rank condition \eqref{eq:four-rank-test} forces the four
	quadratic parts to be linearly independent. Otherwise we could
	choose three fields spanning the same space, allowing zero fields
	if necessary. By Lemma~\ref{lem:characteristic}, the contractions
	for this triple would have a nontrivial common kernel in some
	direction, and so would the original four contractions.
	
	\begin{proof}[Proof of Theorem~\ref{thm:tenth-test}]
		\emph{Step~1.}
		Assume \eqref{eq:ten-affine}, \eqref{eq:four-rank-test} and
		\eqref{eq:four-energy-test}. Let $d=d_{\boldsymbol f,\T}$.
		Since the moduli are evaluated as $\delta\downarrow0$, we may
		restrict attention to $d\le1$. We apply the energy estimate from
		the proof of Corollary~\ref{cor:three-sources} with $\ell=4$.
		The six affine boundary displacements give \eqref{eq:affine-data-bounds}, and the positive
		weights in \eqref{eq:four-energy-test} cancel the common moment
		in \eqref{eq:energy-moment-error}. Together with
		\eqref{eq:single-load-source} this yields
		\[
		\|\Div H\|_{H^{-1}}\lesssim d^{1/2},\qquad
		\|F_HT^i\|_{H^{-1}}\lesssim d^{1/4}\qquad(1\le i\le4).
		\]
		Combining \eqref{eq:four-rank-test} with
		\eqref{eq:transverse-extension} gives \eqref{eq:four-angular}.
		The four-field estimate \eqref{eq:two-linear-estimates} therefore
		applies and yields
		\[
		\|H\|_{H^{-1}}
		\lesssim\|\Div H\|_{H^{-1}}+\sum_{i=1}^4\|F_HT^i\|_{H^{-1}}
		\lesssim d^{1/4}.
		\]
		For $s<1$, we interpolate this estimate with the uniform $H^r$
		bound, which is the $L^2$ bound when $r=0$. For $s\ge1$, the
		inequality $\|H\|_{H^{-s}}\le\|H\|_{H^{-1}}$ suffices.
		Together with \eqref{eq:full-modulus-floor}, these bounds give
		\[
		\delta^{\Theta_{10}(r,s)}
		\lesssim\mathcal W_{\boldsymbol f}^0(\delta)
		\le\mathcal W_{\boldsymbol f}(\delta)
		\lesssim\delta^{\Theta_{10}(r,s)} .
		\]
		
		\smallskip
		\noindent\emph{Step~2.}
		Consider an arbitrary family of ten boundary displacements. We show that any
		improvement over the optimal rate for nine measurements requires both the affine and
		the rank conditions. In the notation of
		\eqref{eq:mixed-strains}, let $W=\operatorname{span}\{U_1,\ldots,U_{10}\}$
		and $\rho=\dim W=\operatorname{rank}\mathbf L$. If some
		$0\ne G\in\E_n$ satisfies $F_G\nabla^2 U=0$ for all $U\in W$,
		\eqref{eq:common-kernel-modulus} gives
		$\mathcal W_{\boldsymbol f}^0(\delta)\gtrsim\delta^{\Theta_9(r,s)}$.
		This argument allows linear dependence among the ten boundary displacements.
		
		Assume then that the contractions are jointly injective in
		every direction. Lemma~\ref{lem:characteristic} forces
		$\rho\ge4$. We now use the two-point identity to determine
		which boundary displacements must be affine. For
		$b=(1,b_1,\ldots,b_{10})$ and the matrices $\mathsf P$ and $D_b$
		in \eqref{eq:strain-matrix}, the system \eqref{eq:affine-range}
		takes the form
		\[
		\mathsf P D_b\mathsf P^{\mathsf T}
		=\begin{pmatrix} I_6&0\\0&0\end{pmatrix}.
		\]
		If this system is inconsistent, the proof of
		Proposition~\ref{prop:two-point} gives a nonzero smooth
		contrast $H_0$ supported in a prescribed ball in $\Sigma$
		with the reference data. We can take it arbitrarily small in
		$C^j$ for an integer $j\ge r$, hence admissible. Fixing one
		such $H_0$ gives
		\[
		\mathcal W_{\boldsymbol f}^0(\delta)\ge
		\|H_0\|_{H^{-s}}>0\qquad(\delta>0).
		\]
		This implies the required lower bound.
		
		If the matrix equation has a solution, \eqref{eq:work-count}
		gives
		\[
		10\ge\operatorname{rank}\mathsf P=6+\rho\ge10 .
		\]
		Thus $\rho=4$ and $\mathsf P$ has full column rank. The argument
		leading to \eqref{eq:affine-columns}--\eqref{eq:affine-normalization}
		gives \eqref{eq:ten-affine} up to permutation, nonzero rescaling and
		addition of rigid motions.
		Since the four remaining quadratic parts span $W$, their
		contractions are jointly injective in every direction, as required
		by~\eqref{eq:four-rank-test}.
		
		\smallskip
		\noindent\emph{Step~3.}
		Write the family as in \eqref{eq:ten-affine}, so that $U_i$
		denotes the quadratic part of $u_{g_i}$ and $Q_i=Q(U_i)$ for
		$1\le i\le4$. Suppose that the rank condition
		\eqref{eq:four-rank-test} holds but the energy condition
		\eqref{eq:four-energy-test} fails. Then
		$I=\{i:Q_i\ne0\}$ is nonempty and all $Q_i$ on $I$ have one
		sign $\sigma$. We will apply the construction in
		Section~\ref{subsec:balance}. For each $i\in I$ we seek a perturbation for which the first
		variation of the displacement corresponding to $g_i$ has energy
		norm comparable to $a/N$, while the other three first variations
		have energy norms of order at most $a/N^2$.
		
		Fix $i\in I$. By Lemma~\ref{lem:characteristic}, the three
		Hessians with indices $j\ne i$ have a common transverse
		kernel in some direction $n_i$. Take a unit tensor
		$G_i\in\E_{n_i}$ in that kernel. By \eqref{eq:four-rank-test},
		\[
		F_{G_i}T^j=0\quad(j\ne i),\qquad F_{G_i}T^i\ne0 .
		\]
		We construct $D_i$ by \eqref{eq:localized-packet} with
		$S=S_{G_i,n_i}$ from \eqref{eq:quartic} and a fixed nonzero real
		cutoff $\chi_i$ supported in a subball of $O_1$. We choose these
		subballs with pairwise disjoint closures and take the same amplitude
		$a$ and frequency parameter $N$ for all $i$. Set $t=a/N$.
		Each $D_i$ is divergence-free and has vanishing moments through
		degree nine.
		
		As before, $z_j=z_{u_j}$ with $u_j=A_jx+U_j$. Since
		$\Div D_i=0$, \eqref{eq:two-equilibrium} gives
		$z_j(D_i)=z_{U_j}(D_i)$. Differentiating the expansion for $z$
		in \eqref{eq:phase-fields} and using \eqref{eq:phase-remainder}
		yields, for every $j$,
		\[
		\nabla z_j(D_i)
		=-t\chi_i\sin(Nn_i\cdot x)
		\bigl(\Gamma(n_i)^{-1}F_{G_i}T^j\bigr)\otimes n_i
		+O_{L^\infty}(t/N).
		\]
		For $j\ne i$ the leading term vanishes. For $j=i$ the
		constant matrix is nonzero, and
		\[
		\|\chi_i\sin(Nn_i\cdot x)\|_2^2
		=\frac12\|\chi_i\|_2^2
		-\frac12\int_\Omega\chi_i^2\cos(2Nn_i\cdot x)\,\dd x
		\longrightarrow\frac12\|\chi_i\|_2^2 .
		\]
		The last integral tends to zero by integration by parts along
		$n_i$. The equivalence of the energy and gradient norms in
		\eqref{eq:coercive} therefore gives
		\[
		\|z_i(D_i)\|_*\asymp t,\qquad
		\|z_j(D_i)\|_*\lesssim t/N\quad(j\ne i).
		\]
		It follows that
		\[
		V_i=\frac{t}{\|z_i(D_i)\|_*}D_i
		\]
		satisfies \eqref{eq:scaled-responses} with $v=C_1t/N$ for a
		fixed $C_1>0$. The normalizing factors are bounded above and
		away from zero uniformly in $a,N$.
		
		Thus $\|V_i\|_\infty\lesssim a$ uniformly in $i$. Substituting
		$t=a/N$ and $v=C_1t/N$ into \eqref{eq:epsilon-estimate} gives
		\[
		\epsilon\lesssim t+v/t+\sum_{i\in I}\|V_i\|_\infty
		\lesssim a+N^{-1}.
		\]
		Choose $N_0$ large and $\eta\le1$ small. Then the smallness
		condition in Lemma~\ref{lem:balance} holds for every $N\ge N_0$
		and $0<a\le\eta N^{-r}$. Since the four quadratic parts are
		linearly independent, \eqref{eq:balanced-representation} applies
		with $\ell=4$, $\beta_i=\sqrt{|Q_i|}$ and $Z$ as in
		\eqref{eq:unit-moment-field}. Lemma~\ref{lem:balance} gives
		$3/4\le y_i\le5/4$ for $i\in I$.
		
		By \eqref{eq:balanced-identities}, the trace integral and the four
		quadratic work measurements agree with their reference values.
		Applying \eqref{eq:affine-estimate} to the six affine boundary
		displacements with $v+t^2=(C_1+a)a/N^2$, we obtain
		\[
		d_{\boldsymbol f,\T}(C_*+H)
		=\sum_{j=1}^6|\Delta W(f^j)|
		\lesssim (v+t^2)^4\lesssim(a/N^2)^4 .
		\]
		
		To bound the contrast from below, fix $i\in I$ and choose
		$\chi\in C_c^\infty(O_1)$ supported in its subball and equal to one on
		$\supp\chi_i$. The fields $Z,R$ are supported in $O_2$.
		Hence $\chi H=\beta_i y_i V_i$. By the multiplier bound
		in \eqref{eq:cutoff-lower} and Lemma~\ref{lem:frequency-shift},
		\[
		\|H\|_{H^{-s}}\gtrsim\|\chi H\|_{H^{-s}}
		=\beta_i y_i\|V_i\|_{H^{-s}}\gtrsim aN^{-s}.
		\]
		Here $\beta_i>0$ is fixed. The same lemma and the bounds for
		$Z$ and $R$ give
		\[
		\|H\|_\infty\lesssim a,\qquad
		\|H\|_{H^r}\lesssim_r aN^r .
		\]
		Decreasing $\eta$ if needed makes $H$ admissible. We have
		proved \eqref{eq:tested-modulus} with $(k,\gamma)=(2,1/4)$,
		hence $\mathcal W_{\boldsymbol f}^0(\delta)\gtrsim
		\delta^{\Theta_9(r,s)}$.
		
		\phantomsection\label{step:ten-one-sign}%
		If all four $Q_i$ have the same strict sign, the field $B_y$ in
		Lemma~\ref{lem:balance} already gives $\Delta W(g_i)=0$ for all four indices, so we
		may set $R=0$. Then $\Div H=0$, and the six work measurements
		for the affine displacements also agree with their reference
		values. At fixed $N\ge N_0$ the lower bound on $\|H\|_{H^{-s}}$
		keeps $H$ nonzero for $a>0$, while $H\to0$ in every $C^j$
		norm as $a\downarrow0$.
		
		Finally, for $s<2$ we have $\Theta_{10}(r,s)>\Theta_9(r,s)$.
		The upper bound of Step~1 then gives the asserted little-$o$
		estimate, and the lower bounds in Steps~2 and~3 exclude it
		for every other family.
	\end{proof}
	
	\subsection{Extension and perturbation of optimal families}\label{subsec:extension}
	
	For a minimal family satisfying \eqref{eq:optimal-design},
	the rank test for a tenth boundary displacement reduces to the characteristic
	directions of the initial triple. The energy test depends on
	whether all three initial moment coefficients vanish.
	
	\begin{corollary}\label{cor:tenth-extension}
		Let the first nine boundary displacements form a minimal family
		of the form \eqref{eq:minimal-family} satisfying \eqref{eq:optimal-design}.
		Append the trace of $u_4=A_4x+U_4$, with $A_4\in V$ and $U_4$
		any homogeneous quadratic reference solution, possibly zero.
		Under the hypotheses of Theorem~\ref{thm:tenth-test}, the resulting
		family $\boldsymbol f$ satisfies
		\[
		\mathcal W_{\boldsymbol f}^0(\delta)\asymp
		\mathcal W_{\boldsymbol f}(\delta)\asymp
		\begin{cases}
			\delta^{\Theta_{10}(r,s)}&\text{if \eqref{eq:four-rank-test} and \eqref{eq:four-energy-test} hold},\\
			\delta^{\Theta_9(r,s)}&\text{otherwise}.
		\end{cases}
		\]
		If $Q_1=Q_2=Q_3=0$, the energy condition reduces to $Q_4=0$.
		Otherwise it holds for every choice of $U_4$.
	\end{corollary}
	
	\begin{proof}
		Let $\boldsymbol T=(T^1,T^2,T^3)$ and
		$\boldsymbol T'=(T^1,T^2,T^3,T^4)$. Outside the characteristic
		set $\mathcal Z$ of the triple, $\mathcal A_{\boldsymbol T}(\omega)$
		is already injective. By \eqref{eq:normal-update}, the quadruple
		$\boldsymbol T'$ satisfies \eqref{eq:four-rank-test} if and only if,
		for every $\omega\in\mathcal Z$, the linear map
		\[
		\ker\mathcal A_{\boldsymbol T}(\omega)\longrightarrow\omega^\perp,\qquad
		G\longmapsto F_GT^4
		\]
		is injective.
		If $U_4=0$, the span of the quadratic parts has dimension three
		under every permutation. If $U_4\ne0$, exactly six boundary displacements are affine. Permutations
		and nonzero rescalings of the other four preserve both tests.
		
		The data discrepancy for the first nine displacements is at most that for
		all ten. Thus Theorem~\ref{thm:fixed-family} and
		\eqref{eq:optimal-design} give
		$\mathcal W_{\boldsymbol f}(\delta)\lesssim\delta^{\Theta_9(r,s)}$.
		When a test fails, this is the upper bound matching the lower
		bound in Theorem~\ref{thm:tenth-test}. When both tests hold,
		the same theorem gives the two-sided estimate with exponent
		$\Theta_{10}(r,s)$.
		
		Finally, \eqref{eq:optimal-design} and \eqref{eq:energy-exponents}
		give \eqref{eq:positive-cancellation} for the first three
		coefficients. If they all vanish, a positive weight on the fourth
		term requires $Q_4=0$. Otherwise the triple contains both signs,
		which persist for every choice of $Q_4$.
	\end{proof}
	
	The restriction $s<2$ in the criterion for optimality is essential.
	For $s\ge2$ one may repeat an affine displacement in an optimal family of nine. The resulting family still attains
	$\Theta_9=\Theta_{10}=1/4$, although \eqref{eq:four-rank-test}
	fails.
	
	\phantomsection\label{ex:fixed-span}%
	Changing the tenth boundary displacement can alter the sharp
	stability exponent while preserving the span of the family.
	To see this, let $T^1,\ldots,T^4$ be the Hessians from
	Proposition~\ref{prop:regular-choice}. The restriction of $Q$
	to the span of the first three takes both signs. Diagonalization
	and rescaling give a $Q$-orthogonal basis $S_1,S_2,S_3$ with
	\[
	Q(S_1)=1,\qquad Q(S_2)=-1,\qquad Q(S_3)\in\{-1,0,1\}.
	\]
	A basis of the same space on which the three individual values
	of $Q$ vanish is
	\[
	\begin{aligned}
		\widetilde T^1&=S_1+S_2,\qquad \widetilde T^2=S_1-S_2,\\
		\widetilde T^3&=
		\begin{cases}
			S_3+S_2 & Q(S_3)=1,\\
			S_3     & Q(S_3)=0,\\
			S_3+S_1 & Q(S_3)=-1 .
		\end{cases}
	\end{aligned}
	\]
	Indeed, orthogonality gives $Q(\widetilde T^i)=0$ for each $i$,
	and only $\widetilde T^3$ has a nonzero $S_3$ coefficient.
	
	We append the traces of the three homogeneous quadratic reference
	solutions with these Hessians to the six affine boundary displacements.
	The invertible change of basis leaves the common kernel unchanged
	in every direction and preserves the bound
	\eqref{eq:regular-angular} up to a constant. In particular
	\eqref{eq:joint-rank} still holds. By
	Theorem~\ref{thm:classify} the new family of nine recognizes
	$C_*$. The estimate \eqref{eq:two-linear-estimates} for
	$(\ell,k)=(3,2)$ also persists, since each old contraction
	is a fixed linear combination of the new ones. It gives
	$k_i\le2$ for each $i$, so Proposition~\ref{prop:column-indices}
	yields $\max_i k_i=2$. Since $Q(\widetilde T^i)=0$ for each $i$,
	\eqref{eq:energy-exponents} gives $\gamma_1=\gamma_2=\gamma_3=1/4$.
	Thus the new family satisfies \eqref{eq:optimal-design}.
	
	With these nine boundary displacements fixed, we compare two
	choices for the tenth. They are the traces of homogeneous quadratic
	reference solutions with Hessians $T^4$ and $T^4+\lambda S_2$,
	respectively.
	Since $S_2=(\widetilde T^1-\widetilde T^2)/2$, the span of the
	boundary displacements and the common kernel of the four contractions are
	unchanged. In particular, both families satisfy
	\eqref{eq:four-rank-test}. Since $Q(T^4)=0$,
	\[
	Q(T^4+\lambda S_2)
	=2\lambda Q(T^4,S_2)-\lambda^2 .
	\]
	This polynomial is nonzero for all sufficiently small
	$\lambda\ne0$, including when the linear coefficient vanishes.
	Thus only the unperturbed family satisfies \eqref{eq:four-energy-test}.
	
	In terms of the four nonaffine boundary displacements $g_1,\ldots,g_4$
	of the first family, the new tenth displacement is
	$g_4+\lambda(g_1-g_2)/2$. Its work is
	\[
	\begin{aligned}
		W_C\bigl(g_4+\lambda(g_1-g_2)/2\bigr)
		&=W_C(g_4)+\lambda\mathcal B_C(g_4,g_1-g_2)\\
		&\quad+\frac{\lambda^2}{4}W_C(g_1-g_2).
	\end{aligned}
	\]
	This formula involves mixed pairings beyond the individual
	work measurements. By Corollary~\ref{cor:tenth-extension} the
	two exponents differ for every $s<2$. At $r=0$ and $s=1$, the
	sharp $H^{-1}$ exponent drops from $1/4$ to $1/8$ under an
	arbitrarily small change in the tenth boundary displacement.
	
	\begin{corollary}\label{cor:stable-ten}
		Under the hypotheses of Theorem~\ref{thm:tenth-test}, suppose
		$s<2$ and the ten boundary displacements attain $\Theta_{10}(r,s)$. Write them
		as in \eqref{eq:ten-affine}. Fix the six affine boundary displacements and
		$A_1,\ldots,A_4$. The exponent remains optimal for every
		sufficiently small perturbation of $(U_1,\ldots,U_4)$ in
		$\mathscr Q_*^4$ if and only if
		\[
		\min_{1\le i\le4} Q_i<0<\max_{1\le i\le4} Q_i .
		\]
		If all four $Q_i$ vanish, arbitrarily small perturbations can
		preserve \eqref{eq:four-rank-test} while allowing a tensor
		$C\ne C_*$ to reproduce all ten reference work measurements and
		the reference trace integral.
	\end{corollary}
	
	\begin{proof}
		Since $s<2$, Theorem~\ref{thm:tenth-test} gives
		\eqref{eq:four-rank-test} and \eqref{eq:four-energy-test}.
		Joint continuity of $\sigma_{\boldsymbol T}(\omega)$ in $\omega$
		and $\boldsymbol T$ and compactness of $S^2$ ensure that the
		minimum in \eqref{eq:four-rank-test} remains positive under
		sufficiently small perturbations.
		If two of the $Q_i$ have opposite signs, these
		signs also persist. Theorem~\ref{thm:tenth-test} then gives
		the same optimal exponent for every nearby quadruple.
		
		The only other possibility under \eqref{eq:four-energy-test}
		is $Q_i=0$ for all four indices. By \eqref{eq:moment-inertia},
		we can choose a homogeneous quadratic reference solution $U$ with
		$Q(U)>0$.
		For each field we may choose the sign of the perturbation
		independently. Take $\sigma_i\in\{-1,1\}$ so that
		$\sigma_i Q(U_i,U)\ge0$. For $\tau>0$ this gives
		\[
		Q(U_i+\tau\sigma_i U)
		=2\tau\sigma_i Q(U_i,U)+\tau^2Q(U)>0 .
		\]
		Fix any sufficiently small $\tau>0$. The rank condition still
		holds, and all four moment coefficients are strictly positive.
		The \hyperref[step:ten-one-sign]{construction for coefficients
			of one strict sign} in Step~3 of the proof of Theorem~\ref{thm:tenth-test}
		gives a nonzero smooth contrast preserving all ten work measurements and
		the trace integral.
	\end{proof}
	
	\appendix
	\section{The role of the volume integral}\label{sec:volume-appendix}
	
	Let $\mathscr P_*=\mathscr A\oplus\mathscr Q_*$ be the space
	of boundary displacements in \eqref{eq:polynomial-load-spaces} modulo rigid motions.
	In any ball compactly contained in $\Omega$, we construct a family
	of smooth perturbations that preserve the work for every displacement
	in $\mathscr P_*$ and increase the trace integral to second order
	in the perturbation parameter.
	
	\begin{proposition}\label{prop:volume-necessity}
		Let $C_*$ be any positive definite constant elasticity tensor and
		$B\Subset\Omega$ any ball. Set $F=I_3/\sqrt3$. There is a real
		analytic curve $t\mapsto\varphi_t$ in a finite-dimensional
		subspace of $C_c^\infty(B;\R)$, with $\varphi_0=0$ and
		$\psi=\varphi'_0\ne0$, such that for $|t|$ small,
		$C(t)=C_*+\varphi_t F\otimes F\in\mathfrak C_*$ and
		\[
		\begin{aligned}
			\mathcal B_{C(t)}(f,g)&=\mathcal B_{C_*}(f,g)
			&&(f,g\in\mathscr P_*),\\
			\T(C(t))-\T(C_*)&=c_\psi t^2+O(|t|^3)
			&&(c_\psi>0).
		\end{aligned}
		\]
	\end{proposition}
	
	\begin{proof}
		For $\varphi\in L^\infty(B;\R)$ of sufficiently small norm,
		extended by zero outside $B$,
		put $H_\varphi=\varphi F\otimes F$, $C_\varphi=C_*+H_\varphi$ and
		\[
		D_\varphi(f,g)=\mathcal B_{C_\varphi}(f,g)-\mathcal B_{C_*}(f,g).
		\]
		For $f\in\mathscr P_*$ the reference displacement $u_f$ has degree
		at most two. Thus
		\[
		p_f:=F:\eps(u_f)=\frac{1}{\sqrt3}\Div u_f
		\]
		is affine and independent of the representative of $f$ modulo
		rigid motions. Since $H_\varphi\eps(u_f)=\varphi p_f F$, the
		condition $p_f=0$ implies that $u_f$ solves the equilibrium equation for $C_\varphi$ with unchanged stress. By \eqref{eq:weak-dn},
		$D_\varphi(f,g)=0$ for every $g$. Symmetry gives the same
		conclusion if $p_g=0$.
		
		Take $h_1=(Fx)|_{\partial\Omega}$. Then $u_{h_1}=Fx$ and
		$p_{h_1}=F:F=1$. Extend $p_{h_1}$ to a basis
		$p_i:=p_{h_i}$, $1\le i\le d$, of the range of $f\mapsto p_f$. In particular, $1\le d\le4$. If
		$p_f=\sum_i a_i p_i$ and $p_g=\sum_j b_j p_j$, the preceding
		vanishing property gives
		\[
		D_\varphi(f,g)=\sum_{i,j=1}^d a_i b_j D_\varphi(h_i,h_j).
		\]
		With $\mathcal I=\{(i,j):1\le i\le j\le d\}$, define
		\[
		\Phi(\varphi)=\bigl(D_\varphi(h_i,h_j)\bigr)_{(i,j)\in\mathcal I}.
		\]
		Thus $\Phi(\varphi)=0$ is equivalent to preserving all $231$
		pairings on $\mathscr P_*$. The system has at most ten equations
		since $|\mathcal I|=d(d+1)/2$.
		
		We solve these equations by varying $\varphi$ in a
		finite-dimensional space. By \eqref{eq:neumann-correction},
		$\Phi$ is real analytic near zero
		in $L^\infty(B;\R)$. For $\alpha=(i,j)\in\mathcal I$ put
		$P_\alpha=p_i p_j$. Then \eqref{eq:polarized-defect} and
		\eqref{eq:energy-expansion} give
		\[
		\bigl(\Phi'(0)[v]\bigr)_\alpha=\int_B v P_\alpha\,\dd x
		\qquad (v\in L^\infty(B;\R)).
		\]
		The $P_\alpha$ are linearly independent on $B$. Indeed, extend
		$p_1,\ldots,p_d$ to a basis of the affine polynomials. For the
		basis $1,x_1,x_2,x_3$ the ten products are exactly the monomials
		of degree at most two. A change of basis acts invertibly on the symmetric
		square, and a polynomial vanishing on $B$ vanishes identically.
		
		Fix a nonnegative, nonzero $\chi\in C_c^\infty(B;\R)$ and set
		\[
		M_{\alpha\beta}=\int_B\chi P_\alpha P_\beta\,\dd x
		\qquad(\alpha,\beta\in\mathcal I).
		\]
		For $z\in\R^{\mathcal I}\setminus\{0\}$ we have
		\[
		z^{\mathsf T}Mz=\int_B\chi
		\Big(\sum_{\alpha\in\mathcal I}z_\alpha P_\alpha\Big)^2\,\dd x>0,
		\]
		since $\sum_\alpha z_\alpha P_\alpha$ is a nonzero polynomial
		by linear independence and hence is nonzero almost everywhere
		on $\{\chi>0\}$. Thus $M$ is invertible, and we define
		\[
		Sz=\chi\sum_{\alpha\in\mathcal I}(M^{-1}z)_\alpha P_\alpha .
		\]
		Then $\Phi'(0)[Sz]=M(M^{-1}z)=z$. To obtain a nonzero element
		of the kernel, we take $\psi=\partial_1^3\chi$. If $\psi$ vanished identically,
		the extension of $\chi$ by zero would be a polynomial of degree at
		most two on each line parallel to the first coordinate axis.
		Compact support would then force $\chi=0$. Thus $\psi\ne0$, and
		integration by parts gives
		\[
		\bigl(\Phi'(0)[\psi]\bigr)_\alpha
		=-\int_B\chi\,\partial_1^3P_\alpha\,\dd x=0.
		\]
		
		For $G(t,z)=\Phi(t\psi+Sz)$ we now have
		\[
		G(0,0)=0,\qquad D_zG(0,0)=\operatorname{Id},\qquad \partial_tG(0,0)=0.
		\]
		The analytic implicit function theorem gives $z(t)$ with
		$z(0)=0$ and $G(t,z(t))=0$. Differentiation at zero gives
		$z'(0)=0$. Set $\varphi_t=t\psi+Sz(t)$.
		Then $\Phi(\varphi_t)=0$. The curve lies in the span of $\psi$
		and the functions $\chi P_\alpha$, all supported in
		$\supp\chi\Subset B$. In particular,
		\[
		\|\varphi_t-t\psi\|_{C^j}\lesssim_j |z(t)|=O(t^2)
		\qquad(j\ge0).
		\]
		For small $|t|$ the tensor $C(t)=C_{\varphi_t}$ remains uniformly
		positive definite and belongs to $\mathfrak C_*$.
		
		It remains to compute the change in the trace integral.
		Since $\Tr_V(F\otimes F)=1$ and $p_1=1$, we obtain from
		\eqref{eq:volume-observations}, \eqref{eq:defect} and the identity
		$D_{\varphi_t}(h_1,h_1)=0$ that
		\[
		\begin{aligned}
			\T(C(t))-\T(C_*)&=\int_B\varphi_t\,\dd x\\
			&=b_{H_{\varphi_t}}(Fx,Fx)\\
			&=\mathfrak e_{h_1h_1}(H_{\varphi_t}).
		\end{aligned}
		\]
		Put $v_\psi=z_{u_{h_1}}(\psi F\otimes F)$. By
		\eqref{eq:work-resolvent}, for $w\in H^1_0(\Omega;\R^3)$,
		\[
		a_{C_*}(v_\psi,w)
		=-\int_B\psi F:\eps(w)\,\dd x
		=\frac{1}{\sqrt3}\int_B\nabla\psi\cdot w\,\dd x .
		\]
		Taking $w=\nabla\psi$ gives a strictly positive right-hand side,
		since $\psi$ is nonzero and compactly supported. Hence $v_\psi\ne0$.
		By linearity and continuity,
		$z_{u_{h_1}}(H_{\varphi_t})=t v_\psi+O(t^2)$ in $H^1$.
		It follows from \eqref{eq:energy-expansion} that
		\[
		\T(C(t))-\T(C_*)=t^2 a_{C_*}(v_\psi,v_\psi)+O(|t|^3).
		\]
		Coercivity gives $c_\psi=a_{C_*}(v_\psi,v_\psi)>0$.
	\end{proof}

	\section*{Funding}
	
	\noindent H.~Diao is supported by the National Natural Science Foundation
	of China (Grant No.~12371422).\par
	\noindent U.~Durdiev is supported by the Ministry of Higher Education,
	Science and Innovation of the Republic of Uzbekistan
	(Grant No.~FL-11525098872).
	
	\renewcommand{\bibliofont}{\small}


\begin{thebibliography}{99}
		\setlength{\itemsep}{3pt plus 1pt minus 1pt}
		\setlength{\parsep}{0pt}
		\interlinepenalty=10000
		
		\bibitem{APSS}
		G.~S.~Alberti, D.~Poletti, S.~Sanna, and M.~Santacesaria,
		\emph{Analytic inverse problems with finitely many random measurements},
		Preprint~(2026), \href{https://arxiv.org/abs/2608.14324v2}{arXiv:2608.14324v2}.
		
		\bibitem{AS19}
		G.~S.~Alberti and M.~Santacesaria,
		\href{https://doi.org/10.1017/fms.2019.31}{%
			\emph{Calder\'on's inverse problem with a finite number of measurements}},
		Forum Math. Sigma \textbf{7} (2019),~e35.
		
		\bibitem{AS22}
		G.~S.~Alberti and M.~Santacesaria,
		\href{https://doi.org/10.1080/00036811.2020.1745192}{%
			\emph{Calder\'on's inverse problem with a finite number of measurements
				II: independent data}},
		Appl. Anal. \textbf{101} (2022),~3636--3654.
		
		\bibitem{AS}
		G.~S.~Alberti and M.~Santacesaria,
		\href{https://doi.org/10.1007/s00205-021-01718-4}{%
			\emph{Infinite-dimensional inverse problems with finite measurements}},
		Arch. Ration. Mech. Anal. \textbf{243} (2022),~1--31.
		
		\bibitem{AMR}
		G.~Alessandrini, A.~Morassi, and E.~Rosset,
		\href{https://doi.org/10.1137/S0036141001388944}{%
			\emph{Detecting an inclusion in an elastic body by boundary measurements}},
		SIAM J. Math. Anal. \textbf{33} (2002),~1247--1268.
		
		\bibitem{BMU}
		G.~Bal, F.~Monard, and G.~Uhlmann,
		\href{https://doi.org/10.1137/151005269}{%
			\emph{Reconstruction of a fully anisotropic elasticity tensor from
				knowledge of displacement fields}},
		SIAM J. Appl. Math. \textbf{75} (2015),~2214--2231. \href{https://arxiv.org/abs/1501.05361}{arXiv:1501.05361}.
		
		\bibitem{BFMRV}
		E.~Beretta, E.~Francini, A.~Morassi, E.~Rosset, and S.~Vessella,
		\href{https://doi.org/10.1088/0266-5611/30/12/125005}{%
			\emph{Lipschitz continuous dependence of piecewise constant Lam\'e
				coefficients from boundary data: the case of non-flat interfaces}},
		Inverse Problems \textbf{30} (2014),~125005.
		
		\bibitem{BFV}
		E.~Beretta, E.~Francini, and S.~Vessella,
		\href{https://doi.org/10.3934/ipi.2014.8.611}{%
			\emph{Uniqueness and Lipschitz stability for the identification of
				Lam\'e parameters from boundary measurements}},
		Inverse Probl. Imaging \textbf{8} (2014),~611--644.
		
		\bibitem{Calderon}
		A.~P.~Calder\'on,
		\emph{On an inverse boundary value problem},
		in \emph{Seminar on Numerical Analysis and its Applications to
			Continuum Physics} (Rio de Janeiro, 1980), Cole\c{c}\~ao Atas
		\textbf{12}, Sociedade Brasileira de Matem\'atica, Rio de Janeiro,
		1980, 65--73.
		
		\bibitem{Carstea}
		C.~I.~C\^arstea,
		\emph{H\"older stability from exact uniqueness for finite-dimensional
			analytic inverse problems},
		Preprint~(2026), \href{https://arxiv.org/abs/2605.06354}{arXiv:2605.06354}.
		
		\bibitem{CHN}
		C.~I.~C\^arstea, N.~Honda, and G.~Nakamura,
		\href{https://doi.org/10.1137/17M1125662}{%
			\emph{Uniqueness in the inverse boundary value problem for piecewise
				homogeneous anisotropic elasticity}},
		SIAM J. Math. Anal. \textbf{50} (2018),~3291--3302.
		
		\bibitem{CW}
		C.~I.~C\^arstea and J.-N.~Wang,
		\href{https://doi.org/10.1088/1361-6420/aa990d}{%
			\emph{Size estimates for the inverse boundary value problems of
				isotropic elasticity and complex conductivity in 3D}},
		Inverse Problems \textbf{33} (2017),~125015.
		
		\bibitem{CP}
		C.~Charlton and W.~J.~Parnell,
		\href{https://doi.org/10.1093/qjmam/hbag007}{%
			\emph{Elastic invisibility in three dimensions: Neutral inclusions
				and low frequency transparency}},
		Quart. J. Mech. Appl. Math. \textbf{79} (2026), hbag007.
		
		\bibitem{CJLT}
		L.~Chen, Y.~Jiang, H.~Liu, and L.~Tao,
		\emph{On an inverse boundary problem in elastodynamics},
		Preprint~(2026), \href{https://arxiv.org/abs/2609.20134}{arXiv:2609.20134}.
		
		\bibitem{CHS}
		L.~Chesnel, N.~Hyv\"onen, and S.~Staboulis,
		\href{https://doi.org/10.1137/15M1006404}{%
			\emph{Construction of indistinguishable conductivity perturbations for
				the point electrode model in electrical impedance tomography}},
		SIAM J. Appl. Math. \textbf{75} (2015),~2093--2109.
		
		\bibitem{Coste}
		M.~Coste, \emph{An Introduction to Semialgebraic Geometry},
		Istituti Editoriali e Poligrafici Internazionali, Pisa, 2000.
		\href{https://arxiv.org/abs/2611.31550}{Rennes edition (2002), arXiv:2611.31550}.
		
		\bibitem{DDDZ}
		H.~Diao, Y.~Dong, U.~Durdiev, and W.~Zhou,
		\emph{Fixed-frequency and finite-time uniqueness in three-dimensional
			isotropic elasticity},
		Preprint~(2026), \href{https://arxiv.org/abs/2611.07642v2}{arXiv:2611.07642v2}.
		
		\bibitem{DDU}
		H.~Diao and U.~Durdiev,
		\emph{Unique determination of the Lam\'e parameters in three dimensions},
		Preprint~(2026), \href{https://arxiv.org/abs/2610.14741}{arXiv:2610.14741}.
		
		\bibitem{DDS}
		H.~Diao and U.~Durdiev,
		\emph{Logarithmic stability for the inverse boundary problem in
			three-dimensional isotropic elasticity},
		Preprint~(2026), \href{https://arxiv.org/abs/2610.24053}{arXiv:2610.24053}.
		
		\bibitem{DDE}
		H.~Diao and U.~Durdiev,
		\emph{Finite boundary energy measurements in three-dimensional
			anisotropic elasticity},
		Unpublished manuscript~(2026).
		
		\bibitem{DGP}
		S.-T.~Dinh, F.~Guo, and T.-S.~Pham,
		\href{https://doi.org/10.1016/j.jmaa.2021.125057}{%
			\emph{Global {\L}ojasiewicz inequalities on comparing the rate
				of growth of polynomial functions}},
		J. Math. Anal. Appl. \textbf{499} (2021),~125057. \href{https://math.ac.vn/uploads/files/IMH20200101.pdf}{Preprint}.
		
		\bibitem{EHMR}
		S.~Eberle, B.~Harrach, H.~Meftahi, and T.~Rezgui,
		\href{https://doi.org/10.1080/17415977.2020.1795151}{%
			\emph{Lipschitz stability estimate and reconstruction of Lam\'e
				parameters in linear elasticity}},
		Inverse Probl. Sci. Eng. \textbf{29} (2021),~396--417.
		
		\bibitem{EGH}
		S.~Eberle-Blick, H.~Garde, and N.~Hyv\"onen,
		\emph{Direct reconstruction of general elastic inclusions},
		SIAM J. Math. Anal., to appear.
		\href{https://arxiv.org/abs/2507.04831v4}{arXiv:2507.04831v4}.
		
		\bibitem{ER}
		G.~Eskin and J.~Ralston,
		\href{https://doi.org/10.1088/0266-5611/18/3/324}{%
			\emph{On the inverse boundary value problem for linear isotropic elasticity}},
		Inverse Problems \textbf{18} (2002),~907--921.
		
		\bibitem{GP}
		V.~Guillemin and A.~Pollack,
		\emph{Differential Topology}, Prentice-Hall, Englewood Cliffs,
		NJ, 1974.
		
		\bibitem{Ikehata}
		M.~Ikehata,
		\href{https://doi.org/10.1137/0150097}{%
			\emph{Inversion formulas for the linearized problem for an inverse
				boundary value problem in elastic prospection}},
		SIAM J. Appl. Math. \textbf{50} (1990),~1635--1644.
		
		\bibitem{ISY}
		J.~Ilmavirta, T.~Saksala, and L.~Yan,
		\href{https://doi.org/10.1515/jiip-2026-0062}{%
			\emph{Rigidity of homogeneous Lam\'e systems}},
		J. Inverse Ill-Posed Probl. \textbf{34} (2026),~1165--1174.
		
		\bibitem{IUY}
		O.~Yu.~Imanuvilov, G.~Uhlmann, and M.~Yamamoto,
		\href{https://doi.org/10.1088/0266-5611/28/12/125002}{%
			\emph{On uniqueness of Lam\'e coefficients from partial Cauchy data
				in three dimensions}},
		Inverse Problems \textbf{28} (2012),~125002.
		
		\bibitem{LLLN}
		C.-L.~Lin, Y.-H.~Lin, H.~Liu, and G.~Nakamura,
		\emph{Reconstructing the Lam\'e moduli in three-dimensional isotropic
			elasticity},
		Preprint~(2026), \href{https://arxiv.org/abs/2612.29064}{arXiv:2612.29064}.
		
		\bibitem{MMMM}
		J.~M.~Martell, D.~Mitrea, I.~Mitrea, and M.~Mitrea,
		\href{https://doi.org/10.4171/RMI/903}{%
			\emph{The Dirichlet problem for elliptic systems with data in
				K\"othe function spaces}}, Rev. Mat. Iberoam. \textbf{32} (2016),~913--970.
		
		\bibitem{Milnor}
		J.~W.~Milnor, \emph{Topology from the Differentiable Viewpoint},
		University Press of Virginia, Charlottesville, 1965.
		
		\bibitem{Milton}
		G.~W.~Milton,
		\href{https://doi.org/10.1016/j.jmps.2011.09.007}{%
			\emph{Universal bounds on the electrical and elastic response of two-phase
				bodies and their application to bounding the volume fraction from
				boundary measurements}},
		J. Mech. Phys. Solids \textbf{60} (2012),~139--155.
		
		\bibitem{NU94}
		G.~Nakamura and G.~Uhlmann,
		\href{https://doi.org/10.1007/BF01231541}{%
			\emph{Global uniqueness for an inverse boundary problem arising in elasticity}},
		Invent. Math. \textbf{118} (1994),~457--474.
		
		\bibitem{NU95}
		G.~Nakamura and G.~Uhlmann,
		\href{https://doi.org/10.1137/S0036141093247494}{%
			\emph{Inverse problems at the boundary for an elastic medium}},
		SIAM J. Math. Anal. \textbf{26} (1995),~263--279.
		
		\bibitem{NU03}
		G.~Nakamura and G.~Uhlmann,
		\href{https://doi.org/10.1007/s00222-002-0276-1}{%
			\emph{Erratum: Global uniqueness for an inverse boundary value problem
				arising in elasticity}},
		Invent. Math. \textbf{152} (2003),~205--207.
		
		\bibitem{OpenAI}
		OpenAI,
		\href{https://github.com/openai/math/blob/main/preprints/Global-Uniqueness-for-the-Smooth-Isotropic-Elasticity-Inverse-Problem-September-24-2026/article.pdf}{%
			\emph{Global uniqueness for the smooth isotropic elasticity inverse problem}},
		Preprint, September~24, 2026.
		
		\bibitem{Sontag}
		E.~D.~Sontag,
		\href{https://doi.org/10.1007/BF02124746}{%
			\emph{Critical points for least-squares problems involving certain
				analytic functions, with applications to sigmoidal nets}},
		Adv. Comput. Math. \textbf{5} (1996),~245--268.
		
		\bibitem{YZ}
		Y.~Yang and J.~Zhai,
		\href{https://doi.org/10.3934/ipi.2019057}{%
			\emph{Unique determination of a transversely isotropic perturbation in
				a linearized inverse boundary value problem for elasticity}},
		Inverse Probl. Imaging \textbf{13} (2019),~1309--1325.
	\end{thebibliography}
\end{document}